\documentclass[11pt,a4paper]{article}
\usepackage[margin=26mm]{geometry}
\usepackage{amsmath,amssymb,amsthm,mathtools,booktabs,xcolor}
\usepackage[colorlinks=true,linkcolor=teal]{hyperref}
\theoremstyle{remark}
\newtheorem*{remark}{Remark}
\theoremstyle{plain}
\newcommand{\B}{\mathbb B}\newcommand{\D}{\mathbb D}\newcommand{\HH}{\mathcal H}
\newtheorem{thm}{Theorem}[section]\newtheorem{lem}[thm]{Lemma}\newtheorem{cor}[thm]{Corollary}
\numberwithin{equation}{section}
\allowdisplaybreaks\emergencystretch=2em

\title{Reciprocal Closure in Weighted Bergman Spaces:\\
Critical Regularity and Boundary Geometry}
\author{Guangfu Cao \qquad Li He\thanks{Corresponding authors.}\qquad Shuqing Zhang\footnotemark[\value{footnote}]\\
School of Mathematics and Information Science,\\
Guangzhou University,\\
Guangzhou 510006, China
}
\date{}
\begin{document}\maketitle
\begin{abstract}
Let $A_\alpha^2(\B_n)$ be the generalized weighted Bergman space on the unit ball with weight
parameter $\alpha\in\mathbb R$. We ask when this space has reciprocal closure: if
$f\in A_\alpha^2(\B_n)$ satisfies $|f|\ge c$ on $\B_n$ for some constant $c>0$, must $1/f$ belong to
$A_\alpha^2(\B_n)$? The spaces increase with $\alpha$, but reciprocal closure is not
monotone in $\alpha$. In dimension six, we prove that
closure holds if and only if $\alpha\le-7$ or $\alpha>-13/2$, so it fails precisely
on $(-7,-13/2]$. The counterexamples for $-7<\alpha<-13/2$ come from the exact norms
of transverse homogeneous polynomials, and a logarithmic correction gives the
failure at the endpoint $\alpha=-13/2$. For $-13/2<\alpha<-6$ we prove closure by
classifying the local polynomial limits of normalized expansions and comparing the
volume of low-value sets with the energy transferred across scales. Both arguments
lead to the same critical value. We also show that $A_\alpha^2(\B_n)$ has reciprocal
closure for every $\alpha$ when $1\le n\le5$, so six is the smallest dimension in
which the answer depends on the weight, and we obtain counterexamples for a general
integrability exponent $p$.
\end{abstract}

\section{Introduction}
Let $X$ be a space of holomorphic functions on the unit ball $\B_n$. We say that $X$ has \emph{reciprocal closure} if every $f\in X$ satisfying $|f(z)|\ge c$ on $\B_n$ for some constant $c>0$ also satisfies $1/f\in X$. For the classical Bergman space this is automatic, because membership depends only on the integrability of the function itself. Once the space imposes boundary regularity, however, boundedness of $1/f$ no longer controls its derivatives or its higher-order boundary norm, and one has to ask whether taking a reciprocal preserves that regularity. With the weight parameter allowed to range over all real values, this is the question
posed by Kehe Zhu as Problem~2 of his lecture \emph{Ten Open Problems}~\cite{Zhu16},
where it is stated as a conjecture for all $0<p<\infty$ and real $\alpha$: if
$f\in A_\alpha^p(\B_n)$ satisfies $|f|\ge c$ on $\B_n$ for some constant $c>0$, must
$1/f\in A_\alpha^p(\B_n)$? As we show below, the answer is not always affirmative.
For $p=2$ counterexamples occur in every dimension $n\ge6$, and in the critical
dimension $n=6$ we determine the exact range: reciprocal closure holds precisely for
$\alpha\le-7$ and $\alpha>-13/2$.

The question is related to, but distinct from, cyclicity and multiplier theory. In a Hilbert space of functions containing the constants, if $f$ is a multiplier, then $1/f$ belongs to the space if and only if $1\in\operatorname{Ran}M_f$; cyclicity only yields the density of polynomial multiples, and density of the range alone does not upgrade an element of the closure of the range to an element of the range. In the Drury--Arveson space $H_d^2$ (the reproducing-kernel space at the center of multivariable operator theory~\cite{arv}), Richter and Sunkes~\cite{rs} proved that if both $f$ and $1/f$ belong to the space, then $f$ is cyclic, and Aleman, Perfekt, Richter, Sundberg and Sunkes~\cite{cyc} showed that if $u$ is cyclic and $u/v\in H^\infty$, then $v$ is cyclic; taking $u=1$ makes every bounded-below $f\in H_d^2$ cyclic. None of this decides whether $1/f$ itself lies in $H_d^2$. Cao, He and Zhu~\cite{CHZJFA} studied spectra and essential spectra of multiplication operators on Hardy--Sobolev spaces, and Hardy--Sobolev spaces and their multipliers are treated in~\cite{CHSCM}. In the present notation the squared norm in the Hardy--Sobolev space with smoothness parameter $s\in\mathbb R$ satisfies
\[
\|f\|^2\asymp\sum_{j\ge0}(1+j)^{2s}\|f^{[j]}\|_{H^2(\B_n)}^2
\]
where $s=0$ gives the Hardy space. Comparing the homogeneous weights shows that this space coincides with $A_\alpha^2(\B_n)$ up to equivalence of norms when $2s=-1-\alpha$. For the norm characterization and this identification, see Zhao and Zhu~\cite{zz}. If $f$ is a multiplier of such a space and $|f|\ge c>0$, then, by the spectral theory of multiplication operators and the description of multipliers in~\cite{CHZJFA,CHSCM}, the operator $M_f$ is invertible; since $f$ is zero-free, its inverse is multiplication by $1/f$, so $1/f$ is again a multiplier and hence belongs to the space. Reciprocal closure is therefore automatic for multipliers. In this paper we do not assume that $f$ is a multiplier, the question is whether $1/f\in A_\alpha^2(\B_n)$ for every $f\in A_\alpha^2(\B_n)$ with $|f|\ge c>0$.

For $f=\sum_{j\ge0}f^{[j]}$, the generalized weighted Bergman norm is equivalent to
\[
 \|f\|_{A_\alpha^2}^2\asymp\sum_{j\ge0}(1+j)^{-1-\alpha}\|f^{[j]}\|_{L^2(\partial\B_n)}^2.
\]
The spaces therefore increase with $\alpha$, but this inclusion alone decides nothing about reciprocal closure: as $\alpha$ varies, both the class of admissible functions and the regularity demanded of their reciprocals change. Earlier results of~\cite{chz} give closure for $\alpha\le -n-1$, and the first-order estimate in Section~\ref{sec:positive} gives it for $\alpha>-3$; in dimensions one and two these ranges cover every $\alpha$. The Drury--Arveson case is $\lambda=n+1+\alpha=1$. Cao, He and Zhang~\cite{chz1} obtained a quantitative reciprocal estimate in dimension six and failure in dimension seven, so six is the largest dimension in this family in which closure can still hold. The present paper determines the full weight range in that critical dimension.

Our main results are as follows.
\begin{thm}\label{mainSix}
The space $A_\alpha^2(\B_6)$ has reciprocal closure if and only if
\[\alpha\in(-\infty,-7]\cup(-13/2,\infty).\]
\end{thm}
\begin{thm}\label{mainLow}
Let $1\le n\le5$. For every $\alpha\in\mathbb R$, the space $A_\alpha^2(\B_n)$ has reciprocal closure.
\end{thm}
\begin{cor}\label{cor:critical-dimension}
The number $6$ is the smallest complex dimension in which reciprocal closure varies with the real parameter $\alpha$.
\end{cor}

In particular, Theorem~\ref{mainSix} shows that reciprocal closure is not monotone in the weight parameter: although $A_\alpha^2(\B_6)$ increases with $\alpha$, closure holds for $\alpha\le-7$, fails on the interval $-7<\alpha\le-13/2$, and holds again for $\alpha>-13/2$.

The six-dimensional threshold $\alpha=-13/2$ is produced by two distinct mechanisms. On the counterexample side, writing $\lambda=7+\alpha$, the transverse homogeneous construction has the critical identity $6=5+2\lambda$. Below equality it yields counterexamples; at equality a logarithmic correction supplies the endpoint counterexample. On the positive side, put $\beta=1-\lambda$ and let $L$ be the horizontal enlargement factor in the local boundary model. The associated depth is enlarged by $L^2$, and a model of weighted degree $k$ has amplitude factor $L^k$. If the low-value set has relative volume $O(L^{-\gamma_k})$, the energy ratio has exponent
\[
 \tau_k=2(5+\beta)-2k-\gamma_k.
\]
In dimension six the local quadratic and quartic models satisfy
\[
 \gamma_2=7,\quad \gamma_4=5,\qquad
 \tau_2=2(5+\beta)-4-7=-1+2\beta=1-2\lambda,
 \quad
 \tau_4=2(5+\beta)-8-5=-3+2\beta.
\]
The quadratic exponent is strictly negative precisely when $\lambda>1/2$, that is, $\alpha>-13/2$; the quartic exponent is already strictly negative throughout the open parameter range. At $\lambda=1/2$ the quadratic comparison loses strict decay, matching the endpoint of the counterexample construction. In dimension five the quadratic exponent is instead $\tau_2=-2\lambda<0$ for every fixed $0<\lambda<1$. Its decay is strict, although not uniform as $\lambda\downarrow0$.

The proof of the positive result has three stages. We first determine the possible zero-free polynomial limits of normalized local expansions. The zero-free property of these limits follows by rescaling to the boundary model and applying the one-variable Hurwitz theorem along complex lines. We then prove a thin-set estimate for the quadratic and quartic local models and carry it over to a spherical energy estimate that compares neighboring scales. The six-dimensional estimate then follows by a contradiction argument in which all parameters are fixed in advance and only the index of the sequence tends to infinity. The same classification of models and the same exponent calculation settle the cases $n=3,4,5$. The negative results use none of this machinery: they rest on exact transverse homogeneous norms, the asymptotics of their coefficients, and, at the endpoint, a separate logarithmic construction.

On the line $n=5+2\lambda$, Theorem~\ref{endpoint} treats $6\le n\le9$. The construction requires $a=\lambda/2\le1$ to control the argument of the radial factor. For $n\ge10$, the corresponding point $\alpha=-(n+7)/2$ is not settled by the results of this paper.

The paper is organized as follows. Section 2 introduces generalized weighted Bergman spaces and proves the positive range. Section 3 constructs the counterexamples for $\lambda>0$ and treats the logarithmic endpoint. Section 4 develops the boundary geometry, local polynomial limits, thin-set bounds, and energy transfer needed for the positive result. Section 5 proves Theorem~\ref{mainSix}, and Section 6 proves Theorem~\ref{mainLow} and its corollary. Section 7 gives the counterexamples for a general integrability exponent $p$, which are independent of the $p=2$ proof.

\paragraph{Structure of the proof.}
Theorem~\ref{mainSix} rests on four inputs, proved independently of one another: the counterexamples of Theorem~\ref{neg} and Corollary~\ref{cor:neg} for $-7<\alpha<-13/2$, the endpoint construction of Theorem~\ref{endpoint} for $\alpha=-13/2$, the implication ``\eqref{DA} implies closure'' proved in Theorem~\ref{pos} for $\alpha\ge-6$, and the estimate~\eqref{eq:six-open-reciprocal} for $-13/2<\alpha<-6$. The first two are explicit constructions and use none of the machinery of Sections~\ref{sec:geom} and~\ref{sec:six}; the third is a slicing argument built on the six-dimensional Drury--Arveson estimate. The technical core is~\eqref{eq:six-open-reciprocal}, which Section~\ref{sec:six} proves in four steps.
\begin{enumerate}
\item \emph{Reduction to a boundary integral.} Lemma~\ref{radial30} controls $1/F$ on the complex radial line through a boundary point by the reciprocal of the quadratic Taylor polynomial of $F$, and Lemma~\ref{chart31} compares the chart integral with the norm $\|\cdot\|_{\HH_{1-\beta,6}}$. Together they reduce~\eqref{eq:six-open-reciprocal} to the bound $\int_{S^{11}}s^2\rho_5^{10+2\beta}\,d\sigma\lesssim_\beta\|F\|_{\HH_{1-\beta,6}}^2$.
\item \emph{Limit polynomials of normalized expansions.} Lemma~\ref{blow32} bounds the total blow-up error over all scales. Lemma~\ref{polyLim} then shows that, after deleting a set of $\mu_i$-measure tending to zero, some subsequence of the renormalized local expansions converges to a polynomial limit of weighted degree $2$ or $4$ whose leading pure normal coefficient is nonzero; the zero-free property of that coefficient is what excludes all higher weighted degrees.
\item \emph{Stationarity of the local model.} Lemma~\ref{bridge33} bounds the mean-square change of the local polynomial between neighboring centers over the anisotropic boxes $Q_h(p)$, and Corollary~\ref{centers} transfers this bound through the energy measure $\mu_i$: for most centers $p$, the local model is stable on a subset of $Q_h(p)$ of almost full surface measure.
\item \emph{Selection and comparison of energy.} Lemma~\ref{select34} extracts the packets of centers carrying a quadratic or quartic model. On each packet, Lemma~\ref{thin28} bounds the relative volume of the low-value set and Lemma~\ref{transferSphereN} moves the energy from the ball to the sphere. The outcome is $\delta A_i\le C_\eta\kappa^{10+2\beta-2k-\gamma_k}A_i$ with $(\gamma_2,\gamma_4)=(7,5)$, which contradicts $\delta A_i>0$ as soon as $10+2\beta-2k-\gamma_k<0$. For $k=4$ this reads $-3+2\beta<0$ and holds in the whole range; for $k=2$ it reads $1-2\lambda<0$, that is, $\alpha>-13/2$.
\end{enumerate}
Section~\ref{sec:low} runs the same scheme with the model degrees allowed in each dimension. In dimension five the quadratic exponent becomes $\tau_2=-2\lambda$, which is strictly negative for every fixed $0<\lambda<1$; what the argument needs is the strictness of the decay, not its uniformity as $\lambda\downarrow0$.

\paragraph{Methods and outlook.}
Two devices organize the argument, and neither is specific to the value $n=6$.

The first is the exact computation of transverse homogeneous norms in $\HH_{\lambda,n}$. It identifies the threshold $n=5+2\lambda$ for the power construction when $0<\lambda\le2$. Section~\ref{orig6} uses the same transverse quadratic polynomial but estimates radial integrals directly, so the argument extends to general $p$.

The second is the comparison of volume and energy on the anisotropic boundary. For a model of weighted degree $k$, magnification by $\kappa$ gives an energy ratio of order at most $\kappa^{2(5+\beta)-2k-\gamma_k}$ under the hypotheses of Lemmas~\ref{transfer29} and~\ref{transferSphereN}. Lemma~\ref{polyLim} restricts the possible limiting degrees to $2$ and $4$. In dimension six, the quadratic model gives the same threshold as the transverse norm computation.

Several questions remain open. On the line $n=5+2\lambda$, the endpoint construction requires $a=\lambda/2\le1$ and hence applies only for $6\le n\le9$. For $n\ge7$, our results leave a gap between the counterexamples and the positive range in Theorem~\ref{pos}. For $p\ne2$, Theorem~\ref{generalp} gives sufficient conditions for failure. Determining the corresponding positive range remains an open problem.

\section{\texorpdfstring{Reciprocal closure of $A_\alpha^2(\B_n)$ for $\alpha\ge-\min\{n,6\}$}{Reciprocal closure for alpha >= -min(n,6)}}\label{sec:positive}

The choice $\lambda=1$ gives the Drury--Arveson space, for its reproducing kernel, monomial norms and operator-theoretic background we refer to~\cite{HartzDA23}.

Let $\B_n$ denote the open unit ball in $\mathbb C^n$, and let $dV_n$ and $d\sigma_n$ be normalized volume and surface measure, respectively. Set $R=\sum_j z_j\partial_{z_j}$. This paper focuses on the case $p=2$, the general $p$ case is treated in the final section. For a nonnegative integer $m$ chosen so that $\alpha+mp>-1$, the space $A_\alpha^p$ is characterized by
\[ |f(0)|^p+\int_{\B_n}|R^mf(z)|^p(1-|z|^2)^{\alpha+mp}\,dV_n(z)<\infty. \]
For $p=2$, the weight of the degree-$j$ term is computed explicitly below.

To compare the homogeneous weights we use the radial-derivative characterization of Zhao and Zhu~\cite{zz}.

Choose a positive integer $m$ such that $2m+\alpha>-1$, and use the norm
\[
 \|h\|_{\alpha,n}^2=|h(0)|^2+\int_{\B_n}|R^mh|^2(1-|z|^2)^{2m+\alpha}\,dV_n.
\]
Write $h=\sum_{j\ge0}h^{[j]}$ for its homogeneous expansion. By orthogonality, the squared sphere norm of the degree-$j$ term, for $j\ge1$, is multiplied by the weight
\[
 n j^{2m}\int_0^1 t^{j+n-1}(1-t)^{2m+\alpha}\,dt
 =n j^{2m} B(j+n,2m+\alpha+1)\asymp (1+j)^{-1-\alpha}.
\]
Here $B(x,y)$ denotes Euler's beta function:
\[
 B(x,y)=\int_0^1t^{x-1}(1-t)^{y-1}\,dt
 =\frac{\Gamma(x)\Gamma(y)}{\Gamma(x+y)},
 \qquad x,y>0.
\]
The final asymptotic equivalence follows from the gamma-ratio asymptotic
\[
 \frac{\Gamma(j+a)}{\Gamma(j+b)}
 \sim j^{a-b},\qquad j\to\infty.
\]
The implicit constants may depend on the fixed parameters. Hence
\begin{equation}\label{weight}
 \|h\|_{\alpha,n}^2\asymp\sum_{j\ge0}(1+j)^{-1-\alpha}\|h^{[j]}\|_{L^2(\sigma_n)}^2.
\end{equation}
Thus, changing $m$ among the integers satisfying the stated condition changes the norm only up to equivalence. All sums of nonnegative terms and all nonnegative integrals are understood in the extended sense and may equal $+\infty$.

For $\alpha>-3$ we may take $m=1$ in the norm above. If $|f|\ge c$ on $\B_n$ for some constant $c>0$, then
\[
 |1/f(0)|\le c^{-2}|f(0)|,\qquad |R(1/f)|=|Rf|/|f|^2\le c^{-2}|Rf|.
\]
Thus $\|1/f\|_{\alpha,n}\le c^{-2}\|f\|_{\alpha,n}$ for this choice of norm.

Set $\lambda=n+1+\alpha>0$, and write $(b)_j=\Gamma(b+j)/\Gamma(b)$. For $\lambda>0$, let $H_{\lambda,n}$ (also denoted by $\HH_{\lambda,n}$) denote the reproducing-kernel Hilbert space on $\mathbb B_n$ with kernel
\[
 K_\lambda(z,w)=(1-\langle z,w\rangle)^{-\lambda}.
\]
For the connection between reproducing kernels and point evaluations, see~\cite{aron}.
The generalized binomial theorem and the multinomial theorem give
\begin{align*}
 K_\lambda(z,w)
 &=\sum_{j=0}^{\infty}\frac{(\lambda)_j}{j!}
 \langle z,w\rangle^j\\
 &=\sum_{j=0}^{\infty}\frac{(\lambda)_j}{j!}
 \sum_{|\beta|=j}\frac{j!}{\beta!}
 z^\beta\overline{w}^{\beta}\\
 &=\sum_{\beta\in\mathbb N_0^n}
 \frac{(\lambda)_{|\beta|}}{\beta!}
 z^\beta\overline{w}^{\beta},
\end{align*}
where $(\lambda)_j$ is the Pochhammer symbol, that is
\[
 (\lambda)_0=1,\qquad
 (\lambda)_j=\lambda(\lambda+1)\cdots(\lambda+j-1)
 =\frac{\Gamma(\lambda+j)}{\Gamma(\lambda)},
 \qquad j\geq1.
\]
Thus, the monomials form an orthogonal basis for $H_{\lambda,n}$, and
\[
 \|z^\beta\|_{H_{\lambda,n}}^2
 =\frac{\beta!}{(\lambda)_{|\beta|}}.
\]
Consequently, for every holomorphic function $f(z)=\sum_\beta a_\beta z^\beta$,
\[
 \|f\|_{H_{\lambda,n}}^2
 =\sum_\beta
 \frac{\beta!}{(\lambda)_{|\beta|}}|a_\beta|^2.
\]

For suitable $\lambda$, the space $H_{\lambda,n}$ is one of several classical spaces of holomorphic functions. With normalized surface measure and weighted volume measure, the identifications below are isometric:

\begin{enumerate}
\item When $\lambda=1$, the reproducing kernel is
 \[
  K_1(z,w)=\frac{1}{1-\langle z,w\rangle},
 \]
and $H_{1,n}$ is the Drury--Arveson space $H_n^2$.

\item When $\lambda=n$, the reproducing kernel is
 \[
  K_n(z,w)=\frac{1}{(1-\langle z,w\rangle)^n},
 \]
and $H_{n,n}$ is the classical Hardy space $H^2(\mathbb B_n)$.

\item When $\lambda=n+1$, the reproducing kernel is
 \[
  K_{n+1}(z,w)=\frac{1}{(1-\langle z,w\rangle)^{n+1}},
 \]
and $H_{n+1,n}$ is the classical Bergman space $A^2(\mathbb B_n)$.

\item More generally, when $\lambda=n+1+\alpha$ with $\alpha>-1$, the reproducing kernel is
 \[
  K_{n+1+\alpha}(z,w)=\frac{1}{(1-\langle z,w\rangle)^{n+1+\alpha}},
 \]
and $H_{n+1+\alpha,n}$ is the weighted Bergman space $A_\alpha^2(\mathbb B_n)$.
\end{enumerate}

Decompose $f$ as
\[
 f=\sum_{j=0}^{\infty}f^{[j]}.
\]
By orthogonality of monomials on the sphere and the identity
\[
 \int_{\partial\mathbb B_n}|z^\beta|^2\,d\sigma_n(z)
 =\frac{\beta!}{(n)_{|\beta|}},
\]
we obtain
\begin{align*}
 \|f\|_{H_{\lambda,n}}^2
 &=\sum_{j=0}^{\infty}
 \frac{(n)_j}{(\lambda)_j}
 \|f^{[j]}\|_{L^2(\sigma_n)}^2\\
 &=\frac{\Gamma(\lambda)}{\Gamma(n)}
 \sum_{j=0}^{\infty}
 \frac{\Gamma(j+n)}{\Gamma(j+\lambda)}
 \|f^{[j]}\|_{L^2(\sigma_n)}^2\\
 &\asymp\sum_{j=0}^{\infty}
 (1+j)^{n-\lambda}
 \|f^{[j]}\|_{L^2(\sigma_n)}^2.
\end{align*}
The last step is Stirling's formula. The beta-integral computation above, on the other hand, yields the following characterization of the norm of $A_\alpha^2(\mathbb B_n)$:
\[
 \|f\|_{A_\alpha^2(\mathbb B_n)}^2
 \asymp\sum_{j=0}^{\infty}
 (1+j)^{-1-\alpha}
 \|f^{[j]}\|_{L^2(\sigma_n)}^2.
\]
Comparing the weights of the degree-$j$ terms in the two norms, we set
\[
 n-\lambda=-1-\alpha.
\]
Thus $\lambda=n+1+\alpha$, and for every $\lambda>0$ the two spaces agree up to equivalence of norms:
\[
 H_{\lambda,n}=A_{\lambda-n-1}^2(\mathbb B_n).
\]
In particular, setting $\lambda=1$ gives
\[
 H_n^2=H_{1,n}=A_{-n}^2(\mathbb B_n).
\]
Therefore, the Drury--Arveson space can be regarded as a special case of generalized weighted Bergman space.

Expanding the kernel $(1-\langle z,w\rangle)^{-\lambda}$ also gives the following exact norm formula for $H_{\lambda,n}$:
\begin{equation}\label{kernel}
 \|h\|_{H_{\lambda,n}}^2=\sum_\beta |h_\beta|^2\frac{\beta!}{(\lambda)_{|\beta|}}
 =\sum_{j\ge0}\frac{(n)_j}{(\lambda)_j}\|h^{[j]}\|_{L^2(\sigma_n)}^2.
\end{equation}

For fixed $\lambda$, a function on a lower-dimensional ball may be regarded as a function on a higher-dimensional ball that ignores the extra coordinates, and formula~\eqref{kernel} shows that this identification is an isometric embedding. It preserves lower bounds and commutes with taking reciprocals.

\begin{lem}[\cite{chz1}]\label{lem}
There is a constant $C>0$ such that for every $g\in H_6^2$ and every $c>0$ with $|g|\ge c$ on $\B_6$, we have $1/g\in H_6^2$ and
\begin{equation}\label{DA}
 \|1/g\|_{H_6^2}\le Cc^{-2}\|g\|_{H_6^2}.
 \end{equation}
\end{lem}
\begin{thm}\label{pos}
Assume~\eqref{DA}. Let $n\ge1$ and $\alpha\ge-\min\{n,6\}$. If $f\in A_\alpha^2(\B_n)$ satisfies $|f|\ge c$ on $\B_n$ for some constant $c>0$, then
\[\|1/f\|_{\alpha,n}\le C_{n,\alpha}c^{-2}\|f\|_{\alpha,n}.\]
\end{thm}
\begin{proof}
Set $d=\min\{n,6\}$. Extending functions of $d$ variables to $\B_6$ by ignoring the remaining coordinates preserves the norm by~\eqref{kernel} and commutes with taking reciprocals. Thus~\eqref{DA} holds in $H_d^2$ with the same constant.

For a holomorphic function $h$ on $\B_n$ and $U\in\mathrm U(n)$, set $h_U(\zeta)=h(U(\zeta,0))$ for $\zeta\in\B_d$. Write $dU$ for Haar probability measure. For each $\xi\in\partial\B_d$, the point $U(\xi,0)$ has distribution $\sigma_n$. Since $(h_U)^{[j]}=(h^{[j]})_U$, Tonelli's theorem gives
\[
 \int_{\mathrm U(n)}\|(h_U)^{[j]}\|_{L^2(\sigma_d)}^2\,dU
 =\int_{\partial\B_d}\int_{\mathrm U(n)}|h^{[j]}(U(\xi,0))|^2\,dU\,d\sigma_d(\xi)
 =\|h^{[j]}\|_{L^2(\sigma_n)}^2.
\]
To pass from the spherical norm to the Drury--Arveson norm, apply~\eqref{kernel} in dimension $d$ with $\lambda=1$. For each homogeneous polynomial $q$ of degree $j$ on $\mathbb C^d$,
\[
 \|q\|_{H_d^2}^2=\frac{(d)_j}{j!}\|q\|_{L^2(\sigma_d)}^2
 =\binom{j+d-1}{d-1}\|q\|_{L^2(\sigma_d)}^2.
\]
By orthogonality and Tonelli's theorem, followed by~\eqref{weight},
\[
 \int_{\mathrm U(n)}\|h_U\|_{H_d^2}^2\,dU
 =\sum_{j\ge0}\binom{j+d-1}{d-1}\|h^{[j]}\|_{L^2(\sigma_n)}^2
 \asymp\|h\|_{-d,n}^2.
\]
This comparison holds even when the quantities are infinite. At $\alpha=-d$, applying it to $f$ shows that $f_U\in H_d^2$ for almost every $U$. Since $|f_U|\ge c$ and $(1/f)_U=1/f_U$, the same comparison for $1/f$ gives
\[
 \|1/f\|_{-d,n}^2\lesssim\int_{\mathrm U(n)}\|1/f_U\|_{H_d^2}^2\,dU
 \le C^2c^{-4}\int_{\mathrm U(n)}\|f_U\|_{H_d^2}^2\,dU
 \lesssim c^{-4}\|f\|_{-d,n}^2.
\]

If $\alpha>-d$, let $h_r(z)=h(rz)$. By \eqref{weight},
\begin{align*}
 \int_0^1\|h_r\|_{-d,n}^2(1-r^2)^{\alpha+d-1}2r\,dr
 &\asymp\sum_{j\ge0}(1+j)^{d-1}B(j+1,\alpha+d)\|h^{[j]}\|_2^2\\
 &\asymp\|h\|_{\alpha,n}^2.
\end{align*}
For each $r<1$, the function $f_r(z)=f(rz)$ is holomorphic on a neighborhood of the closed unit ball and satisfies the same lower bound. Apply the endpoint estimate to $f_r$, square the estimate, and integrate in $r$ using the preceding formula. Since $(1/f)_r=1/f_r$, the resulting bound gives the desired conclusion.
\end{proof}
\section{\texorpdfstring{Counterexamples in $A_{\lambda-n-1}^2(\B_n)$ for $\lambda>0$}{Counterexamples for lambda > 0}}
\begin{thm}\label{neg}
Let $\lambda>0$ and $n>\max\{5+2\lambda,1+4\lambda\}$. Then $A_{\lambda-n-1}^2(\B_n)$ does not have reciprocal closure.
\end{thm}
\begin{proof}
Write $z=(x,y)$, where $x=z_1$, $y=(z_2,\ldots,z_n)$, and put $w=1-x$ and $Q(y)=\sum_{j=2}^n z_j^2$. Expand $Q(y)^k$ as
\[
 Q(y)^k=\sum_{|\beta|=2k}q_\beta y^\beta.
\]
By the multinomial theorem,
\[
 Q(y)^k
 =\left(\sum_{j=1}^{n-1}y_j^2\right)^k
 =\sum_{|\gamma|=k}\frac{k!}{\gamma!}y^{2\gamma}.
\]
Hence $q_\beta=0$ unless $\beta=2\gamma$, in which case $q_{2\gamma}=k!/\gamma!$. Therefore,
\begin{align*}
 \sum_{|\beta|=2k}|q_\beta|^2\beta!
 &=\sum_{|\gamma|=k}
 \left(\frac{k!}{\gamma!}\right)^2(2\gamma)!\\
 &=(k!)^2\sum_{|\gamma|=k}
 \frac{(2\gamma)!}{(\gamma!)^2}\\
 &=(k!)^2\sum_{|\gamma|=k}
 \prod_{j=1}^{n-1}\binom{2\gamma_j}{\gamma_j}.
\end{align*}
On the other hand, from the generalized binomial expansion formula,
\[
 (1-4t)^{-1/2}
 =\sum_{m=0}^{\infty}\binom{2m}{m}t^m,
 \qquad |t|<\frac14.
\]
Raise both sides to the power $n-1$ and use the Cauchy product formula of power series to get
\begin{align*}
 &(1-4t)^{-(n-1)/2}\\
 &\quad=\left(\sum_{m=0}^{\infty}
 \binom{2m}{m}t^m\right)^{n-1}\\
 &\quad=\sum_{k=0}^{\infty}
 \left(\sum_{|\gamma|=k}
 \prod_{j=1}^{n-1}\binom{2\gamma_j}{\gamma_j}
 \right)t^k.
\end{align*}
From the generalized binomial expansion formula,
\[
 (1-4t)^{-(n-1)/2}
 =\sum_{k=0}^{\infty}
 \frac{4^k((n-1)/2)_k}{k!}t^k.
\]
Comparing the coefficients of $t^k$ in the two power series gives
\[
 \sum_{|\gamma|=k}
 \prod_{j=1}^{n-1}\binom{2\gamma_j}{\gamma_j}
 =\frac{4^k((n-1)/2)_k}{k!}.
\]
Consequently,
\[
 \sum_{|\beta|=2k}|q_\beta|^2\beta!
 =4^kk!\left(\frac{n-1}{2}\right)_k.
\]
Choose $a$ so that
\begin{equation}\label{a}
 \frac{2\lambda}{n-1-2\lambda}\le a<\min\{1,\lambda/2\}.
\end{equation}
The denominator is positive. The two strict inequalities in the theorem ensure that the lower endpoint in~\eqref{a} is strictly smaller than both $1$ and $\lambda/2$, so such an $a$ exists. We use the principal branch of the power function on the right half-plane. Define
\[
 \varphi(x,y)=\frac{Q(y)}{2(1-x)},\qquad f(z)=1+w^{-a}(1-\varphi(x,y)).
\]
Since $|Q(y)|\le |y|^2<1-|x|^2\le2|1-x|$, the function $\varphi$ maps $\B_n$ holomorphically into $\D$.

Expanding by the binomial series and using $w=1-x$, we obtain
\[
 w^{-a}=\sum_{j=0}^{\infty}\frac{(a)_j}{j!}x^j,
 \qquad
 Q(y)w^{-a-1}
 =\sum_{j=0}^{\infty}\frac{(a+1)_j}{j!}x^j
   \sum_{\ell=1}^{n-1}y_\ell^2.
\]
By monomial orthogonality and~\eqref{kernel}, for each $j\ge0$ we have
\[
 \|x^j\|_{\mathcal H_{\lambda,n}}^2
 =\frac{j!}{(\lambda)_j},
 \qquad
 \|x^jy_\ell^2\|_{\mathcal H_{\lambda,n}}^2
 =\frac{2!j!}{(\lambda)_{j+2}}.
\]
Because $x^jy_1^2,\ldots,x^jy_{n-1}^2$ are pairwise orthogonal,
\[
 \|x^jQ(y)\|_{\mathcal H_{\lambda,n}}^2
 =\sum_{\ell=1}^{n-1}
   \|x^jy_\ell^2\|_{\mathcal H_{\lambda,n}}^2
 =\frac{2(n-1)j!}{(\lambda)_{j+2}}.
\]
Since monomials with different powers of $x$ are orthogonal, it follows that
\begin{align*}
 \|w^{-a}\|_{\mathcal H_{\lambda,n}}^2
 &=\sum_{j=0}^{\infty}
   \frac{(a)_j^2}{(j!)^2}\frac{j!}{(\lambda)_j}
 =\sum_{j=0}^{\infty}
   \frac{(a)_j^2}{j!(\lambda)_j},\\
 \|Q(y)w^{-a-1}\|_{\mathcal H_{\lambda,n}}^2
 &=2(n-1)\sum_{j=0}^{\infty}
   \frac{(a+1)_j^2}{j!(\lambda)_{j+2}}.
\end{align*}
These identities hold in the extended nonnegative reals, so either side may be infinite.

We now determine when these two series converge. The gamma-ratio asymptotic
\[
 \frac{\Gamma(j+b)}{\Gamma(j+c)}
 \sim j^{b-c}\qquad(j\to\infty),
\]
therefore gives
\[
 \frac{(a)_j^2}{j!(\lambda)_j}
 =\frac{\Gamma(\lambda)}{\Gamma(a)^2}
   \frac{\Gamma(j+a)}{\Gamma(j+1)}
   \frac{\Gamma(j+a)}{\Gamma(j+\lambda)}
 \sim \frac{\Gamma(\lambda)}{\Gamma(a)^2}
   j^{2a-\lambda-1}.
\]
On the other hand, by
\[
 (a+1)_j=\frac{a+j}{a}(a)_j,
 \qquad
 (\lambda)_{j+2}
 =(\lambda)_j(j+\lambda)(j+\lambda+1),
\]
we have
\[
 \frac{(a+1)_j^2}{j!(\lambda)_{j+2}}
 =\frac{(j+a)^2}
 {a^2(j+\lambda)(j+\lambda+1)}
 \frac{(a)_j^2}{j!(\lambda)_j}.
\]
Since the first factor on the right tends to $a^{-2}$, the general terms of both series are comparable to $j^{2a-\lambda-1}$. Therefore, the two series converge if and only if
\[
 2a-\lambda-1<-1,
 \qquad\text{i.e.}\qquad 2a<\lambda.
\]
In particular, when $2a=\lambda$, both series are comparable to the harmonic series and therefore diverge.

The terms of $w^{-a}$ and $Q(y)w^{-a-1}$ have transverse degrees $0$ and $2$, respectively. Their monomial supports are therefore disjoint, so the two summands are orthogonal and no cancellation can improve convergence of the squared norm. Hence $2a<\lambda$ is both necessary and sufficient for the original function to belong to $\mathcal H_{\lambda,n}$.

The same computation shows that the extra decay contributed by the transverse quadratic term in the monomial norm exactly cancels the growth of the coefficients caused by the first-order increase of the normal singularity. This matches the anisotropic dilation structure used below, in which the horizontal variable has weight one and the normal variable has weight two.

We first verify the global lower bound required for the counterexample. Write $w=r e^{i\theta}$. Then $|\theta|<\pi/2$, and
\[
 |\varphi|<\frac{1-|x|^2}{2|w|}=\cos\theta-r/2.
\]
Since $0<a<1$, we have $\cos(a\theta)\ge\cos\theta$. Therefore,
\[
 \operatorname{Re}(e^{ia\theta}f)=\cos(a\theta)+r^{-a}(1-\operatorname{Re}\varphi)
 \ge \cos(a\pi/2)>0.
\]
On the other hand, $\operatorname{Re}w^a>0$, so $|1+w^a|>1$. In the geometric expansion of $1/f$, the ratio satisfies
\[
 \left|\frac{Q(y)}{2w(1+w^a)}\right|=\frac{|\varphi|}{|1+w^a|}<1.
\]
On every compact subset of $\B_n$, the modulus of this ratio is bounded by a constant strictly less than one. The geometric series therefore converges locally uniformly on $\B_n$, giving
\[
 \frac1f=\sum_{k\ge0}Q(y)^kh_k(x),\qquad
 h_k(x)=\frac{w^a}{(2w)^k(1+w^a)^{k+1}}.
\]
Write
\[
 h_k(x)=\sum_{j=0}^{\infty}b_{k,j}x^j.
\]
By the multinomial theorem,
\[
 Q(y)^k
 =\left(\sum_{\ell=1}^{n-1}y_\ell^2\right)^k
 =\sum_{|\nu|=k}\frac{k!}{\nu!}y^{2\nu}.
\]
Consequently,
\[
 Q(y)^kh_k(x)
 =\sum_{j\geq0}\sum_{|\nu|=k}
 b_{k,j}\frac{k!}{\nu!}x^jy^{2\nu}.
\]
Every monomial in $Q(y)^k h_k(x)$ has transverse degree $2k$. Hence terms with distinct values of $k$ have disjoint monomial supports. Since distinct monomials are orthogonal in $\mathcal H_{\lambda,n}$ and the series converges locally uniformly, grouping the nonnegative squared-norm contributions by transverse degree yields
\[
 \left\|\frac1f\right\|_{\mathcal H_{\lambda,n}}^2
 =\sum_{k=0}^{\infty}
 \|Q(y)^kh_k(x)\|_{\mathcal H_{\lambda,n}}^2.
\]
This equation holds in the sense of extended nonnegative real numbers, so there is no need to presuppose $1/f\in\mathcal H_{\lambda,n}$. If $Q^k=\sum_{|\beta|=2k}q_\beta y^\beta$, then
\begin{align*}
 \sum_\beta |q_\beta|^2\beta!
 =4^k k!((n-1)/2)_k=(2k)!\frac{((n-1)/2)_k}{(1/2)_k}.
\end{align*}
Using $(\lambda)_{2k+j}=(\lambda)_{2k}(\lambda+2k)_j$ for $k\ge1$, we obtain
\begin{equation}\label{trans}
 \|Q^kh_k\|_{\HH_{\lambda,n}}^2=
 \frac{(2k)!}{(\lambda)_{2k}}\frac{((n-1)/2)_k}{(1/2)_k}
 \|h_k\|_{\HH_{\lambda+2k,1}}^2.
\end{equation}
By the disk monomial integral, for $b>1$,
\[
 \|h\|_{\HH_{b,1}}^2=\frac{b-1}{\pi}\int_{\D}|h(x)|^2(1-|x|^2)^{b-2}dA(x).
\]
Here $dA$ denotes planar Lebesgue area measure. Substituting $b=\lambda+2k$ gives~\eqref{trans}.

Write $w=r e^{i\theta}$ and $s=\cos\theta-r/2$. Then $1-|x|^2=2r s$, $dA=r\,dr\,d\theta$, and the integral domain is $\Omega=\{ |\theta|<\pi/2,\ 0<r<2\cos\theta\}$. With this substitution, when $k\ge1$, since $2k+\lambda>1$, the norm of the one-dimensional kernel space $\mathcal H_{2k+\lambda,1}$ has the area integral representation
\[
 \|h_k\|_{\mathcal H_{2k+\lambda,1}}^2
 =\frac{2k+\lambda-1}{\pi}
 \int_{\mathbb D}|h_k(x)|^2
 (1-|x|^2)^{2k+\lambda-2}\,dA(x).
\]
From the definition of $h_k$, we obtain
\begin{align*}
 &|h_k(x)|^2(1-|x|^2)^{2k+\lambda-2}dA(x)\\
 &\quad=
 \frac{r^{2a}(2r s)^{2k+\lambda-2}}
 {(2r)^{2k}|1+w^a|^{2k+2}}
 r\,dr\,d\theta\\
 &\quad=2^{\lambda-2}
 \frac{r^{2a+\lambda-1}s^{2k+\lambda-2}}
 {|1+w^a|^{2k+2}}\,dr\,d\theta.
\end{align*}
Therefore, combined with the previous transverse homogeneous norm formula, we have
\begin{align*}
 \|Q^kh_k\|_{\mathcal H_{\lambda,n}}^2
 & = C_k\int_\Omega
 \frac{r^{2a+\lambda-1}s^{2k+\lambda-2}}
 {|1+w^a|^{2k+2}}\,dr\,d\theta,
\end{align*}
where
\[
 C_k=\frac{2^{\lambda-2}}{\pi}
 \frac{4^kk!((n-1)/2)_k}{(\lambda)_{2k}}
 (2k+\lambda-1).
\]
To compute the asymptotic order of this coefficient in $k$, use the identity $(2k)!=4^kk!(1/2)_k$ and rewrite it as
\[
 C_k=\frac{2^{\lambda-2}}{\pi}
 \frac{(2k)!}{(\lambda)_{2k}}
 \frac{((n-1)/2)_k}{(1/2)_k}
 (2k+\lambda-1).
\]
By the gamma-ratio asymptotic formula,
\[
 \frac{(2k)!}{(\lambda)_{2k}}\asymp k^{1-\lambda},
 \qquad
 \frac{((n-1)/2)_k}{(1/2)_k}
 \asymp k^{(n-2)/2}.
\]
Combined with $2k+\lambda-1\asymp k$, we obtain
\[
 C_k\asymp k^{1-\lambda+(n-2)/2+1}
 =k^{(n+2)/2-\lambda}.
\]
Hence
\begin{equation}\label{int}
 \|Q^kh_k\|_{\mathcal H_{\lambda,n}}^2
 \asymp k^{(n+2)/2-\lambda}
 \int_\Omega
 \frac{r^{2a+\lambda-1}s^{2k+\lambda-2}}
 {|1+w^a|^{2k+2}}\,dr\,d\theta.
\end{equation}
The comparison constant here is independent of $k$.

Fix $0<\varepsilon<1/4$ and restrict the integral to
\[0<r<\varepsilon k^{-1/a},\qquad |\theta|<\varepsilon k^{-1/2}.\]
Since $a<1$, we have $1-s\le(\theta^2+r)/2\le C/k$ and $|1+w^a|\le1+\varepsilon^a/k$. Thus, for sufficiently large $k$, the region lies in $\Omega$, and the ratio of the power of $s$ to the denominator in~\eqref{int} is bounded below by a positive constant independent of $k$. It follows that
\begin{align*}
 \|Q^kh_k\|_{\HH_{\lambda,n}}^2
 &\gtrsim k^{(n+2)/2-\lambda} k^{-1/2} k^{-(2a+\lambda)/a}\\
 &=k^{(n-3)/2-\lambda-\lambda/a}.
\end{align*}
By~\eqref{a}, the final exponent is at least $-1$. If it equals $-1$, the resulting series is harmonic; if it is larger than $-1$, the series also diverges. Thus transverse orthogonality shows that the squared norm of the reciprocal dominates a divergent series of these lower bounds.
\end{proof}

\begin{cor}\label{cor:neg}
For $-7<\alpha<-13/2$, the space $A_\alpha^2(\B_6)$ does not have reciprocal closure.
\end{cor}
\begin{proof}
In this case, $0<\lambda=7+\alpha<1/2$, so the two strict inequalities of Theorem~\ref{neg} are established.
\end{proof}
For example, take $\lambda=1/4$, $\alpha=-27/4$, and $a=1/9$. The function
\[
 f(z)=1+(1-z_1)^{-1/9}\left(1-\frac{z_2^2+\cdots+z_6^2}{2(1-z_1)}\right)
\]
has modulus at least $\cos(\pi/18)$. For the two nonconstant terms of the original function, the summands of the squared-norm series are both comparable to \(j^{2a-1-\lambda}\). Since
\[
2a-1-\lambda=-\frac{37}{36}<-1,
\]
both series converge, so \(f\in\mathcal H_{\lambda,6}\). The squared norm of the transverse component of the reciprocal is at least a positive constant times $k^{-1}$, hence the corresponding series diverges.

When $n=6$ and $\lambda=1/2$, condition~\eqref{a} would require both $a\ge1/4$ and $a<1/4$, which is impossible. To construct a counterexample at this endpoint, both the radial factor and the transverse series must be modified simultaneously.
\begin{thm}\label{endpoint}
Let $n\in\{6,7,8,9\}$, $\lambda=(n-5)/2$, and $\alpha=\lambda-n-1=-(n+7)/2$. There exists a function $f\in A_\alpha^2(\B_n)$ bounded below in modulus on $\B_n$ such that $1/f\notin A_\alpha^2(\B_n)$. In dimension six, this result and the preceding corollary give failure of reciprocal closure throughout $-7<\alpha\le-13/2$.
\end{thm}
\begin{remark}
The restriction $n\le9$ comes from the last step of the proof, which uses $\lambda\le2$.
\end{remark}
\begin{proof}
We use the norm in~\eqref{kernel} and retain the notation $w=1-x=r e^{i\theta}$, $s=\cos\theta-r/2$, and $\Omega$ from the preceding proof. Set $\zeta=Q(y)/(2w)$, so that $|\zeta|<1$. For a locally uniformly convergent expansion $H=\sum_{k\ge0}b_k(w)\zeta^k$ with holomorphic coefficients, we claim that
\begin{equation}\label{norm}
\|H\|^2\asymp \|b_0(1-\cdot)\|_{\HH_{\lambda,1}}^2+
\int_\Omega r^{\lambda-1}\sum_{k\ge1} k^{7/2}|b_k(w)|^2s^{2k+\lambda-2}\,dr\,d\theta.
\end{equation}
Indeed, set $g_k(x)=b_k(1-x)/[2(1-x)]^k$ and $H_{2k}=g_kQ^k$. These terms are orthogonal by transverse degree, and $H_0$ contributes the first term in~\eqref{norm}. For $k\ge1$, apply~\eqref{trans} with $h_k=g_k$ and use the disk norm formula with $\mu=\lambda+2k>1$ to obtain
\[
 \|g_k\|_{\HH_{\mu,1}}^2=\frac{\mu-1}{\pi}\int_{\D}
 \frac{|b_k(1-x)|^2}{|2(1-x)|^{2k}}(1-|x|^2)^{2k+\lambda-2}\,dA(x).
\]

Under the change of variables $w=1-x=r e^{i\theta}$, $1-|x|^2=2r\cos\theta-r^2=2r s$, the condition $|x|<1$ corresponds exactly to the domain $\Omega$. Also $dA(x)=r\,dr\,d\theta$, so
\[
 \frac{(2r s)^{2k+\lambda-2}}{(2r)^{2k}}r\,dr\,d\theta
 =2^{\lambda-2}r^{\lambda-1}s^{2k+\lambda-2}\,dr\,d\theta.
\]
The factors $r^{2k}$ in the numerator and denominator cancel. Hence
\[
 \|H_{2k}\|_{\HH_{\lambda,n}}^2=C_{n,\lambda,k}\int_\Omega
 |b_k(w)|^2r^{\lambda-1}s^{2k+\lambda-2}\,dr\,d\theta,
\]
where
\[
 C_{n,\lambda,k}=\frac{2^{\lambda-2}}{\pi}(2k+\lambda-1)
 \frac{4^kk!((n-1)/2)_k}{(\lambda)_{2k}}.
\]

To compute the asymptotic order of $C_{n,\lambda,k}$ in $k$, we split the product $(\lambda)_{2k}=\prod_{j=0}^{2k-1}(\lambda+j)$ into two groups according to the parity of $j$, obtaining
\begin{align*}
 (\lambda)_{2k}
 &=\prod_{j=0}^{k-1}(\lambda+2j)
   \prod_{j=0}^{k-1}(\lambda+2j+1)\\
 &=2^k\prod_{j=0}^{k-1}\left(\frac{\lambda}{2}+j\right)
   2^k\prod_{j=0}^{k-1}\left(\frac{\lambda+1}{2}+j\right)\\
 &=4^k\left(\frac{\lambda}{2}\right)_k
       \left(\frac{\lambda+1}{2}\right)_k.
\end{align*}
Therefore, using the gamma-ratio asymptotic formula and $k!=(1)_k$,
\[
 \frac{\Gamma(k+a)}{\Gamma(k+b)}\sim k^{a-b}
 \qquad(k\to\infty),
\]
we obtain, for fixed $n,\lambda$ and all $k\ge1$,
\begin{align*}
 C_{n,\lambda,k}
 &\asymp k\frac{4^kk!((n-1)/2)_k}{(\lambda)_{2k}}\\
 &=k\frac{(1)_k}{(\lambda/2)_k}
    \frac{((n-1)/2)_k}{((\lambda+1)/2)_k}\\
 &\asymp k\cdot k^{1-\lambda/2}
    \cdot k^{(n-2-\lambda)/2}\\
 &=k^{(n+2)/2-\lambda}.
\end{align*}
In particular, on the critical line $n=5+2\lambda$ considered in this section, the exponent above becomes
\[
 \frac{n+2}{2}-\lambda
 =\frac{5+2\lambda+2}{2}-\lambda
 =\frac72.
\]
The Taylor expansion of $H$ at the origin is
\[
 H(x,y)=\sum_{j\ge0}\sum_{\nu\in\mathbb N_0^{n-1}}c_{j,\nu}x^jy^\nu,
 \qquad H^{(N)}=\sum_{k=0}^N H_{2k}.
\]
Take a polydisk centered at the origin whose closure is contained in $\B_n$. Since $H^{(N)}$ agrees with $H$ on this closed polydisk, the multivariate Cauchy integral formula gives, for each fixed $j,\nu$,
\[
 c_{j,\nu}=\frac{1}{j!\nu!}\lim_{N\to\infty}
 \partial_x^j\partial_y^\nu H^{(N)}(0,0).
\]
From the Taylor expansions about the origin, note
\[
 Q(y)^k=\sum_{|\gamma|=k}\frac{k!}{\gamma!}y^{2\gamma},
 \qquad
 \frac{b_k(w)}{(2w)^k}=\sum_{j=0}^{\infty}a_{j,k}x^j,
 \qquad w=1-x.
\]
Multiplying these two expansions, we obtain
\[
 H_{2k}(x,y)
 =\sum_{j=0}^{\infty}\sum_{|\gamma|=k}
 a_{j,k}\frac{k!}{\gamma!}x^jy^{2\gamma}.
\]
Every monomial in $H_{2k}$ is of the form $x^j y^{2\gamma}$ with $|\gamma|=k$. Thus its total degree in the transverse variables is exactly $2k$. Distinct values of $k$ therefore give disjoint monomial supports. In particular, $H_0$ depends only on $x$. Consequently, if $\nu=2\gamma$, only the term with $k=|\gamma|$ contributes to the coefficient of $x^j y^\nu$; once $N\ge k$, that coefficient is unchanged in $H^{(N)}$. If any component of $\nu$ is odd, the coefficient is zero in every partial sum. Hence
\[
 c_{j,\nu}=\begin{cases}
 a_{j,k}\,k!/\gamma!,&\nu=2\gamma,\quad k=|\gamma|,\\
 0,&\nu\text{ has at least one odd component}.
 \end{cases}
\]

Substituting this coefficient into the expansion of $H$ and grouping by $k=|\gamma|$, we obtain
\[
\begin{aligned}
 \|H\|_{\HH_{\lambda,n}}^2
 &=\sum_{j\ge0}\sum_{\nu\in\mathbb N_0^{n-1}}
 |c_{j,\nu}|^2\frac{j!\nu!}{(\lambda)_{j+|\nu|}}\\
 &=\sum_{k\ge0}\sum_{j\ge0}\sum_{|\gamma|=k}
 |a_{j,k}|^2\left(\frac{k!}{\gamma!}\right)^2
 \frac{j!(2\gamma)!}{(\lambda)_{j+2k}}\\
 &=\sum_{k\ge0}\|H_{2k}\|_{\HH_{\lambda,n}}^2.
\end{aligned}
\]
Each nonzero Taylor coefficient corresponds to exactly one value of $k$. Terms from distinct values of $k$ cannot produce cross terms, because their transverse degrees differ. Since all terms in the norm series are nonnegative, grouping them by $k$ preserves the sum; the grouped partial sums increase to the full series.

We first separate the terms of transverse degree zero. Since $H_0(x,y)=b_0(1-x)$ depends only on $x$, the monomial norm formula gives
\[
 Z_0:=\|H_0\|_{\HH_{\lambda,n}}^2
 =\|b_0(1-\cdot)\|_{\HH_{\lambda,1}}^2.
\]
For $k\ge1$, we have $2k+\lambda>1$, so the one-dimensional weighted area formula applies. Recall that
\[
 I_k(r,\theta)
 =r^{\lambda-1}|b_k(r e^{i\theta})|^2
  s^{2k+\lambda-2},
 \qquad s=\cos\theta-r/2.
\]
Combining the preceding integral formula with the decomposition by transverse degree gives
\[
 \|H\|_{\HH_{\lambda,n}}^2
 =Z_0+\sum_{k=1}^{\infty}C_{n,\lambda,k}
 \int_\Omega I_k(r,\theta)\,dr\,d\theta.
\]
Within $\Omega$, $r>0$ and $s>0$, so each $C_{n,\lambda,k}I_k$ is a non-negative measurable function. Tonelli's theorem lets us interchange the sum and the integral, giving
\[
 \|H\|_{\HH_{\lambda,n}}^2
 =Z_0+\int_\Omega\left(
 \sum_{k=1}^{\infty}C_{n,\lambda,k}I_k(r,\theta)
 \right)dr\,d\theta.
\]
The identity holds in the extended nonnegative reals; in particular, either side may be infinite.

The coefficient estimate established above now yields a two-sided comparison that will be useful below. For fixed $n$ and $\lambda$, uniformly for all $k\ge1$,
\[
 C_{n,\lambda,k}\asymp k^{(n+2)/2-\lambda}.
\]
The comparison constants are independent of $k$. In particular, on the critical line $n=5+2\lambda$,
\[
 C_{n,\lambda,k}\asymp k^{7/2}.
\]
Because every summand is nonnegative, we may apply this comparison term by term inside the integral and sum. Thus
\[
 \|H\|_{\HH_{\lambda,n}}^2
 \asymp Z_0+\int_\Omega
 \sum_{k=1}^{\infty}k^{7/2}I_k(r,\theta)
 \,dr\,d\theta.
\]
This two-sided comparison remains valid in the extended nonnegative reals.

When $n=5+2\lambda$, there is a constant $0<c\le C<\infty$ independent of $k$, such that for every $k\ge1$ we have $ck^{7/2}\le C_{n,\lambda,k}\le Ck^{7/2}$. Set
\[
 J=\int_\Omega r^{\lambda-1}\sum_{k=1}^{\infty}
 k^{7/2}|b_k(r e^{i\theta})|^2s^{2k+\lambda-2}\,dr\,d\theta.
\]
Comparing the integrands term by term gives
\[
 \min\{1,c\}(Z_0+J)\le\|H\|_{\HH_{\lambda,n}}^2
 \le\max\{1,C\}(Z_0+J).
\]
This proves~\eqref{norm}. In particular, suppose that $f$ is zero-free and that $H=1/f$ has the locally uniformly convergent expansion above, grouped by transverse degree. If either $Z_0$ or $J$ is infinite, the lower bound implies that $1/f\notin\HH_{\lambda,n}$. Conversely, if both quantities are finite, the upper bound gives $1/f\in\HH_{\lambda,n}$.

Set $a=\lambda/2\in[1/4,1]$ and $A=2e^4$. We use the principal branches of the logarithm and complex powers. Define
\[
 L=\log\frac{A}{w},\qquad \ell=\operatorname{Re}L=\log\frac{A}{r}.
\]
Since $w=r e^{i\theta}$ and $|\theta|<\pi/2$, throughout $\Omega$ we have
\[
 L=\log\frac{A}{r}-i\theta=\ell-i\theta.
\]
Since $0<r<2$, $\ell>\log(A/2)=4$.
\[
 u=w^aL^{3/5},\quad P(t)=\sum_{k\ge2}\frac{1-t^k}{k^2(\log k)^{3/5}},\qquad f=1+P(\zeta)/u.
\]
Since $L=\ell-i\theta$, the term $(3/5)\arg L$ has sign opposite to $\theta$ when $\theta\ne0$ and modulus at most $3|\theta|/20$. As $a\ge1/4$, we obtain $|\arg u|\le a|\theta|$. Each summand of $P(\zeta)$ has nonnegative real part. Hence for $a<1$,
\[
 |f|=\frac{|u+P(\zeta)|}{|u|}\ge\frac{\operatorname{Re}(u+P(\zeta))}{|u|}
 \ge\frac{\operatorname{Re}u}{|u|}\ge\cos(a\pi/2)>0.
\]
For $a=1$, the same argument gives $|f|\ge1/2$ when $|\theta|\le\pi/3$. It remains to consider $\pi/3\le|\theta|<\pi/2$. For $(x,y)\in\B_n$, the triangle inequality gives
\[
 |Q(y)|\leq\sum_{j=1}^{n-1}|y_j|^2
 =|y|^2<1-|x|^2=2r\cos\theta-r^2.
\]
Therefore,
\[
 |\zeta|=\frac{|Q(y)|}{2|w|}
 <\frac{1-|x|^2}{2r}
 =\cos\theta-\frac{r}{2}
 =s\leq\cos\theta\leq\frac12.
\]
For each $k\ge2$,
\[
 \operatorname{Re}(1-\zeta^k)
 \geq1-|\zeta|^k>0,
\]
so every term in the series for $\operatorname{Re}P(\zeta)$ is nonnegative. Keeping only the term with $k=2$ gives
\begin{align*}
 \operatorname{Re}P(\zeta)
 &=\sum_{k=2}^{\infty}
 \frac{1-\operatorname{Re}\zeta^k}
 {k^2(\log k)^{3/5}}\\
 &\geq\frac{1-\operatorname{Re}\zeta^2}
 {4(\log2)^{3/5}}\\
 &\geq\frac{1-|\zeta|^2}{4(\log2)^{3/5}}\\
 &\geq\frac{3}{16(\log2)^{3/5}}=:m>0.
\end{align*}
Moreover, $M=\sup_{\Omega}|u|<\infty$, since $r(\ell+\pi/2)^{3/5}\to0$ as $r\to0$. Hence $|f|\ge\min\{1/2,m/M\}>0$.

We first apply~\eqref{norm} to $H=f$. Put $g(x)=1/u(1-x)$. For any holomorphic $v$ on $\D$,
\[
 \|v\|_{\HH_{\lambda,1}}^2\asymp |v(0)|^2+
 \int_\D |v'(x)|^2(1-|x|^2)^\lambda\,dA(x).
\]
Indeed, by orthogonality the integral assigns to $x^j$, $j\ge1$, the weight $\pi j^2 B(j,\lambda+1)\asymp j^{1-\lambda}\asymp j!/(\lambda)_j$. Since $|g'(x)|\lesssim r^{-a-1}\ell^{-3/5}$, $1-|x|^2\le2r$, and $2a=\lambda$, we obtain
\[
 \int_\D |g'(x)|^2(1-|x|^2)^\lambda\,dA(x)
 \lesssim\int_0^2\frac{dr}{r\ell^{6/5}}<\infty.
\]
Thus the term of transverse degree zero in $f$, namely $1+P(0)g(x)$, belongs to $\HH_{\lambda,1}$. The coefficient of $\zeta$ vanishes. For $k\ge2$ the coefficient of $\zeta^k$ is $-g(x)/(k^2(\log k)^{3/5})$. Since $s^{2k+\lambda-2}\le(\cos\theta)^k\le e^{-k\theta^2/2}$, the angular integral is $O(k^{-1/2})$. The remaining terms in~\eqref{norm} are therefore bounded in sum by
\[
 C\int_0^2\frac{dr}{r\ell^{6/5}}\sum_{k\ge2}\frac1{k(\log k)^{6/5}}<\infty.
\]
This proves $f\in\HH_{\lambda,n}$.

For the reciprocal, regard $w$ and $t$ as independent variables. On $D_w\times\D$, where $D_w=\{w:|1-w|<1\}$, we have $\operatorname{Re}(u(w)+P(t))>0$. Hence the function
\[
 G(w,t)=\frac{u(w)}{u(w)+P(t)}=\sum_{k=0}^\infty c_k(w)t^k
\]
is jointly holomorphic.
Each coefficient $c_k$ is holomorphic on $D_w$, and the series converges locally uniformly on $D_w\times\mathbb D$. The map
\[
 (x,y)\longmapsto
 \left(1-x,\frac{Q(y)}{2(1-x)}\right)
\]
maps $\mathbb B_n$ holomorphically into $D_w\times\mathbb D$. After substituting $t=\zeta$, the resulting series converges locally uniformly on $\mathbb B_n$, so the transverse homogeneous norm formula above applies. More explicitly, for any compact set $K\subset\mathbb B_n$, choose $R_0<1$ such that $|\zeta|<R_0$ on $K$. The projection of $K$ onto the $w$-coordinate is compact in $D_w$, so $G$ is bounded by some $M$ on the product of this projection with $|t|=R_0$. Cauchy's formula gives $|c_k(w)|\le MR_0^{-k}$ there. Thus the Taylor series converges uniformly on $K$ after substituting $t=\zeta$. By uniqueness of the locally uniform expansion of $1/f$, the coefficients in~\eqref{norm} are $b_k=c_k$.

In particular, for $H=1/f$ the constant coefficient in~\eqref{norm} is
\[
 b_0(w)=c_0(w)=\frac{u(w)}{u(w)+P(0)},\qquad
 b_0'(w)=\frac{P(0)u'(w)}{(u(w)+P(0))^2}.
\]
To check its norm, write $v(x)=b_0(1-x)=(1+P(0)g(x))^{-1}$. Since $\operatorname{Re}g>0$ and $P(0)>0$, we have $|1+P(0)g|\ge1$. Thus
\[
 |v'(x)|=\frac{P(0)|g'(x)|}{|1+P(0)g(x)|^2}\le P(0)|g'(x)|.
\]
The derivative characterization above gives $Z_0=\|v\|_{\HH_{\lambda,1}}^2<\infty$. We now prove divergence of the sum over positive transverse degrees.

Let $0<h<1/6$ and $j=1,2,3$. We now determine the leading order of $P(1-jh)$. Recall the definitions
\[
 p_k=\frac1{k^2(\log k)^{3/5}},\qquad N=\lfloor1/h\rfloor,\qquad
 P_N(t)=\sum_{k=2}^N p_k(1-t^k).
\]
Here $N\le1/h<N+1$. We split the series at $N$ into a finite sum and a tail:
\[
 P(1-jh)=\underbrace{\sum_{k=2}^N p_k[1-(1-jh)^k]}_{P_N(1-jh)}
 +\underbrace{\sum_{k>N}p_k[1-(1-jh)^k]}_{P(1-jh)-P_N(1-jh)}.
\]
The cutoff is determined by the size of $kh$. For $k\le N$, we have $kh\le1$ and can extract the leading term $jkh$. For the tail $k>N$, where $kh>1$, we do not use this Taylor expansion. Since $h$ is sufficiently small, $0<1-jh<1$ for each $j=1,2,3$, and hence
\[
 0\leq 1-(1-jh)^k\leq1.
\]
The integral test therefore gives
\begin{align*}
 0&\leq\sum_{k=N+1}^{\infty}
 \frac{1-(1-jh)^k}{k^2(\log k)^{3/5}}\\
 &\leq\sum_{k=N+1}^{\infty}
 \frac1{k^2(\log k)^{3/5}}\\
 &\leq\frac1{(\log N)^{3/5}}
 \int_N^\infty\frac{dx}{x^2}\\
 &=\frac1{N(\log N)^{3/5}}
 =O\left(\frac{h}{(\log(1/h))^{3/5}}\right)
 =o(h).
\end{align*}

Expanding $(1-x)^k$ about $0$: on $0\le x\le jh$ its second derivative lies between $0$ and $k(k-1)$, hence
\[
 0\le jkh-[1-(1-jh)^k]\le \tfrac12 k(k-1)j^2h^2.
\]
Because $p_k\le C k^{-2}$, the error of the finite sum and that of the tail satisfy, respectively,
\[
 \left|P_N(1-jh)-jh\sum_{k=2}^N kp_k\right|
 \le C h^2\sum_{k=2}^N k^2p_k\le C h^2N\le Ch,
\]
\[
 0\le P(1-jh)-P_N(1-jh)\le C\sum_{k>N}k^{-2}\le C/N\le 2Ch.
\]
Comparing the sum with the integral of this decreasing function gives
\[
 \sum_{k=2}^N kp_k=\int_2^N\frac{dx}{x(\log x)^{3/5}}+O(1)
 =\frac52(\log N)^{2/5}+O(1).
\]
Because $\log N\sim\log(1/h)$ and $O(h)=o(h(\log(1/h))^{2/5})$, the combination is
\[
 P(1-jh)=jh\sum_{k=2}^N kp_k+O(h)\sim\frac52 jh(\log(1/h))^{2/5}.
\]

To make $P(1-jh)/u$ tend to a nonzero finite value, choose the scale $h$ so that
\[
 h\left(\log\frac1h\right)^{2/5}
 \quad\text{and}\quad
 r^a\ell^{3/5}
\]
have the same asymptotic magnitude. To do this, let $h=r^a\ell^\gamma$, where $\gamma$ is a real parameter to be determined. Since $\ell=\log(A/r)$,
\[
 \log\frac1h
 =a\ell-a\log A-\gamma\log\ell
 \sim a\ell\qquad(r\to0).
\]
Therefore,
\[
 h\left(\log\frac1h\right)^{2/5}
 \sim a^{2/5}r^a\ell^{\gamma+2/5}.
\]
Comparing this with $r^a\ell^{3/5}$, the two quantities have the same order only if
\[
 \gamma+\frac25=\frac35,
 \qquad\text{i.e.}\qquad \gamma=\frac15.
\]
Accordingly, take
\[
 h=r^a\ell^{1/5}.
\]
Then
\[
 \frac{h(\log(1/h))^{2/5}}
 {r^a\ell^{3/5}}
 \longrightarrow a^{2/5}.
\]
From $u=w^aL^{3/5}$ and $L=\ell-i\theta$, we have
\[
 \frac{u}{r^a\ell^{3/5}}=e^{ia\theta}\left(1-\frac{i\theta}{\ell}\right)^{3/5}.
\]
Now restrict $\theta$ to the range $|\theta|\le\sqrt h/2$. When $r\to0$, $h=r^a\ell^{1/5}\to0$ and $\ell\to\infty$, so
\[
 |\theta|\le\frac{\sqrt h}{2}\to0,\qquad
 \frac{|\theta|}{\ell}\le\frac{\sqrt h}{2\ell}\to0.
\]
Therefore, $u/(r^a\ell^{3/5})\to1$ uniformly in this corner region. Combining this with the asymptotic formula for $P(1-jh)$ and the choice of $h$, and setting $B=\tfrac52 a^{2/5}>0$, we obtain, uniformly in the same corner region, for $j=1,2,3$,
\[
 \frac{P(1-jh)}{u}\longrightarrow Bj,\qquad
 G(w,1-jh)=\frac{1}{1+P(1-jh)/u}\longrightarrow\frac{1}{1+Bj}.
\]

\[
 D_k=(1-h)^k-2(1-2h)^k+(1-3h)^k.
\]
A direct substitution gives $D_0=D_1=0$. Since $h\to0$, when $r$ is sufficiently small, we have
\[
 0<1-3h<1-2h<1-h<1.
\]
Therefore, $1-h,1-2h,1-3h$ are three equally spaced points on the real axis inside the unit disk. The Taylor series for $G(w,t)$ converges absolutely at these points, so the corresponding values may be subtracted term by term, giving
\[
 \sum_{k\ge2}c_k(w)D_k
 =G(w,1-h)-2G(w,1-2h)+G(w,1-3h).
\]
Consequently,
\[
 \begin{aligned}
 \sum_{k\ge2}c_k(w)D_k
 &\longrightarrow \frac1{1+B}-\frac2{1+2B}+\frac1{1+3B}\\
 &=\frac{2B^2}{(1+B)(1+2B)(1+3B)}>0.
 \end{aligned}
\]
This is the strict-convexity estimate obtained by comparing the values at three equally spaced points. From the uniform convergence, assuming that $r$ is sufficiently small, the modulus of the sum is at least half of this positive limit, that is, $|\sum_{k\ge2}c_k(w)D_k|\gtrsim1$.

To apply this lower bound to the weighted sum of squares in \eqref{norm}, also compare $1-h$ with $s$. Since $r/h=r^{1-a}\ell^{-1/5}$, the power factor goes to zero when $a<1$; when $a=1$, we still have $\ell^{-1/5}\to0$. Thus $r=o(h)$. Also $1-\cos\theta\le\theta^2/2\le h/8$, so $1-s\le h/8+r/2\le h/2$. For $k\ge2$, integrating the second derivative of $t^k$ twice over two intervals of length $h$ gives $|D_k|\le k(k-1)h^2(1-h)^{k-2}$; we also have $|D_k|\le4(1-h)^k$. Since $(1-h)/s\le 1-h/2$, combining the estimates yields
\[ |D_k|s^{-k}\le C\min\{k^2h^2,1\}e^{-kh/2}.\]
Therefore, splitting the sum at $k=1/h$, we obtain
\[
 \sum_{k\ge2}k^{-7/2}|D_k|^2s^{-2k}\lesssim h^4\sum_{k\le1/h} k^{1/2}+\sum_{k>1/h}k^{-7/2}\lesssim h^{5/2}.
\]
We now apply the Cauchy--Schwarz inequality to convert this lower bound for the second-order difference into the required lower bound for the weighted sum of squares. Indeed, $c_k(w)D_k$ decomposes into
\[
 c_k(w)D_k
 =\bigl(k^{7/4}c_k(w)s^k\bigr)
  \bigl(k^{-7/4}D_ks^{-k}\bigr).
\]
From the two estimates obtained above, we obtain
\begin{align*}
 1
 &\lesssim\left|\sum_{k\ge2}c_k(w)D_k\right|^2\\
 &\leq
 \left(\sum_{k\ge2}k^{7/2}|c_k(w)|^2s^{2k}\right)
 \left(\sum_{k\ge2}k^{-7/2}|D_k|^2s^{-2k}\right)\\
 &\lesssim h^{5/2}
 \sum_{k\ge2}k^{7/2}|c_k(w)|^2s^{2k}.
\end{align*}
Here we first apply the Cauchy--Schwarz inequality to the finite sum and then let the upper limit of summation tend to infinity. Therefore, uniformly in the corner region of $|\theta|\leq\sqrt h/2$
\[
 \sum_{k\ge2}k^{7/2}|c_k(w)|^2s^{2k}
 \gtrsim h^{-5/2}.
\]

On the other hand, the assumptions of this theorem give $\lambda\le2$ and $0<s<1$, so $s^{\lambda-2}\ge1$. The transverse homogeneous norm formula~\eqref{norm}, together with the nonnegativity of the integrand, therefore yields the following estimate for $0<r<r_0$ and $|\theta|\le\sqrt h/2$:
\begin{align*}
 \left\|\frac1f\right\|_{\HH_{\lambda,n}}^2
 &\gtrsim
 \int_0^{r_0}r^{\lambda-1}
 \int_{-\sqrt h/2}^{\sqrt h/2}
 s^{\lambda-2}
 \sum_{k\ge2}k^{7/2}|c_k(w)|^2s^{2k}
 \,d\theta\,dr\\
 &\gtrsim
 \int_0^{r_0}r^{\lambda-1}
 \int_{-\sqrt h/2}^{\sqrt h/2}
 h^{-5/2}\,d\theta\,dr\\
 &=\int_0^{r_0}r^{\lambda-1}h^{-2}\,dr\\
 &=\int_0^{r_0}
 \frac{dr}{r\ell^{2/5}}\\
 &=\int_{\log(A/r_0)}^\infty
 \frac{dv}{v^{2/5}}
 =\infty.
\end{align*}
In the third line the angular interval contributes the factor $\sqrt h$; the fourth line uses $h=r^a\ell^{1/5}$ and $2a=\lambda$; the last line is the change of variables $v=\ell=\log(A/r)$. This proves that $1/f\notin\HH_{\lambda,n}$.
\end{proof}
Corollary~\ref{cor:neg} gives the range $-7<\alpha<-13/2$ in which reciprocal closure fails in dimension $6$, and Theorem~\ref{endpoint} extends the parameter to the critical point $\alpha=-13/2$.
\section{Boundary geometry and local energy comparison}\label{sec:geom}

Near the sphere, a normal depth $r^2$ corresponds to a complex tangential scale $r$ (see~\cite{SteinBoundary72}). After a unitary change of coordinates, write $z=(ru,1-r^2w)$ near the last coordinate vector in $\mathbb C^6$. Since
\[
 1-|z|^2=r^2(2\operatorname{Re}w-|u|^2-r^2|w|^2),
\]
the limiting domain is $\mathcal D=\{(u,w):2\operatorname{Re}w>|u|^2\}$. Parametrize its boundary by $(v,w_\omega)$, where
\[
 \omega=(v,t)\in\mathbb C^5\times\mathbb R,\qquad w_\omega=|v|^2/2+it,\qquad d\omega=dV_{10}(v)\,dt.
\]
The Heisenberg dilations $\delta_b(v,t)=(bv,b^2t)$ satisfy $w_{\delta_b\omega}=b^2w_\omega$. Thus the homogeneous dimension is $12$ (see~\cite{FS82HG}), and for $b>0$ the boxes
\[
 B_b=\{(v,t):|v|<b,\ |t|<b^2\}=\delta_b(B_1)
\]
have Lebesgue measure $|B_b|=b^{12}|B_1|$. The weights also reflect the bracket relation $[\partial_{x_j}-y_j\partial_t,\partial_{y_j}+x_j\partial_t]=2\partial_t$ for $v_j=x_j+iy_j$ (see~\cite{hor}).

The translation $T_\omega(u,w)=(v+u,w_\omega+w+\bar v\cdot u)$ preserves $\mathcal D$ and its boundary, since
\[
 2\operatorname{Re}(w_\omega+w+\bar v\cdot u)-|v+u|^2=2\operatorname{Re}w-|u|^2.
\]
For a polynomial $P$, define its translated components by
\[
 P(T_\omega(ru,r^2w))=\sum_{j\ge0}r^j(J_jP(\omega))(u,w),\qquad
 (J_jP(\omega))(u,w)=\sum_{|\nu|+2\ell=j}a_{\nu,\ell}(\omega)u^\nu w^\ell.
\]
Write $P(\omega)=J_0P(\omega)=P(v,w_\omega)$. We use the coefficient norm
\[
 \|J_jP(\omega)\|=\max_{|\nu|+2\ell=j}|a_{\nu,\ell}(\omega)|.
\]
The two identities
\[
 J_1(aw)(\omega)=a\bar v\cdot u,\qquad J_3(cw^2)(\omega)=2cw(\bar v\cdot u)
\]
explain how the leading normal term contributes to the component one weight lower in each model.
The next lemma estimates the relative measure of a low-value set in $B_b$. Write $P=P_k+E$, where $P_k$ is the selected model polynomial and $E$ is the error. The decay exponents are already visible when $E=0$, the lemma also controls the contribution of $E$. For either model, fixing the other horizontal coordinates leaves at least five real horizontal directions in which the sublevel condition restricts the admissible set to uniformly bounded diameter. Thus the level-set volume is at most $C_{M,\eta}b^5$. For the quartic model, the unrestricted normal variable ranges over an interval of length $2b^2$, so division by $|B_b|$ gives a relative bound of order $b^{-5}$. For the quadratic model, fixing $v$ and subtracting the inequalities at two admissible values $t_1,t_2$ gives $|a|\,|t_1-t_2|\le4M$. The admissible $t$-interval therefore has length at most $4M/\eta$, improving the relative bound to order $b^{-7}$.
\begin{lem}\label{thin28}
Let $b\ge1$ and $M,\eta>0$. Consider the two models
\[
 P_2=aw+C(u),\quad |a|\ge\eta;\qquad
 P_4=c w^2+wB(u)+D(u),\quad |2c|\ge\eta,
\]
where $C$ and $B$ have degree at most two, and $D$ has degree at most four. Let $S\subset B_b$ be measurable and write $P=P_k+E$. Assume that $|P(\omega)|$ and $\|J_{k-1}P(\omega)\|$ are at most $M$ on $S$, where $P(\omega)$ denotes $P(v,w_\omega)$. Then
\[
 \frac{|S|}{|B_b|}\le C_{M,\eta}b^{-\gamma_k}
 +\frac{1}{M^2|B_b|}\int_S\left(\|J_{k-1}E(\omega )\|^2+
 {\bf1}_{k=2}|E(\omega )|^2\right)d\omega,
 \quad (\gamma_2,\gamma_4)=(7,5).
\]
\end{lem}
\begin{remark}
No uniform upper bound is imposed on the coefficients of the model polynomial. If no hypothesis is imposed on an exceptional subset of $S$, its relative measure is added to the right-hand side and the integral is taken over the complement; in the proof below this exceptional measure is absorbed into the integral term by Chebyshev's inequality.
\end{remark}
\begin{proof}
Set
\[
 H_k(\omega )=\|J_{k-1}E(\omega )\|^2+{\bf1}_{k=2}|E(\omega )|^2,\qquad
 S_{\rm bad}=\{\omega \in S:H_k(\omega )>M^2\}.
\]
Since $M^2\mathbf 1_{S_{\rm bad}}\le H_k$ on $S$, Chebyshev's inequality gives
\[
 \frac{|S_{\rm bad}|}{|B_b|}\le \frac{1}{M^2|B_b|}\int_S H_k(\omega )\,d\omega.
\]
This is the integral term on the right-hand side of the lemma. It remains to estimate $S_0=S\setminus S_{\rm bad}$. On $S_0$, the identity $P_k=P-E$ and the triangle inequality give
\[
 \|J_{k-1}P_k(\omega )\|\le \|J_{k-1}P(\omega )\|+\|J_{k-1}E(\omega )\|\le 2M.
\]
For $k=2$ we also have $|P_2(\omega)|\le |P(\omega)|+|E(\omega)|\le2M$, which will restrict the range of $t$. For $k=4$ we use only the weight-three coefficients and need no bound on $|E(\omega)|$.

Fix $\omega=(v,t)$ and write $\ell_v(u)=\bar v\cdot u=\sum_{j=1}^5\bar v_j u_j$; then $T_\omega(u,w)=(v+u,w_\omega +w+\ell_v(u))$. Below, only the variables $(u,w)$ carry weights; $v$ and $w_\omega$ are treated as constants. To avoid confusion with the box $B_1$, we write $C$ and $B$ in terms of their ordinary homogeneous components:
$C=C_0+C_1+C_2$, $B=B_{(0)}+B_{(1)}+B_{(2)}$.
For any polynomial $Q=Q_0+Q_1+Q_2$ with degree at most two, there is an exact expansion
\[
 Q(v+u)=Q(v)+Q_1(u)+dQ_2(v)[u]+Q_2(u),\qquad
 dQ_2(v)[u]=\sum_{j=1}^5\frac{\partial Q_2}{\partial u_j}(v)u_j.
\]
The square brackets here indicate that the differential is applied to the direction vector $u$: $dQ_2(v)$ is the differential of $Q_2$ at the point $v$ (a complex linear functional), and $dQ_2(v)[u]$ is the value of this functional in the direction $u$. Equivalently,
\[
 dQ_2(v)[u]=\left.\frac{d}{ds}Q_2(v+su)\right|_{s=0}.
\]
Here $s$ is an auxiliary scalar parameter. Since $Q_2$ is a holomorphic homogeneous quadratic polynomial, the derivative in the direction $u$ is complex-linear in $u$. If $Q_2(z)=\sum_{i,j=1}^5 q_{ij}z_i z_j$, then
\[
 dQ_2(v)[u]=\sum_{i,j=1}^5q_{ij}(v_i u_j+u_i v_j).
\]
For example, when $Q_2(z)=z_1z_2$, the cross term in $Q_2(v+u)$ is $v_1u_2+u_1v_2$, which equals $dQ_2(v)[u]$. Thus $dQ_2(v)[u]$ is simply the cross term produced by translating the quadratic term.

In the quadratic model, $P_2\circ T_\omega =a(w_\omega +w+\ell_v(u))+C(v+u)$. Since the weight of $w$ is two, the weight part is exactly
\[
 (J_1P_2(\omega ))(u,w)=C_1(u)+dC_2(v)[u]+a\ell_v(u).
\]
In the quartic model, the weight of $wu_j$ is $2+1=3$. To separate it from the pure-$u$ cubic part, we first expand by powers of $w$:
\[
\begin{aligned}
 P_4\circ T_\omega ={}&cw^2+w\bigl(2c(w_\omega +\ell_v(u))+B(v+u)\bigr)\\
 &+c(w_\omega +\ell_v(u))^2+(w_\omega +\ell_v(u))B(v+u)+D(v+u).
\end{aligned}
\]
The second line does not contain $w$. In the first line, we only need to take the first term in brackets about $u$, so the part of $J_3P_4(\omega )$ containing $w$ is exactly
\[
 w\bigl(B_{(1)}(u)+dB_{(2)}(v)[u]+2c\ell_v(u)\bigr).
\]
In particular, $2cw_\omega $ and $B(v)$ have only weight two after multiplying by $w$, so the five coefficients extracted are independent of $t$.

We identify the linear form $\sum_j\xi_j u_j$ with the coefficient vector $(\xi_1,\dots,\xi_5)$. If $C_1(u)=\sum_j\alpha_j u_j$ and $B_{(1)}(u)=\sum_j\beta_j u_j$, then the coefficients of $u_j$ or $wu_j$ extracted in the two cases are, respectively,
\[
 \xi_j(v)=\begin{cases}
 \alpha_j+\partial_{u_j} C_2(v)+a\bar v_j,& k=2,\\
 \beta_j+\partial_{u_j} B_{(2)}(v)+2c\bar v_j,& k=4.
 \end{cases}
\]
By definition, $\|J_{k-1}P_k(\omega )\|$ is the largest coefficient norm, so every $|\xi_j(v)|\le 2M$. Using the Euclidean norm instead we obtain
\[
 |\xi(v)|=\Bigl(\sum_{j=1}^5|\xi_j(v)|^2\Bigr)^{1/2}\le 2\sqrt5 M.
\]

The general formulas above therefore apply to $C=C_0+C_1+C_2$ and $B=B_{(0)}+B_{(1)}+B_{(2)}$, taking $Q=C$ and $Q_2=C_2$ in the quadratic model and $Q=B$ and $Q_2=B_{(2)}$ in the quartic model. In what follows, $Q_2$ denotes the corresponding quadratic homogeneous part. Since $Q_2$ is a homogeneous quadratic holomorphic polynomial, each of its first-order partial derivatives is complex-linear. Specifically,
\[
 \partial_{u_j}Q_2(v)=\sum_{m=1}^5 A_{jm}v_m,\qquad
 A_{jm}=\partial_{u_m}\partial_{u_j}Q_2.
\]
Thus $\xi(v)=\mathbf b+Tv$, where $\mathbf b$ is $(\alpha_j)_j$ or $(\beta_j)_j$, respectively, and
\[
 Tv=Av+\mu\bar v,\qquad \mu=a\ \text{or}\ 2c,\qquad |\mu|\ge\eta.
\]
Here $T$ is a real linear map on $\mathbb C^5\simeq\mathbb R^{10}$. From the formula for $Tv$ alone, the two terms may cancel completely; replacing $v$ with $iv$ and using $A(iv)=iAv$ and $\overline{iv}=-i\bar v$, we obtain
\[
 T(iv)=i(Av-\mu\bar v).
\]
From the parallelogram identity,
\[
\begin{aligned}
 |Tv|^2+|T(iv)|^2
 &=|Av+\mu\bar v|^2+|Av-\mu\bar v|^2\\
 &=2|Av|^2+2|\mu|^2|v|^2\ge 2\eta^2|v|^2.
\end{aligned}
\]
Let $W$ be the spectral subspace of the real symmetric operator $T^*T$ corresponding to eigenvalues below $\eta^2$. If $\dim_{\mathbb R}W>5$, then $W\cap iW$ contains a nonzero vector $v$. Both $v$ and $iv$ would belong to $W$, contradicting the preceding inequality. Thus $W^\perp$ contains a real five-dimensional subspace $V$ on which $|Tx|\ge\eta|x|$.

Write $v=x+y$ with $x\in V$ and $y\in V^\perp$. For fixed $y$, choose any admissible $x_0$ if the section is nonempty. Every other admissible $x$ satisfies
\[
 \eta|x-x_0|\le |T(x-x_0)|
 \le |\mathbf b+T(x+y)|+|\mathbf b+T(x_0+y)|\le4\sqrt5 M.
\]
The section lies in a real five-dimensional ball of radius $4\sqrt5 M/\eta$, regardless of its center. In particular, the bound is independent of $\mathbf b$. Integrating over $|y|<b$ gives an upper bound of $C_{M,\eta}b^5$ for the horizontal volume.

For $k=4$ we use the full interval $|t|<b^2$. Since $|B_b|\asymp b^{12}$, we obtain
\[
 |S_0|/|B_b|\lesssim_{M,\eta} b^5 b^2/b^{12}=b^{-5}.
\]
For $k=2$, the additional condition $|a(|v|^2/2+it)+C(v)|\le2M$ implies $|a||t_1-t_2|\le4M$ for any two admissible values at fixed $v$. The vertical section thus has length at most $4M/\eta$, and
\[
 |S_0|/|B_b|\lesssim_{M,\eta} b^5/b^{12}=b^{-7}.
\]
Adding the estimate for $S_{\rm bad}$ proves the lemma.
\end{proof}

The exponents $7$ and $5$ in Lemma~\ref{thin28} are independent of the weight parameter. We next compare the energies at two scales to see how these exponents enter the reciprocal estimate.

Set $\lambda=7+\alpha=1-\beta$ with $0<\beta<1/2$. By~\eqref{kernel},
\[
 \|F\|_{\HH_{\lambda,6}}^2\asymp_\beta\sum_{j\ge0}(1+j)^{5+\beta}a_j,\qquad
 a_j=\|F^{[j]}\|_{L^2(S^{11},d\sigma)}^2.
\]
For $0<h\le1/2$, radial contraction multiplies the degree-$j$ term by $(1-h)^j$, which lies between $e^{-2jh}$ and $e^{-jh}$. Thus the band $j\asymp h^{-1}$ carries weight comparable to $h^{-5-\beta}$.

Fix $b\ge1$ and take $h$ sufficiently small. Increasing the tangential scale from $\sqrt h$ to $b\sqrt h$ changes the depth to $H=b^2h$. A weighted homogeneous term $Q_k$ satisfies $Q_k(bu,b^2w)=b^kQ_k(u,w)$. This suggests a coarse-scale amplitude of order $s b^k$ wherever $|Q_k|\asymp1$, provided the remaining terms do not cancel the leading term.

In the fine-scale coordinates, let $S\subset B_b$ be a measurable set of centers. Suppose the corresponding coarse-scale set has measure comparable to $|B_b|$ and the function amplitude is comparable to $s b^k$. We compare the energy at the two scales using the following model quantities:
\[
 \mathcal E_h=h^{-5-\beta}s^2|S|,\qquad
 \mathcal E_H=H^{-5-\beta}(s\,b^k)^2|B_b|.
\]
Both use the same parameter measure, so there is no need to multiply $|B_b|$ by another dilation factor. Substituting $H=b^2h$, we obtain
\[
 \begin{aligned}
 \frac{\mathcal E_h}{\mathcal E_H}
 &=\left(\frac Hh\right)^{5+\beta}\frac{s^2}{(s\,b^k)^2}\frac{|S|}{|B_b|}\\
 &=\underbrace{b^{10+2\beta}}_{\text{regularity weight}}\,
  \underbrace{b^{-2k}}_{\text{ratio of squared amplitudes}}\,
  \underbrace{\frac{|S|}{|B_b|}}_{\text{relative volume of the low-value set}}.
 \end{aligned}
\]
We first record the main terms in the model of Lemma~\ref{thin28}. The volume of the quadratic model decays faster, while the amplitude grows slowly. Putting the two together, we obtain
\[
 \begin{aligned}
 k=2:\quad &b^{10+2\beta}b^{-4}b^{-7}=b^{-1+2\beta},\\
 k=4:\quad &b^{10+2\beta}b^{-8}b^{-5}=b^{-3+2\beta}.
 \end{aligned}
\]
Thus the quadratic model is the first to lose strict attenuation. When $\beta=1/2$, the power $b^{11}$ contributed by the regularity weight is exactly offset by the combined powers $b^{4}$ and $b^{7}$ contributed by the amplitude and volume, but the quartic model still has an attenuation of $b^{-2}$. Since $\beta=-6-\alpha$, the condition becomes
\[
 -1+2\beta<0\quad\Longleftrightarrow\quad \alpha>-\frac{13}{2}.
\]
The proof of Theorem~\ref{endpoint} turns on the convergence and divergence of the transverse series, whereas here the same critical value enters through a geometric estimate for boundary low-value sets. The two arguments play different roles: the vanishing of the exponent only says that the upper bound for the quadratic model cannot be made arbitrarily small by enlarging $b$, and the endpoint counterexample itself is supplied by the construction of Theorem~\ref{endpoint}.

Let $\varepsilon_k$ denote the integral error term on the right-hand side of Lemma~\ref{thin28}; exceptional sets are absorbed into the same error term. Then
\[
 \frac{\mathcal E_h}{\mathcal E_H}\le
 \begin{cases}
 C_{M,\eta}b^{-1+2\beta}+b^{6+2\beta}\varepsilon_2,& k=2,\\
 C_{M,\eta}b^{-3+2\beta}+b^{2+2\beta}\varepsilon_4,& k=4.
 \end{cases}
\]
After fixing $0<\beta<1/2$ and $M,\eta$, choose $b$ large enough to make both principal terms small. With this $b$ fixed, each error contribution is at most $\varepsilon>0$ provided
\[
 \varepsilon_2\le\varepsilon b^{-6-2\beta},\qquad
 \varepsilon_4\le\varepsilon b^{-2-2\beta}.
\]
By absorption we mean the following: once the estimates are summed over the overlapping regions, if the finite auxiliary energy $\mathcal E$ satisfies $\mathcal E\le C\|F\|_{\mathcal H_{\lambda,6}}^2+\theta\mathcal E$ with $0\le\theta<1$, we move the last term to the left and divide by $1-\theta$. The small quantities must therefore be chosen in view of the overlap constant in the summation. Any part of the error that, after summation, is controlled directly by the squared norm of the original function needs no smallness estimate and can simply be absorbed into the first term.

Two kinds of error must be kept apart. The local Taylor truncation controls the difference between the original function and its truncated polynomial, whereas $E=P-P_k$ in Lemma~\ref{thin28} is the model error between the full local polynomial $P$ and the selected main model $P_k$; control of the former does not give control of the latter. For this reason the contribution of $E$ is retained explicitly in the estimate as
\[
 \frac{1}{M^2|B_b|}\int_S\bigl(\|J_{k-1}E(\omega)\|^2+\mathbf 1_{\{k=2\}}|E(\omega)|^2\bigr)\,d\omega.
\]
The model error can be absorbed into the main term only after additionally controlling this term in the subsequent energy estimate.

We now compare the energy on a low-value set with that on a nearby set of positive relative measure. If $\rho$ is the inverse tangential scale, then $h=\rho^{-2}$ and $h^{-5-\beta}=\rho^{10}\rho^{2\beta}$. We truncate only the last factor.
Let $s,\rho$ be positive measurable functions on a coordinate region $\Omega\subset\mathbb C^5\times\mathbb R$ of the model boundary. Write $x=(v,t)$ for the integration variable and $dx=dv\,dt$ for Lebesgue measure, where $dv$ is Lebesgue measure on $\mathbb C^5\simeq\mathbb R^{10}$ and the volume $|\cdot|$ is taken with respect to this measure. Below $p$ denotes the center of the selected model ball. Let $0<\beta<1/2$ and $N\ge1$, and write
\[
 W_N(y)=\min(y,N)^{2\beta},\qquad E_N=s^2\rho^{10}W_N(\rho).
\]
Fix one of $k=2,4$ and the magnification factor $\kappa\ge2$. Let $D\subset\Omega$ be measurable. For $L=2^\ell$, $S=2^m$ ( $\ell,m\in\mathbb Z$ ), define
\[
 D(L,S)=\{x\in D:L\le\rho(x)<2L,\quad S\le s(x)<2S\}.
\]
Since every positive number lies in exactly one interval $[2^j,2^{j+1})$ with $j\in\mathbb Z$, these sets are disjoint and cover $D$. In what follows, each non-empty $D(L,S)$ is called a class.

\begin{lem}\label{transfer29}

Assume that, for each type $D(L,S)$, we have a countable family of balls $pB_r$ with $r=\kappa/L$, no two of which intersect, and whose fourfold dilates cover that type. Suppose also that each selected ball satisfies
\[
 |D(L,S)\cap pB_{4r}|\le C\kappa^{-\gamma_k}|B_r|,
 \qquad (\gamma_2,\gamma_4)=(7,5).
\]
Suppose in addition that each selected ball contains a measurable set $T_p\subset pB_r\cap\Omega$ with $|T_p|\ge c|B_r|$, and that
\[
 s\asymp S\kappa^k,\qquad \rho\asymp L/\kappa
\]
on $T_p$. The constants above are independent of $L,S,\kappa,N$. Then
\[
 \int_D E_N(x)\,dx\le C'\kappa^{10+2\beta-2k-\gamma_k}\int_\Omega E_N(x)\,dx.
\]
The constant is independent of the cutoff position. Let $N$ tend to infinity, and the conclusion still holds for $E_\infty=s^2\rho^{10+2\beta}$.
\end{lem}
\begin{proof}
Let $\mathcal P_{L,S}$ denote the selected centers for $D(L,S)$. We first compare the weights at the two scales. For $a\ge1$ and $y>0$,
\[
 \min(ay,N)=a\min(y,N/a)\le a\min(y,N),\qquad
 W_N(ay)\le a^{2\beta}W_N(y).
\]
Take $a=\kappa$ and $y=L/\kappa$ to get
\[
 W_N(L)\le\kappa^{2\beta}W_N(L/\kappa).
\]
Taking $a=1/c$ also gives $W_N(cy)\ge c^{2\beta}W_N(y)$ for $0<c\le1$, uniformly in $N$.

Fix $(L,S)$ and $p\in\mathcal P_{L,S}$, and denote the corresponding original ball and fourfold dilate by $pB_r$ and $pB_{4r}$, respectively. On $D(L,S)$, $S\le s(x)<2S$ and $L\le\rho(x)<2L$. Hence $W_N(\rho(x))\le W_N(2L)\le 2^{2\beta}W_N(L)$ and thus $E_N(x)\le C S^2L^{10}W_N(L)$. Integrating only over the points of $D(L,S)$ in the fourfold dilate and using the thin-set measure bound, we obtain
\[
\begin{aligned}
 \int_{D(L,S)\cap pB_{4r}}E_N\,dx
 &\le C S^2 L^{10}W_N(L)\,|D(L,S)\cap pB_{4r}|\\
 &\le C S^2 L^{10}W_N(L)\kappa^{-\gamma_k}|B_r|.
\end{aligned}
\]
On the other hand, the bilateral comparison on target set $T_p$ can be written as
\[
 a_1 L/\kappa\le\rho(x)\le a_2 L/\kappa,\qquad
 b_1 S\kappa^k\le s(x)\le b_2 S\kappa^k.
\]
The four positive constants are independent of $L,S,\kappa,N$. Replacing $a_1$ by $\min\{a_1,1\}$, we may assume $a_1\le1$; then $W_N(\rho(x))\ge a_1^{2\beta}W_N(L/\kappa)$. Combined with $|T_p|\ge c|B_r|$, we obtain
\[
\begin{aligned}
 \int_{T_p}E_N\,dx
 &\ge b_1^2 a_1^{10+2\beta}(S\kappa^k)^2(L/\kappa)^{10}W_N(L/\kappa)|T_p|\\
 &\ge c' S^2L^{10}\kappa^{2k-10}W_N(L/\kappa)|B_r|.
\end{aligned}
\]
Compare these two estimates, remove the common factor $S^2L^{10}|B_r|$, and then apply the scale comparison above of the truncated weight function to get
\[
\begin{aligned}
 \int_{D(L,S)\cap pB_{4r}}E_N\,dx
 &\le C\kappa^{10-2k-\gamma_k}\frac{W_N(L)}{W_N(L/\kappa)}\int_{T_p}E_N\,dx\\
 &\le C\kappa^{-\delta_k}\int_{T_p}E_N\,dx,
\end{aligned}
\]
where $\delta_k=2k+\gamma_k-10-2\beta$. From $\gamma_2=7$ and $\gamma_4=5$, we obtain $\delta_2=1-2\beta$ and $\delta_4=3-2\beta$ respectively. This translates the scale calculation above into an integral comparison on a single ball.

For each fixed pair of dyadic parameters $(L,S)$, the selected balls $pB_r$ are pairwise disjoint, so the target sets $T_p$ contained in these balls are also pairwise disjoint. However, target sets belonging to different parameter pairs may still overlap, and the total overlap must be estimated below. Fix a point $x$. If $x\in T_p$, then the reverse inequalities above show
\[
 \frac{\kappa\rho(x)}{a_2}\le L\le\frac{\kappa\rho(x)}{a_1},\qquad
 \frac{s(x)}{b_2\kappa^k}\le S\le\frac{s(x)}{b_1\kappa^k}.
\]
The positions of these two intervals change with $x$ and $\kappa$, but the ratios of the respective right and left endpoints are always $a_2/a_1$ and $b_2/b_1$. If $0<A\le 2^m\le B$, then $m$ lies in $[\log_2 A,\log_2 B]$, so there are at most $1+\lfloor\log_2(B/A)\rfloor$ choices. For example, there are at most three dyadic numbers in $[y/2,2y]$, regardless of the size of $y>0$. Since $L,S$ are all integer powers of two, the number of possible parameter pairs is at most
\[
 N_0=\bigl(1+\lfloor\log_2(a_2/a_1)\rfloor\bigr)
      \bigl(1+\lfloor\log_2(b_2/b_1)\rfloor\bigr).
\]
For each such parameter pair, $T_p\subset pB_r$ and the selected original balls are disjoint, so at most one $T_p$ contains $x$. Combining these two levels of counts, we obtain
\[
 \sum_{L,S}\sum_{p\in\mathcal P_{L,S}}{\bf1}_{T_p}(x)\le N_0.
\]
The essential point is that $N_0$ is independent of $\kappa$, hence, even when $\beta$ is close to $1/2$, the overlaps do not offset the weak power decay of the quadratic model.

The fourfold dilates cover the various centers, so a point of the left-hand side may be counted several times when we sum over the class; on the right-hand side we use the multiplicity bound for target sets proved above. The set of dyadic parameter pairs is countable, and in each class there are at most countably many pairwise disjoint balls of positive measure. By non-negativity and Tonelli's theorem,
\[
\begin{aligned}
 \int_DE_N\,dx
 &\le\sum_{L,S}\sum_{p\in\mathcal P_{L,S}}
     \int_{D(L,S)\cap pB_{4r}}E_N\,dx\\
 &\le C\kappa^{-\delta_k}\sum_{L,S}\sum_{p\in\mathcal P_{L,S}}\int_{T_p}E_N\,dx\\
 &=C\kappa^{-\delta_k}\int_{\Omega}E_N(x)
     \left(\sum_{L,S}\sum_{p\in\mathcal P_{L,S}}{\bf1}_{T_p}(x)\right)dx\\
 &\le CN_0\kappa^{-\delta_k}\int_{\Omega}E_N\,dx.
\end{aligned}
\]
Set
\[
 \mathcal E_N:=\int_{\Omega}E_N(x)\,dx,
 \qquad
 \mathcal E_0:=\int_{\Omega}s(x)^2\rho(x)^{10}\,dx.
\]
Assume first that $\mathcal E_0<\infty$. Since $W_N(y)\le N^{2\beta}$, each truncated energy is finite:
\[
 0\le \mathcal E_N\le N^{2\beta}\mathcal E_0<\infty.
\]
Moreover, $W_N(\rho(x))\uparrow\rho(x)^{2\beta}$, so
\[
 E_N(x)\uparrow E_\infty(x):=s(x)^2\rho(x)^{10+2\beta}.
\]
The monotone convergence theorem therefore gives
\[
 \lim_{N\to\infty}\mathcal E_N=\int_{\Omega}E_\infty(x)\,dx,
\]
where the limit may be $+\infty$. In particular, the comparison estimate above passes to the limit as an inequality of extended nonnegative integrals. To conclude that the limiting energy is finite, one needs a bound uniform in $N$. For example, suppose the estimates on the remaining regions yield
\[
 \mathcal E_N\le A+\theta\mathcal E_N,
 \qquad A<\infty,\quad 0\le\theta<1,
\]
with $A$ and $\theta$ independent of $N$. Since each $\mathcal E_N$ is finite, absorption gives
\[
 \mathcal E_N\le\frac{A}{1-\theta}.
\]
Letting $N\to\infty$ and applying monotone convergence once more, we obtain
\[
 \int_{\Omega}s(x)^2\rho(x)^{10+2\beta}\,dx
 =\lim_{N\to\infty}\mathcal E_N
 \le\frac{A}{1-\theta}<\infty.
\]
\end{proof}

The following spherical energy-transfer lemma is used in both the six-dimensional and the lower-dimensional arguments. It is the sphere version of Lemma~\ref{transfer29} without truncation. Let $d=n-1$. The model box is $B_b=\{(v,t)\in\mathbb C^d\times\mathbb R:|v|<b,\ |t|<b^2\}$, with volume $|B_1|b^{2d+2}=|B_1|b^{2n}$. In the applications below we take $a=d+\beta$, so the energy exponent of the inverse scale is $2a=2d+2\beta$.
\begin{lem}\label{transferSphereN}
Fix $n\ge2$ and $a>0$. Let $s,\rho$ be positive measurable functions on the sphere $\partial\B_n$ such that $E=s^2\rho^{2a}$ is integrable. Partition a measurable set $C$ into the sets $C(L,S)$ according to $L\le\rho<2L$ and $S\le s<2S$, where $L,S$ are integer powers of two. Fix $k,\gamma_k$ and let $\kappa\ge2$. Assume that each group is covered by the fourfold dilates of a family of pairwise disjoint balls $B_p$, and
\[
 \sigma(C(L,S)\cap 4B_p)\lesssim\kappa^{-\gamma_k}\sigma(B_p).
\]
If each $B_p$ contains a measurable set $T_p$ satisfying $\sigma(T_p)\gtrsim\sigma(B_p)$, and if $s\asymp S\kappa^k$ and $\rho\asymp L/\kappa$ on $T_p$, then
\[
 \int_C E\,d\sigma\lesssim\kappa^{2a-2k-\gamma_k}\int_{\partial\B_n}E\,d\sigma.
\]
If the constants in the hypotheses are independent of the dyadic class and of $\kappa$, then so is the constant in the conclusion.
\end{lem}
\begin{proof}
By the definition of the dyadic decomposition, on $C(L,S)$ we have
\[
 S^2L^{2a}\le E=s^2\rho^{2a}<2^{2+2a}S^2L^{2a}.
\]
Here $2^2$ comes from $s<2S$ and $2^{2a}$ comes from $\rho<2L$. Since $a$ has been fixed, these two factors are absorbed into the comparison constant below. On the other hand, there are $s\ge c_s S\kappa^k$ and $\rho\ge c_\rho L/\kappa$ on $T_p$, so
\[
 E\ge c_s^2 c_\rho^{2a} S^2L^{2a}\kappa^{2k-2a}.
\]
Combining the two measure estimates, we obtain
\[
 \int_{C(L,S)\cap 4B_p}E\,d\sigma
 \lesssim S^2 L^{2a}\kappa^{-\gamma_k}\sigma(B_p)
 \lesssim \kappa^{2a-2k-\gamma_k}\int_{T_p}E\,d\sigma.
\]
The target sets in the same group are pairwise disjoint; fix $q\in T_p$. Since $L\asymp\kappa\rho(q)$ and $S\asymp s(q)/\kappa^k$, each of the two parameters can take only boundedly many dyadic values. Hence all target sets have uniformly bounded multiplicity, and the conclusion follows by summing over balls.
\end{proof}

We next compare the local inverse scale with the radial derivatives that enter the reciprocal norm estimate. At each boundary point, choose orthogonal coordinates adapted to the complex tangent and normal directions. We first bound the radial derivatives in terms of the coefficients in these coordinates, then compare this scale with the one defined in a finite collection of fixed charts. Throughout this discussion, assume that $F$ is holomorphic on a neighborhood of the closed unit ball and $|F|\ge1$. For $p\in S^{11}$, write $s=s(p)=|F(p)|$ and define the radial inverse scale
\[
 b(p):=\max\left\{1,\frac{|RF(p)|}{s},
 \left(\frac{|R^2F(p)|}{s}\right)^{1/2}\right\},
 \qquad R=\sum_{j=1}^{6}z_j\frac{\partial}{\partial z_j}.
\]
This scale measures the first two radial derivatives relative to $|F(p)|$. To compare it with the local inverse scale, choose a surjective complex-linear isometry $A_p:\mathbb C^5\to p^\perp$ and write
\[
 F((1-w)p+A_pu)=\sum_{m,l\ge0} C_{m,l}(u)w^l,
 \qquad |C_{m,l}|_* =\sup_{|u|\le1}|C_{m,l}(u)|.
\]
Here $C_{m,l}$ is homogeneous of degree $m$ in $u$. Replacing $A_p$ by another such isometry changes the horizontal coordinates by a unitary transformation and leaves $|C_{m,l}|_*$ unchanged. For $d=4,5$, define
\[
 \rho_d(p)=\max\left(1,\max_{1\le m+2l\le d}
 (|C_{m,l}|_*/s)^{1/(m+2l)}\right).
\]
Thus, on $|u|\le\rho_d^{-1}$ and $|w|\le\rho_d^{-2}$, each nonconstant block of weighted degree at most $d$ has modulus at most $s$. Only finitely many coefficient blocks enter this definition; the product of these coordinate disks need not lie inside the unit ball.

\begin{lem}\label{chart31}
The radial inverse scale satisfies $b(p)\le\sqrt3\rho_4(p)^2$. On each compact subset of a fixed chart, let $\widetilde\rho_d$ be defined using the translated chart expansion. Then $\widetilde\rho_d\asymp\rho_d$, with comparison constants independent of $F$ and $p$. In particular, for $0<\beta<1$,
\[
 \int_{S^{11}}s^{-2}b^{5+\beta}\,d\sigma
 \le C_\beta\sum_{\rm charts}\int_K
 s^{-2}\widetilde\rho_4^{10+2\beta}\,dv\,dt
\]
(Choose finitely many such compact chart pieces whose images cover the sphere.)
\end{lem}
\begin{proof}
Calculate along $u=0$, $C_{0,1}=-RF(p)$, $2C_{0,2}=R^2F(p)-RF(p)$. The subtraction term of the latter formula comes from the linear coefficient of $R$ acting on itself. Hence $|R^2F|/s\le2\rho_4^4+\rho_4^2\le3\rho_4^4$.

To describe the chart coordinates explicitly, fix a unitary matrix $\mathsf U$ and set
\[
 \Psi(u,w)=\mathsf U\left(\frac{1-w}{1+w},\frac{\sqrt2 u}{1+w}\right),\qquad
 1-|\Psi|^2=\frac{4\operatorname{Re}w-2|u|^2}{|1+w|^2}.
\]
The boundary is therefore given in these coordinates by $\operatorname{Re}w=|u|^2/2$. Write $\omega=(v,t)$, $w_\omega=|v|^2/2+it$, and $p=\Psi(v,w_\omega)$. If $T_\omega$ denotes translation in the flat model, set $Z=\Psi\circ T_\omega$; then $Z(0,0)=p$. Choose a compact parameter set $K$ whose interior contains the origin. Varying $\mathsf U$ moves the chart center over the sphere, and compactness of the sphere yields a finite collection of such charts.

Write $Y_p(u,w)=(1-w)p+A_pu$. Since $Y_p(0,0)=Z(0,0)=p$, we have
\[
\begin{aligned}
 (F\circ Y_p)(u,w)&=\sum_{m,l\ge0}C_{m,l}(u)w^l,\\
 (F\circ Z)(u,w)&=\sum_{m,l\ge0}\widetilde C_{m,l}(u)w^l.
\end{aligned}
\]
Both expansions have constant term $F(p)$. Define $\widetilde\rho_d(\omega)$ by replacing $C_{m,l}$ with $\widetilde C_{m,l}$ in the definition of $\rho_d(p)$, keeping $s=|F(p)|$ fixed.

Write $Z$ as $Y_p(U',W)=(1-W)p+A_pU'$, where $W=1-\langle Z,p\rangle$ (with the inner product linear in the first argument), $U'=A_p^*Z$. Let $\tau=w_\omega +w+\bar v\cdot u$. The inner product is preserved by the unitary matrix,
\[
 \langle Z,p\rangle=\frac{(1-\tau)(1-\bar w_\omega )+2\langle v+u,v\rangle}{(1+\tau)(1+\bar w_\omega )}.
\]
After splitting, the numerator of $W$ is
\[
\begin{aligned}
 &(1+\tau)(1+\bar w_\omega )-(1-\tau)(1-\bar w_\omega )-2\langle v+u,v\rangle\\
 &\qquad=2(\tau+\bar w_\omega -|v|^2-\bar v\cdot u)=2w.
\end{aligned}
\]
Hence
\[
 W=\frac{2w}{(1+w_\omega +w+\bar v\cdot u)(1+\bar w_\omega )}.
\]
In particular, $W$ has a factor $w$ and therefore contains no term linear in $u$ alone. Also $U'(0,0)=A_p^*p=0$. Hence every component of $U'$ has only terms of weighted degree at least one, while $W$ has only terms of weighted degree at least two. If a term $u_j$ appeared in $W$, the normal linear term of weight two could produce a term of weight one; the cancellation above is precisely what rules this out.

The reverse is also true. Let $(x,y)=\mathsf U^*((1-W)p+A_pU')$ be solved by chart formula
\[
 u=\sqrt2 y/(1+x)-v,\qquad w=(1-x)/(1+x)-w_\omega -\bar v\cdot u.
\]
At the center, $1+x=2/(1+w_\omega)$ is bounded away from zero. Since $1+\tau=2/(1+x)$, the formula for $W$ gives $w=W(1+\bar w_\omega)/(1+x)$. Hence the inverse expression for $w$ also contains the factor $W$, while the inverse expression for $u$ has no constant term. These explicit formulas, together with the compactness of $K$ and the boundedness of the unitary frame, give uniform bounds in both directions up to fifth-order Taylor coefficients.

In the identity $F\circ Z=(F\circ Y_p)(U',W)$, substitution cannot decrease weighted degree, since $U'$ starts in weight at least one and $W$ in weight at least two. Thus the block of weight $j=m+2l\le d$ depends linearly only on the original blocks of weights at most $j$. For $j\ge1$ the constant term makes no contribution. The matrix entries of this linear map in monomial bases are polynomials in finitely many uniformly bounded Taylor coefficients of the coordinate change. By equivalence of norms on these finite-dimensional spaces,
\[
 |\widetilde C_{m,l}|_*\le C_{K,d}\sum_{1\le a+2b\le j}|C_{a,b}|_*
 \le C'_{K,d}s\rho_d(p)^j,
\]
where the last inequality uses $\rho_d(p)\ge1$. Dividing by $s$, taking $j$th roots, and maximizing gives $\widetilde\rho_d(\omega)\lesssim_{K,d}\rho_d(p)$. The inverse substitution has the same weight bounds and gives the reverse inequality.
Finally, $\omega \mapsto\Psi(v,w_\omega )$ has a smooth local inverse, and the spherical area density has positive upper and lower bounds on each compact set. Raising the first inequality to the power $5+\beta$ and changing variables gives the conclusion.
\end{proof}

\section{\texorpdfstring{Proof of Theorem~\ref{mainSix}}{Proof of the six-dimensional theorem}}\label{sec:six}

In Euclidean space, fractional regularity can be characterized by difference quotients, see Di Nezza, Palatucci and Valdinoci~\cite{frac}. Here we use holomorphicity instead: the variation across scales is measured by the quadratic Taylor remainder along the complex radial direction, and the weight in the integral is read off directly from homogeneous orthogonality.

Fix $p\in S^{11}$ and let $g_p(z)=F(e^{-z}p)$. Since $1-e^{-2t}\asymp t$ for small $t>0$, radial time measures normal depth. We approximate $g_p$ by its quadratic Taylor polynomial at zero. When $tb(p)\le\varepsilon=1/16$, this polynomial stays away from zero near $t$. For larger $t$, we choose one of three circles centered at $t$ to avoid its at most two zeros.
\begin{lem}\label{radial30}
Let $0<\beta<1$. Suppose that $F$ is holomorphic on a neighborhood of $\overline{\B_6}$ and satisfies $|F(z)|\ge1$ for all $z\in\B_6$. Set $s(p)=|F(p)|$ for $p\in S^{11}$, and let $b(p)$ be the radial inverse scale defined above. Then
\[
 \|1/F\|_{\HH_{1-\beta,6}}^2\lesssim_\beta
 \|F\|_{\HH_{1-\beta,6}}^2+\int_{S^{11}}s^{-2}b^{5+\beta}\,d\sigma.
\]
\end{lem}
\begin{proof}
Set $g(z)=F(e^{-z}p)$, $P(z)=F(p)-zRF(p)+z^2R^2F(p)/2$. For $0<t<1$, let $D_t=\{|z-t|<t/2\}$
\[
 B_t(p)^2=|D_t|^{-1}\int_{D_t}|g(z)-P(z)|^2\,dA(z).
\]
Recall $a_j=\|F^{[j]}\|_{L^2(S^{11})}^2$. By homogeneous orthogonality,
\[
 \int B_t^2\,d\sigma\le C\sum_{j\ge1}a_j\min\{(jt)^6,(jt)^4\}.
\]
When $jt\le1$, expanding $e^{-jz}$ to second order shows that the remainder is at most $C(jt)^3$, otherwise, the bound $C(jt)^2$ follows from $\operatorname{Re}z>0$ and $|z|\le3t/2$. Let $x=jt$, then
\[
 \int_0^1 t^{-6-\beta}\int B_t^2\,d\sigma\,dt
 \le C\sum_{j\ge1}a_j j^{5+\beta}
 \left(\int_0^1 x^{-\beta}dx+\int_1^\infty x^{-2-\beta}dx\right).
\]
Both integrals converge for $0<\beta<1$. By~\eqref{kernel}, the sum is bounded by $C_\beta\|F\|_{\HH_{1-\beta,6}}^2$. Tonelli's theorem justifies the interchange of summation and integration.

Let $h=g-P$. Since $h$ is holomorphic on $D_t$, $|h|^2$ is subharmonic and satisfies the submean inequality. If $|z-t|\le t/4$ and $|\zeta-z|<t/4$, then
\[
|\zeta-t|\le |\zeta-z|+|z-t|<t/2.
\]
The disk $D(z,t/4)$ is included in $D_t=D(t,t/2)$. Then
\[
\begin{aligned}
|g(z)-P(z)|^2=|h(z)|^2
&\le \frac{1}{\pi(t/4)^2}\int_{D(z,t/4)}|h(\zeta)|^2\,dA(\zeta)\\
&\le \frac{1}{\pi(t/4)^2}\int_{D_t}|h(\zeta)|^2\,dA(\zeta)\\
&=4B_t^2,
\end{aligned}
\]
On $|z-t|\le t/4$, we therefore have $|g(z)-P(z)|\le 2B_t$.

When $tb\le\varepsilon$, we have $|P(z)-F(p)|\le s(1/4+1/32)<s/2$ on $|z|\le1/(4b)$. Using the Cauchy estimate at the center $t$ with radius $1/(8b)$ for $1/P$, we obtain $|(1/P)^{(3)}(t)|\le C b^3/s$. We now return to the disk $|z-t|\le t/4$. In this case, $\operatorname{Re}z\ge3t/4>0$, so $|e^{-z}p|=e^{-\operatorname{Re}z}<1$, and $|g(z)|\ge1$ follows from the normalization condition $|F|\ge1$ in the ball. Since $tb\le1/16$, we also have $|z|\le5t/4\le5/(64b)<1/(4b)$, so from the short-time estimate above and the inverse triangle inequality,
\[
 |P(z)|\ge |F(p)|-|P(z)-F(p)|\ge s/2.
\]
Hence both $1/g$ and $1/P$ are holomorphic in a neighborhood of the closed disk. Combined with the remainder estimate, on $|z-t|=t/4$ we have
\[
 \left|\frac1{g(z)}-\frac1{P(z)}\right|
 =\frac{|g(z)-P(z)|}{|g(z)|\,|P(z)|}
 \le\frac{2B_t}{1\cdot(s/2)}=\frac{4B_t}{s}.
\]
Applying the Cauchy estimate for the third derivative to the difference $1/g-1/P$ at the center $t$ gives
\[
 |(1/g)^{(3)}(t)|^2\le C s^{-2}(b^6+t^{-6}B_t^2).
\]
When $tb>\varepsilon$, write $P(z)=F(p)\prod_{i=1}^m(1-z/\zeta_i)$, where $0\le m\le2$ and each root is nonzero. Choose $r\in\{t/8,3t/16,t/4\}$ such that $|r-|\zeta_i-t||\ge t/40$ holds for every root. Any two candidate radii differ by at least $t/16>2t/40$, so a given root rules out at most one candidate. On $|z-t|=r$, if $|\zeta_i|\le 3t$, then $|1-z/\zeta_i|\ge1/120$; otherwise, the lower bound $1/2$ follows from $|z|\le5t/4$. So $|P(z)|\ge c s$, where $c=120^{-2}$. If $B_t\le cs/4$, then $|g|\ge cs/2$ on the circle. Even if $P$ has a root inside the circle, $1/g$ is still holomorphic there, so we simply apply the Cauchy estimate to it. If $B_t>cs/4$, then $|1/g|\le1\le4B_t/(cs)$. In summary, in the long-time regime we have
\[
 |(1/g)^{(3)}(t)|^2\le C s^{-2}t^{-6}(1+B_t^2).
\]
The remainder terms from the two regimes are controlled by the initial square integral and $s\ge1$. The main term integrated pointwise is
\[
 s^{-2}\left(b^6\int_0^{\varepsilon/b}t^{-\beta}dt+
 \int_{\varepsilon/b}^1t^{-6-\beta}dt\right)\le C_\beta s^{-2}b^{5+\beta}.
\]
Because $(1/g)^{(3)}(t)=-R^3(1/F)(e^{-t}p)$, the conclusion follows from the homogeneous coefficient norm formula derived previously. In fact $0<t<1$ is enough: the weight of $j\ge1$ is $j^6\int_0^1e^{-2jt}t^{-\beta}dt\asymp_\beta j^{5+\beta}$. The constant term is controlled by $|1/F(0)|\le1\le |F(0)|$.
\end{proof}

This relates the radial estimate to the auxiliary energy below. Since $F$ extends continuously to the sphere, we have $s=|F(p)|\ge1$. The definition of $\rho_5$ retains all coefficient blocks that enter $\rho_4$, so $\rho_4\le\rho_5$. From Lemma~\ref{chart31}, pointwise we have
\[
 s^{-2}b^{5+\beta}\le 3^{(5+\beta)/2}s^{-2}\rho_4^{10+2\beta}
 \le 3^{(5+\beta)/2}s^2\rho_5^{10+2\beta}.
\]
The second inequality here also uses $s^{-2}\le 1\le s^2$. Therefore, in Lemma~\ref{radial30}, only the larger integral $\int_{S^{11}}s^2\rho_5^{10+2\beta}\,d\sigma$ needs to be controlled. $R=\sum_{j=1}^6 z_j\partial_{z_j}$ still denotes the radial operator. The non-isotropic dilation on the model domain is denoted by $\delta_\tau(u,w)=(\tau u,\tau^2 w)$, where $\tau>0$ is the dilation factor. Fix $0<\beta<1/2$ and use the orthogonal coordinates introduced before Lemma~\ref{chart31}. There is no frequency truncation of the homogeneous expansion of $F$ here; only the partial coordinate expansion is retained up to weighted degree $5$. Let $\mathcal D=\{(u,w):2\operatorname{Re}w>|u|^2\}$, $h=4^{-l}$, $l\ge0$, and note
\[
 Z_h=(1-hw)p+\sqrt h A_pu,\qquad
 P_{p,h}=\sum_{m+2j\le5}h^{m/2+j}C_{m,j}(u)w^j.
\]
On any compact set $K\Subset\mathcal D$, $Z_h$ lies inside the unit ball when $h\le h_K$, because $1-|Z_h|^2=h(2\operatorname{Re}w-|u|^2-h|w|^2)$. In what follows we choose $K$ to be invariant under unitary rotations of $u$, so that the supremum does not depend on the choice of frame.
\begin{lem}\label{blow32}
Set $B_{h,K}(p)=\sup_K|F(Z_h)-P_{p,h}|$. We have
\[
 \sum_{h\le h_K} h^{-5-\beta}\int B_{h,K}^2 d\sigma
 \le C_{K,\beta}\|F\|_{\HH_{1-\beta,6}}^2.
\]
\end{lem}
\begin{proof}

Let $dm_j$ be the Haar probability measure on $\mathrm U(j)$. For each \(p\in S^{11}\), choose a complex linear isometric isomorphism \(A_p:\mathbb C^5\to p^\perp\) such that each entry of the matrix \(A_p\) is Borel measurable as a function of \(p\). Here the sphere is equipped with the Borel \(\sigma\)-algebra generated by the usual topology, and the integral over \(p\) below uses the normalized surface measure \(d\sigma(p)\). To write this matrix, let $\varepsilon_1,\ldots,\varepsilon_5$ be the standard basis of $\mathbb C^5$, and let
\[
 a_j(p)=A_p\varepsilon_j\in\mathbb C^6\quad(1\le j\le5),
 \qquad a_j(p)=(a_{1j}(p),\ldots,a_{6j}(p))^{\mathsf T}.
\]
Then $A_p$ can be expressed as a $6\times5$ matrix with $a_1(p),\ldots,a_5(p)$ as columns, and
\[
 A_pu=\sum_{j=1}^5u_j a_j(p),\qquad u=(u_1,\ldots,u_5)\in\mathbb C^5.
\]
If $p=(p_1,\ldots,p_6)^{\mathsf T}$, appending $p$ to $A_p$ as the sixth column gives a $6\times 6$ matrix
\[
 [A_p,p]=
 \begin{pmatrix}
 a_{11}(p)&\cdots&a_{15}(p)&p_1\\
 a_{21}(p)&\cdots&a_{25}(p)&p_2\\
 \vdots&&\vdots&\vdots\\
 a_{61}(p)&\cdots&a_{65}(p)&p_6
 \end{pmatrix}.
\]
Because $A_p$ is isometric and its image is $p^\perp$, the first five columns are pairwise orthogonal unit vectors, all orthogonal to $p$. Moreover, since $p\in S^{11}$, the last column is also a unit vector. These six columns therefore form an orthonormal basis of $\mathbb C^6$. In terms of the conjugate transpose $*$, these relations read
\[
 A_p^*A_p=I_5,\qquad A_p^*p=0,\qquad p^*p=1,
 \qquad
 [A_p,p]^*[A_p,p]
 =\begin{pmatrix}I_5&0\\0&1\end{pmatrix}=I_6.
\]
This means $[A_p,p]\in\mathrm U(6)$. It maps the standard coordinates $(u,\zeta)\in\mathbb C^5\times\mathbb C$ to
\[
 [A_p,p]\begin{pmatrix}u\\\zeta\end{pmatrix}=A_pu+\zeta p.
\]
Furthermore, for any $V\in\mathrm U(5)$, $A_pV$ is still an isometric isomorphism from $\mathbb C^5$ to $p^\perp$, and
\[
 [A_pV,p]=[A_p,p]\begin{pmatrix}V&0\\0&1\end{pmatrix}.
\]
It keeps the last column $p$ unchanged and only replaces the orthonormal basis formed by the first five columns in $p^\perp$. Conversely, every unitary matrix with $p$ as its last column is uniquely of this form.

For any non-negative measurable function $\Psi$ there is
\begin{equation}\label{eq:fullframe-disintegration}
 \int_{\mathrm U(6)}\Psi(\mathsf U)\,dm_6(\mathsf U)
 =\int_{S^{11}}\int_{\mathrm U(5)}\Psi([A_p V,p])\,dm_5(V)\,d\sigma(p).
\end{equation}
In fact, if $Q\in\mathrm U(6)$, then $QA_p=A_{Qp}V_{Q,p}$, where $V_{Q,p}=A_{Qp}^*QA_p\in\mathrm U(5)$. First replace $V$ with $V_{Q,p}V$ in the inner layer, and then replace $p$ with $Qp$ in the outer layer. Thus the probability measure defined on the right-hand side is unchanged. The formula above follows from the uniqueness of the Haar probability measure.

Let $a_n=\int_{S^{11}}|F^{[n]}|^2\,d\sigma$. For a fixed nonzero vector \(x=(u,\zeta)\in\mathbb C^5\times\mathbb C\), averaging \(\mathsf Ux/|x|\) against the Haar probability measure on \(\mathrm U(6)\) amounts to averaging against normalized surface measure on \(S^{11}\). By homogeneity,
\[
 \int_{\mathrm U(6)}|F^{[n]}(\mathsf U x)|^2\,dm_6(\mathsf U)
 =a_n(|u|^2+|\zeta|^2)^n.
\]

Replacing $A_p$ with $A_pV$ is equivalent to replacing $(u,w)\mapsto(Vu,w)$ in the local coordinates. In fact, if $|\nu|=m$, then
\[
 (Vu)^\nu w^j
 =\prod_{r=1}^5
 \left(\sum_{s=1}^5V_{rs}u_s\right)^{\nu_r}w^j
 =\sum_{|\mu|=m}d_{\mu,\nu}(V)u^\mu w^j.
\]
Therefore, after substitution, the total transverse degree of each term is still $m$, the normal degree is still $j$, and the weighted degree $m+2j$ also remains unchanged. Consequently, performing this substitution first and then retaining the terms whose weighted degree does not exceed $5$ gives the same result as truncating first and then performing the substitution. If the frame dependency is explicitly written, we have
\[
 P_{p,A_pV,h}(u,w)=P_{p,A_p,h}(Vu,w).
\]
On the other hand, the original function satisfies
\[
 F\bigl((1-hw)p+\sqrt h\,A_pVu\bigr)
 =
 \left[
 F\bigl((1-hw)p+\sqrt h\,A_pu\bigr)
 \right]_{u\mapsto Vu}.
\]
Subtracting the two equations, we see that the corresponding remainder satisfies the exact identity
\[
 E_{p,A_pV,h}(u,w)=E_{p,A_p,h}(Vu,w).
\]
Changing the horizontal frame therefore acts on the transverse variables of the remainder by one and the same unitary transformation and creates no additional error terms. For a given compact set $K$ in the interior, let
\[
 K^\sharp=\{(Vu,w):(u,w)\in K,\ V\in\mathrm U(5)\}.
\]
From compactness and $|Vu|=|u|$, $K^\sharp$ is still a compact subset of the model domain. Let $E_{p,A,h}$ denote the expansion remainder under the frame $A$; then
\[
 \sup_K|E_{p,A_p,h}|^2\le \sup_{K^\sharp}|E_{p,A_p,h}|^2
 =\sup_{K^\sharp}|E_{p,A_p V,h}|^2.
\]
We therefore integrate the left-hand side in $p$, and the right-hand side in $V$ and $p$. The average over the whole group then follows from~\eqref{eq:fullframe-disintegration}. Below, the sub-averaging estimate is carried out on the compact set $K^\sharp$ and a fixed interior neighborhood of it, with the depth upper bound chosen for the enlarged compact set. The constant still depends only on the original compact set and on the parameters already fixed.

Take a slightly larger bounded open neighborhood whose closure is still contained in $\mathcal D$, and reduce $h_K$ accordingly. The entire unitary frame is averaged point by point in this neighborhood. Let $a_n=\|F^{[n]}\|_2^2$ be the spherical square norm. The remainders of different homogeneous degrees are orthogonal by the common phase rotation. We now fix the homogeneous degree $n\ge1$ and the depth $h$, and estimate a single term of the local expansion, the one containing the monomial $u^\nu w^j$, together with its coefficient and scale factor. The coefficient varies with the unitary frame $\mathsf U\in\mathrm U(6)$, while the point $(u,w)$ stays fixed.

More precisely,
\[
 F^{[n]}(\mathsf U(u,\zeta))
 =\sum_{m=0}^n\sum_{|\nu|=m}
 A_\nu(\mathsf U)u^\nu\zeta^{n-m}.
\]
Substituting $(\sqrt h\,u,1-hw)$ and then expanding $(1-hw)^{n-m}$, the complete term corresponding to the indicator $(\nu,j)$ is
\[
 T_{\nu,j}(\mathsf U;u,w)
 =(-1)^j A_\nu(\mathsf U)\binom{n-m}{j}
 h^{m/2+j}u^\nu w^j,
 \qquad m=|\nu|,\quad 0\le j\le n-m.
\]
Fix $(u,w)$ and perform Haar averaging over the whole unitary frame:
\[
 \left(\int_{\mathrm U(6)}
 |T_{\nu,j}(\mathsf U;u,w)|^2\,dm_6(\mathsf U)\right)^{1/2}.
\]
On the selected bounded interior neighborhood, choose $C_K\ge1$ so that the moduli of all transverse coordinates and $|w|$ are at most $C_K$; then $|u^\nu w^j|\le C_K^{m+j}$. Combining the coefficient estimate proved below with the binomial coefficient estimate, we obtain
\[
 \left(\int_{\mathrm U(6)}
 |T_{\nu,j}(\mathsf U;u,w)|^2\,dm_6(\mathsf U)\right)^{1/2}
 \le a_n^{1/2}\frac{C_K^{m+j}}{\sqrt{\nu!}\,j!}(nh)^{m/2+j}.
\]
We prove the estimate one homogeneous degree at a time. Fix $n\ge1$, write the degree-$n$ component as $F^{[n]}$, and set $a_n=\|F^{[n]}\|_{L^2(S^{11})}^2$. In this proof, $\mathbb E$ denotes normalized Haar averaging over unitary frames, and $\|X\|_2=(\mathbb E|X|^2)^{1/2}$ is the corresponding root-mean-square norm.

Order the frame with its five horizontal directions first and the central direction last, and denote the resulting unitary matrix by $\mathsf U$. Written in homogeneous form
\[
 F^{[n]}(\mathsf U(u,\zeta))=\sum_{m=0}^n\sum_{|\nu|=m}A_{\nu}(\mathsf U)u^\nu\zeta^{n-m}.
\]
For fixed $(u,\zeta)$, we obtain from unitary invariance and homogeneity
\[
 \mathbb E|F^{[n]}(\mathsf U(u,\zeta))|^2=a_n(|u|^2+|\zeta|^2)^n.
\]
Next average over independent rotations of the phases of the coordinates. This removes the cross terms between distinct monomials on the left and leaves the right-hand side unchanged. Comparing the coefficient of $|u^\nu|^2|\zeta|^{2(n-m)}$, we obtain
\[
 \mathbb E|A_\nu|^2=a_n\frac{n!}{\nu!(n-m)!},\qquad
 \|A_\nu\|_2\le a_n^{1/2}\frac{n^{m/2}}{\sqrt{\nu!}}.
\]
$n!/(n-m)!\le n^m$ is used here.

Substituting $(\sqrt h\,u,1-hw)$ and using the binomial formula,
\[
 (\sqrt h\,u)^\nu(1-hw)^{n-m}
 =\sum_{j=0}^{n-m}(-1)^j\binom{n-m}{j}h^{(m+2j)/2}u^\nu w^j.
\]
Since $\binom{n-m}{j}\le n^j/j!$, after multiplying back $A_\nu$, the root mean square of the $(\nu,j)$ term is at most
\[
 a_n^{1/2}(nh)^{(m+2j)/2}\frac{|u^\nu|\,|w|^j}{\sqrt{\nu!}\,j!}.
\]
The power of $nh$ is determined by the weighted degree $m+2j$. Let $R_{n,h}$ be the remainder after subtracting all terms of weighted degree at most five. Choose a bounded open set $V$ in the model domain with $K\subset V$ and $\overline V$ still contained in the model domain. Choose $M\ge1$ so that every coordinate has modulus at most $M$ on $V$, and then take $h$ small enough that the image of $V$ lies in the unit ball.

When $nh\le1$, every term in the remainder has $m+2j\ge6$, so each term carries a factor at most $(nh)^3$. Using the triangle inequality for the frame-variable $L^2$ norm and summing the remaining nonnegative series, we obtain
\[
 \|R_{n,h}(u,w)\|_2\le a_n^{1/2}(nh)^3
 \left(\sum_{r\ge0}\frac{M^r}{\sqrt{r!}}\right)^5
 \sum_{j\ge0}\frac{M^j}{j!}.
\]
The fifth power accounts for the five horizontal variables. The ratios of successive terms in the two series are $M/\sqrt{r+1}$ and $M/(j+1)$, respectively, and both tend to zero. After squaring, we obtain $C_K a_n(nh)^6$.

When $nh>1$, the factor $(nh)^{(m+2j)/2}$ grows with the weighted degree, so the termwise estimate used above cannot be summed over all discarded terms. Instead, write the remainder as the full degree-$n$ component minus the polynomial containing the terms of weighted degree at most five. This retained polynomial contains only indices $(\nu,j)$ with $m+2j\le5$, so it has a number of terms bounded independently of $n$ and $h$. Since $|u^\nu w^j|\le M^{m+j}$ on the fixed neighborhood $V$, each term is bounded by
\[
 a_n^{1/2}\frac{M^{m+j}}{\sqrt{\nu!}\,j!}(nh)^{(m+2j)/2}
 \le a_n^{1/2}\frac{M^{m+j}}{\sqrt{\nu!}\,j!}(nh)^{5/2}.
\]
Applying the triangle inequality in the frame-variable $L^2$ norm to this finite sum shows that the root-mean-square norm of the retained polynomial is at most $C_Ka_n^{1/2}(nh)^{5/2}$.

For fixed $(u,w)$, the unitary averaging formula gives
\[
 a_n\bigl(h|u|^2+|1-hw|^2\bigr)^n\le a_n
\]
for the mean square of $F^{[n]}$ at $\mathsf U(\sqrt h\,u,1-hw)$. The quantity $h|u|^2+|1-hw|^2$ is the squared norm of $(\sqrt h\,u,1-hw)\in\mathbb C^6$, which lies in the unit ball for sufficiently small $h$ when $(u,w)$ belongs to the selected inner neighborhood. Thus the root-mean-square norm of the full function value is at most $a_n^{1/2}$. Since $nh>1$, we have $a_n^{1/2}\le a_n^{1/2}(nh)^{5/2}$. Applying the $L^2$ triangle inequality to the full function value minus the retained polynomial gives
\[
 \bigl(\mathbb E|R_{n,h}(u,w)|^2\bigr)^{1/2}
 \le a_n^{1/2}+C_Ka_n^{1/2}(nh)^{5/2}
 \le C'_Ka_n^{1/2}(nh)^{5/2}.
\]
After squaring, it is $\mathbb E|R_{n,h}(u,w)|^2\le C_Ka_n(nh)^5$. When $n=0$, the constant term remains and the remainder is zero.

Replacing $\mathsf U$ by $e^{i\theta}\mathsf U$ multiplies the degree-$n$ remainder by $e^{in\theta}$. Averaging in $\theta$ therefore eliminates cross terms between different homogeneous degrees. The total remainder is $R_h$. Take $0<r<\operatorname{dist}(K,\partial V)$. For each fixed frame and $z\in K$, subharmonicity applied to the square of the holomorphic function gives
\[
 |R_h(z)|^2\le\frac{1}{|B(0,r)|}\int_{B(z,r)}|R_h|^2\,dV
 \le\frac{1}{|B(0,r)|}\int_V|R_h|^2\,dV.
\]
Since the right-hand side is independent of $z$, we may take the supremum of the left-hand side first and then average it against the frame. By Tonelli's theorem and the orthogonality above,
\[
 \mathbb E\sup_K|R_h|^2\le C_K\int_V\sum_{n\ge1}\mathbb E|R_{n,h}|^2\,dV
 \le C'_K\sum_{n\ge1}a_n\min\{(nh)^6,(nh)^5\}.
\]

Multiply by $h^{-5-\beta}$ and interchange the two sums by non-negativity. For the summation we enlarge the set of dyadic depths to all $h=2^{-l}$ ($l=0,1,\ldots$); restricting back to $h=4^{-l}$ yields the stated estimate. For fixed $n\ge1$, the corresponding sum is
\[
 n^6\sum_{h\le1/n}h^{1-\beta}+n^5\sum_{1/n<h\le1}h^{-\beta}.
\]
Let $h_0$ be the largest dyadic depth with $h_0\le1/n$, so $h_0\le1/n<2h_0$. Writing $h=h_0 2^{-r}$ in the first sum gives
\[
 n^6 h_0^{1-\beta}\sum_{r\ge0}2^{-r(1-\beta)}
 \le\frac{n^{5+\beta}}{1-2^{-(1-\beta)}}\qquad(\beta<1).
\]
For the second sum, we extend the geometric series starting at $2h_0$ to infinity and obtain
\[
 n^5\sum_{1/n<h\le1}h^{-\beta}
 \le n^5(2h_0)^{-\beta}\sum_{r\ge0}2^{-r\beta}
 \le\frac{n^{5+\beta}}{1-2^{-\beta}}\qquad(\beta>0).
\]
After restoring the factor $a_n$ and summing over $n$, the homogeneous norm comparison above gives $\sum_{n\ge1}a_n n^{5+\beta}\lesssim_\beta\|F\|_{\mathcal H_{1-\beta,6}}^2$. If $\beta=0$, each layer in the second regime contributes $n^5$, and the number of layers grows logarithmically in $n$, so this argument does not yield a constant uniform as $\beta\to0$.

Applying the disintegration formula \eqref{eq:fullframe-disintegration}, the average over frames reduces to the integral over $p$ and the horizontal frame, which yields the assertion of the lemma:
\[
 \sum_{h\le h_K}h^{-5-\beta}\int_{S^{11}}B_{h,K}(p)^2\,d\sigma(p)
 \le C_{K,\beta}\|F\|_{\mathcal H_{1-\beta,6}}^2.
\]
This completes the proof of the lemma.
\end{proof}

To state the next lemma, fix $0<\beta<1/2$ and let $\{F_i\}_{i\ge1}$ be a sequence of functions holomorphic in a neighborhood of the closed unit ball, with $|F_i(z)|\ge1$ for all $z\in\B_6$. For each $i$ and $p\in S^{11}$, set
\[
 s_i(p):=|F_i(p)|.
\]
Write the Taylor expansion in the orthogonal coordinates centered at $p$ as
\[
 F_i((1-w)p+A_pu)
 =\sum_{m,j\ge0}C^{(i)}_{m,j}(p;u)w^j,
 \qquad
 |C^{(i)}_{m,j}(p)|_*
=\sup_{|u|\le1}|C^{(i)}_{m,j}(p;u)|.
\]
Here $C^{(i)}_{m,j}(p;u)$ is homogeneous of degree $m$ in $u$, so the weighted degree of the term $C^{(i)}_{m,j}(p;u)w^j$ is $m+2j$. Define
\[
 \rho_i(p):=\rho_5(F_i;p)
=\max\left\{1,\max_{1\le m+2j\le5}
 \left(\frac{|C^{(i)}_{m,j}(p)|_*}{s_i(p)}\right)^{1/(m+2j)}\right\}.
\]
The subscript $5$ indicates that only nonconstant blocks of weighted degree at most $5$ enter the definition. We call $\rho_i(p)$ the local horizontal inverse scale. Under the rescaling $u=\rho_i(p)^{-1}\widehat u$ and $w=\rho_i(p)^{-2}\widehat w$, each of these finitely many blocks has modulus at most $s_i(p)$ whenever $|\widehat u|,|\widehat w|\le1$. This bounds each polynomial block individually; the entire Cartesian product of these coordinate disks need not lie in the unit ball.

Define the auxiliary energy density and its total mass by
\[
 E_i(p):=s_i(p)^2\rho_i(p)^{10+2\beta},
 \qquad
 A_i:=\int_{S^{11}}E_i(p)\,d\sigma(p),
\]
where $d\sigma$ is normalized surface measure on the sphere. Thus $A_i=\int_{S^{11}}E_i\,d\sigma$ is the total auxiliary energy. The squared norm of $F_i$ is
\[
 \|F_i\|_{\mathcal H_{1-\beta,6}}^2
 =\sum_{n\ge0}\frac{(6)_n}{(1-\beta)_n}
   \|F_i^{[n]}\|_{L^2(S^{11},d\sigma)}^2.
\]
We assume
\[
 \frac{A_i}{\|F_i\|_{\mathcal H_{1-\beta,6}}^2}
 \longrightarrow+\infty.
\]
Set
\[
 d\mu_i(p):=\frac{E_i(p)}{A_i}\,d\sigma(p).
\]
Thus $\mu_i$ is a probability measure, and $\mu_i(G)$ is the fraction of the total auxiliary energy carried by a measurable set $G\subset S^{11}$.

\begin{lem}\label{polyLim}
Under the notation and assumptions above, let
\[
 X_i(p):=\max_{m+2j=5}
 \frac{|C^{(i)}_{m,j}(p)|_*}{s_i(p)\rho_i(p)^5}.
\]
Then for each fixed $\epsilon>0$,
\[
 \mu_i\{p\in S^{11}:X_i(p)>\epsilon\}\longrightarrow0.
\]
More precisely, after deleting a set whose $\mu_i$-measure tends to zero, one can pass to a subsequence along which the normalized expansion tends to a polynomial whose highest weighted degree is two or four and whose leading pure normal coefficient is nonzero.
\end{lem}
\begin{proof}
By assumption, let
\[
 \eta_i:=\frac{\|F_i\|_{\HH_{1-\beta,6}}^2}{A_i}\longrightarrow0.
\]

Fix $M\ge1$. On the set $\{\rho_i\le M\}$, use $\rho_i^{10+2\beta}\le M^{10+2\beta}$ while retaining the factor $s_i^2$. This gives
\[
 \mu_i\{\rho_i\le M\}\le\frac{M^{10+2\beta}}{A_i}\int_{S^{11}}|F_i|^2\,d\sigma
 \le M^{10+2\beta}\eta_i\longrightarrow0.
\]

For each $p$, take the unique integer $l\ge0$ such that $2^l\le\rho_i(p)<2^{l+1}$, and let $h_i(p)=4^{-l}$. Then
\[
 1\le\sqrt{h_i(p)}\rho_i(p)<2,\qquad h_i(p)<4/\rho_i(p)^2.
\]
Fix a compact set $K$ and $\epsilon>0$ as in Lemma~\ref{blow32}. If $h_i(p)>h_K$, then $\rho_i(p)<2/\sqrt{h_K}$. Since $M_K:=2/\sqrt{h_K}$ is fixed, the preceding estimate applied with $M=M_K$ shows that the $\mu_i$-measure of these centers tends to zero. Let $B_{h,K,i}$ denote the remainder supremum from the lemma for $F_i$. For each fixed depth $h\le h_K$, define
\[
 D_{i,h}=\{p:h_i(p)=h,\ B_{h,K,i}(p)>\epsilon s_i(p)\}.
\]
On this set, $s_i^2\le\epsilon^{-2}B_{h,K,i}^2$ and $\rho_i^{10+2\beta}\le 2^{10+2\beta}h^{-5-\beta}$. Although these sets depend on $i$, they are disjoint as $h$ varies. We may therefore sum over the dyadic depths and apply the full estimate in Lemma~\ref{blow32}:
\[
\begin{aligned}
 \mu_i\Bigl(\bigcup_{h\le h_K}D_{i,h}\Bigr)
 &\le \frac{2^{10+2\beta}}{\epsilon^2 A_i}
 \sum_{h\le h_K}h^{-5-\beta}\int_{S^{11}} B_{h,K,i}^2\,d\sigma\\
 &\le C_{K,\beta}\epsilon^{-2}\eta_i\longrightarrow0.
\end{aligned}
\]

Let $K_r=\{(u,w): |u|\le r,\ |w|\le r,\ 2\operatorname{Re}w-|u|^2\ge1/r\}$, $r=1,2,\ldots$. This is a list of increasing compact sets, and every compact subset of $\mathcal D$ is contained in some $K_r$. For a fixed positive integer $m$, we say that a center $p$ satisfies the level-$m$ requirements if $\rho_i(p)>m$ and, for every $1\le r\le m$, the selected depth satisfies $h_i(p)\le h_{K_r}$ and $B_{h_i(p),K_r,i}(p)/s_i(p)\le1/m$. Denote the set of centers satisfying these requirements by $G_{i,m}$. Its complement is
\[
\begin{aligned}
 G_{i,m}^{\,c}={}&\{\rho_i\le m\}\cup\bigcup_{r=1}^m\{h_i>h_{K_r}\}\\
 &{}\cup\bigcup_{r=1}^m\bigcup_{h\le h_{K_r}}
 \{p:h_i(p)=h,\ B_{h,K_r,i}(p)>s_i(p)/m\}.
\end{aligned}
\]
Call $\mu_i(G_{i,m}^{\,c})$ the failure probability at level $m$. For fixed $m$, apply the preceding bad-set estimate to each $K_r$, $1\le r\le m$, with $\epsilon=1/m$. The union bound then gives
\[
 \mu_i(G_{i,m}^{\,c})\le \mu_i\{\rho_i\le m\}
 +\sum_{r=1}^m\mu_i\{h_i>h_{K_r}\}
 +m^2\eta_i\sum_{r=1}^m C_{K_r,\beta}\longrightarrow0.
\]
Choose strictly increasing integers $i_m$ such that $\mu_i(G_{i,m}^{\,c})<1/m$ for every $i\ge i_m$. When $i_m\le i<i_{m+1}$, set $m(i)=m$ and $G_i=G_{i,m(i)}$. So $m(i)\to\infty$, $\mu_i(G_i^c)\to0$. For each fixed $K_r$, when $i$ is sufficiently large, the relative remainder over all $p\in G_i$ does not exceed $1/m(i)$.

Choose $p_i\in G_i$ arbitrarily, or along any prescribed subsequence of indices tending to infinity, and write $h_i=h_i(p_i)$, $s_i=s_i(p_i)$, $\rho_i=\rho_i(p_i)$ for brevity. From $\rho_i>m(i)$ we obtain $h_i\to0$. Denote by $P_{p_i,h_i}^{(i)}$ the polynomial corresponding to $F_i$, so
\[
 Q_i=\frac{P_{p_i,h_i}^{(i)}}{F_i(p_i)},\qquad
 g_i(u,w)=\frac{F_i((1-h_iw)p_i+\sqrt{h_i}A_{p_i}u)}{F_i(p_i)}.
\]
The denominator is taken as a complex number $F_i(p_i)$ so that the constant term of $Q_i$ is exactly $1$. Following the partial coordinates introduced before Lemma~\ref{chart31}, the Taylor expansion of $F_i$ at $p_i$ is written as
\[
 F_i((1-w)p_i+A_{p_i}u)=\sum_{a,b\ge0} C_{a,b}^{(i)}(u)w^b,
 \qquad C_{a,b}^{(i)}(u)=\sum_{|\nu|=a}c_{\nu,b}^{(i)}u^\nu.
\]
The superscript $i$ records both the function $F_i$ and the expansion center $p_i$: here the coefficients come from the Taylor expansion of $F_i$ at $p_i$ in the selected orthogonal coordinates $(u,w)$. The subscript $a$ is the total degree in the transverse variable $u=(u_1,\ldots,u_5)$, and $b$ is the degree in the normal variable $w$. More precisely, after fixing $a,b$, we collect all monomials of the form $u^\nu w^b$ with $|\nu|=a$ and take their coefficients as a homogeneous polynomial in $u$:
\[
 C_{a,b}^{(i)}(u)=\sum_{|\nu|=a}c_{\nu,b}^{(i)}u^\nu,\qquad |\nu|=\nu_1+\cdots+\nu_5.
\]
Therefore, $C_{a,b}^{(i)}(u)w^b$ is a block with transverse degree $a$ and normal degree $b$; its ordinary Taylor degree is $a+b$, while its weighted degree is $a+2b$, since each normal factor $w$ carries weight two. For example, a Taylor term is divided into a pure transverse part and a pure normal part:
\[
 C_{1,0}^{(i)}(u)+C_{0,1}^{(i)}w
 =\sum_{r=1}^5c_{e_r,0}^{(i)}u_r+c_{0,1}^{(i)}w.
\]
The transverse degree and weighted degree of the former block are both one; the ordinary degree of the latter block is one, but its weighted degree is two. Similarly, the quadratic Taylor term contains three blocks $C_{2,0}^{(i)}(u)$, $C_{1,1}^{(i)}(u)w$ and $C_{0,2}^{(i)}w^2$, of weighted degrees $2,3,4$, respectively.

For dilation $(u,w)\mapsto(\sqrt{h_i}u,h_iw)$, by homogeneity, $C_{a,b}^{(i)}(\sqrt{h_i}u)=h_i^{a/2}C_{a,b}^{(i)}(u)$. Therefore, by retaining the terms whose weighted degree does not exceed five and normalizing, we obtain
\[
 Q_i(u,w)=\sum_{a+2b\le5}\frac{h_i^{(a+2b)/2}}{F_i(p_i)}C_{a,b}^{(i)}(u)w^b.
\]
For $1\le d=a+2b\le5$, the norm of the corresponding normalized coefficient block satisfies
\[
 \frac{h_i^{d/2}|C_{a,b}^{(i)}|_*}{s_i}
 \le (\sqrt{h_i}\rho_i)^d<2^d.
\]
Because $\rho_i>1$, the maximum in the definition is attained by a nonconstant block. For this block equality holds in the first inequality, so its norm is at least $1$. All $Q_i$ lie in the same finite-dimensional polynomial space and have uniformly bounded coefficients, so a subsequence converges coefficientwise to a polynomial $P$. The maximum norm over nonconstant blocks is the maximum of finitely many continuous functions, and it is still at least $1$ in the limit; hence $P$ is nonconstant and $P(0,0)=1$.

For any fixed compact set $K\Subset\mathcal D$, choose $r$ so that $K\subset K_r$. When $m(i)\ge r$, $g_i$ is defined on $K_r$ and along this subsequence
\[
 \sup_K|g_i-P|\le\frac{B_{h_i,K_r,i}(p_i)}{s_i}+\sup_K|Q_i-P|
 \le\frac1{m(i)}+\sup_K|Q_i-P|\longrightarrow0.
\]
We claim that $P$ has no zeros in $\mathcal D$. Suppose that $P(z_0)=0$ for some $z_0\in\mathcal D$. Since $P$ is not identically zero, its Taylor expansion at $z_0$ has a first nonzero homogeneous term. Choose a direction $e$ on which that term does not vanish identically. Since $\mathcal D$ is open, there is a closed disk $|\zeta|\le r$ such that $z_0+\zeta e\in\mathcal D$. For all sufficiently large $i$, the rescaled coordinate map sends this disk into the unit ball. Thus the functions $\zeta\mapsto g_i(z_0+\zeta e)$ are zero-free and converge locally uniformly to the nonzero function $\zeta\mapsto P(z_0+\zeta e)$, which vanishes at $\zeta=0$. This contradicts the one-variable Hurwitz theorem. Hence $P$ is zero-free on $\mathcal D$.

Let $k$ be the highest weighted degree of $P$. Under the dilation $\delta_\tau(u,w)=(\tau u,\tau^2w)$, the functions $\tau^{-k}P(\delta_\tau(u,w))$ are zero-free on $\mathcal D$ and converge locally uniformly to the nonzero highest-weight part $P_k$ as $\tau\to\infty$. The same Hurwitz argument shows that $P_k$ is zero-free on $\mathcal D$. In particular, $P_k(0,1)\ne0$. Since a pure normal monomial has even weighted degree, $k$ is a positive even integer; with the degree bound $k\le5$, we have $k\in\{2,4\}$. Finally, the weight-five blocks must tend uniformly to zero on the selected centers. Otherwise, one could choose a sequence of centers for which a weight-five block stays bounded away from zero; coefficient compactness would then produce a limit with a nonzero weight-five block, contradicting the classification $k\in\{2,4\}$.
\end{proof}
The concentration lemma above gives uniform approximation and a classification of the limit polynomials on compact subsets of the model domain $\mathcal D$. To draw the consequence for energy comparisons on the sphere we also need control of the coefficient difference between neighboring centers under the change of coordinates, up to deletion of a small exceptional set. This is what the comparison below provides, and it is precisely the hypothesis of the spherical energy-transfer lemma~\ref{transferSphereN}.

We treat the sphere as a real smooth hypersurface and compute the induced area element in local coordinates; for parametrizations and volume forms of submanifolds see~\cite{LeeISM13}.

Let $p,q\in S^{11}$ be two points on the sphere. In the coordinates centered at $p$ at depth $h$, the boundary parameter of $q$ is denoted by $\omega_{p,h}(q)=(v,t)$. Let $S_{pq}$ be the map that converts the local coordinates $(u,w)$ centered at $q$ into coordinates centered at $p$. It is uniquely determined by the coordinate identity $Z_{q,h}=Z_{p,h}\circ S_{pq}$.

Centered at $p$ and $q$, the fifth-order truncated polynomials at the same depth $h$ are $P_{p,h}$ and $P_{q,h}$, respectively. To compare coefficients, first rewrite $P_{p,h}$ in the coordinates centered at $q$ via $S_{pq}$, and then examine the difference $P_{q,h}-P_{p,h}\circ S_{pq}$. The remainder estimate from the fifth-order expansion above is valid only on compact subsets of the model domain $\mathcal D$. Therefore, we first place the values of the two coordinate systems in a common interior compact set and then use the difference of the polynomials on this compact set to control the difference of their coefficients. The magnification factor $M$ is fixed first, the common compact set and the admissible upper bound $h_M$ for the depth may depend on $M$ but not on the particular $p,q$.

Write $\mathsf E_p=(p,A_p)$ and $Z_{p,h}(u,w)=(1-hw)p+\sqrt h A_pu$, and let $P_{p,h}$ denote the full fifth-order expansion polynomial defined above. Set $d(p,q)=|1-\langle q,p\rangle|^{1/2}$, where the inner product is linear in the first argument. If $d(p,q)\le M\sqrt h$, let
\[
 v=A_p^*q/\sqrt h,\qquad a:=\frac{1-\langle q,p\rangle}{h},
 \qquad D=A_p^*A_q,\qquad \ell(u)=\langle A_qu,p\rangle/\sqrt h.
\]
$a$ is uniquely determined by $p,q,h$ and records the complex normal displacement of $q$ along the $p$ direction; it is not an additionally selected parameter. On the other hand, according to the orthogonal decomposition of $q$ with respect to $\mathbb Cp\oplus p^\perp$,
\[
 q=\langle q,p\rangle p+(I-pp^*)q=(1-ha)p+\sqrt h\,A_pv.
\]
The first term is the component along $p$, and the second term is the tangential component within $p^\perp$. From $d(p,q)\le M\sqrt h$ we can also get $|a|\le M^2$. Directly decompose $Z_{q,h}$ into component along $p$ and perpendicular to $p$, we obtain
\[
 Z_{q,h}=Z_{p,h}\circ S_{pq},\qquad
 S_{pq}(u,w)=(v+Du-hwv,\ a+(1-ha)w-\ell(u)).
\]
From $|p-q|\le\sqrt2 M\sqrt h$, we obtain $|v|,\|\ell\|\le\sqrt2 M$, and $|a|\le M^2$. Here \emph{total degree} means the ordinary total degree in $u_1,\ldots,u_5,w$, with each variable counted once. The notation $\|\cdot\|_{\rm coef}$ denotes the maximum modulus of the coefficients of a polynomial of total degree at most five.

For fixed $p\in S^{11}$, the complex tangent space of the sphere at $p$ is
\[
 p^\perp=\{z\in\mathbb C^6:\langle z,p\rangle=0\}.
\]
Choose an ordered orthonormal basis $e_1(p),\ldots,e_5(p)$ of this five-dimensional complex space. The associated complex tangent frame is given by
\[
 A_pu=\sum_{j=1}^5u_je_j(p),\qquad
 \mathsf U_p=\bigl(e_1(p),\ldots,e_5(p),p\bigr).
\]
Here $A_p$ is the complex linear isometric surjection from $\mathbb C^5$ to $p^\perp$, and $\mathsf U_p$ is a $6\times6$ unitary matrix. A \emph{measurable frame} means that each coordinate of each $e_j(p)$ is a measurable function of $p$. Equivalently, each entry of the matrix $A_p$ is a measurable function of $p$.

Let $\varepsilon_1,\ldots,\varepsilon_6$ be the standard basis of $\mathbb C^6$. Following the convention of inner product on the linearity of the first variable, the orthogonal projection to $p^\perp$ is
\[
 \Pi_p z=z-\langle z,p\rangle p,\qquad
 \Pi_p\varepsilon_j=\varepsilon_j-\overline{p_j}\,p.
\]
For each $k\in\{1,\ldots,6\}$, let
\[
 U_k:=\{p\in S^{11}:p_k\ne0\},
\]
and list the indices in $\{1,\ldots,6\}\setminus\{k\}$ in increasing order as $j_1^{(k)},\ldots,j_5^{(k)}$. For $p\in U_k$, set
\[
 v_r^{(k)}(p):=\Pi_p\varepsilon_{j_r^{(k)}},\qquad 1\le r\le5.
\]
These vectors form a basis of $p^\perp$. Indeed, if $\sum_{r=1}^5c_rv_r^{(k)}(p)=0$, then $\sum_{r=1}^5c_r\varepsilon_{j_r^{(k)}}\in\ker\Pi_p=\mathbb Cp$. Its $k$th coordinate is zero, while $p_k\ne0$, so the scalar multiplying $p$ must be zero; hence every $c_r=0$. Applying Gram--Schmidt in the displayed order gives an orthonormal basis $e_1^{(k)}(p),\ldots,e_5^{(k)}(p)$ of $p^\perp$. Since the projected vectors depend smoothly on $p$ and remain linearly independent on $U_k$, this local frame is smooth there. Let $A_p^{(k)}u:=\sum_{r=1}^5u_re_r^{(k)}(p)$.

The sets $U_k$ cover $S^{11}$. Resolve their overlaps by setting
\[
 V_1=U_1,\qquad V_k=U_k\setminus\bigcup_{j<k}U_j\quad(2\le k\le6),
 \qquad A_p=A_p^{(k)}\quad(p\in V_k).
\]
Then $V_k$ consists of the points whose first nonzero coordinate is the $k$th one. The $V_k$ form a disjoint Borel partition of $S^{11}$, and the resulting frame $p\mapsto A_p$ is Borel measurable.

On each Borel set $V_j\times V_k$, the two frames are restrictions of fixed smooth local choices. For fixed $h$, Taylor expansion and the coordinate change formula show that every coefficient of $P_{q,h}-P_{p,h}\circ S_{pq}$ is a measurable function of $(p,q)$. This difference is a polynomial of total degree at most five, so it has only finitely many monomial coefficients. By definition, $\|\cdot\|_{\rm coef}$ is the maximum modulus of these coefficients. The maximum of finitely many measurable functions is measurable, so $e_h(p,q)=\|P_{q,h}-P_{p,h}\circ S_{pq}\|_{\rm coef}$ is measurable and the integral over neighboring centers is well defined.
\begin{lem}\label{bridge33}
Fix $M\ge1$, and let $F\in H_{1-\beta,6}$. For each boundary point $x$ and dyadic depth $h$, let $P_{x,h}$ denote the fifth-order truncated expansion polynomial of $F\circ Z_{x,h}$ defined above. For boundary points $p,q$, set
\[
 e_h(p,q):=\|P_{q,h}-P_{p,h}\circ S_{pq}\|_{\rm coef},\qquad
 Q_h(p):=\{q:d(p,q)\le M\sqrt h\}.
\]
Then there exists $h_M>0$ such that
\[
 \sum_{h\le h_M}h^{-5-\beta}\int_{S^{11}}
 \frac{\int_{Q_h(p)}e_h(p,q)^2\,d\sigma(q)}{\sigma(Q_h(p))}\,d\sigma(p)
 \le C_{M,\beta}\|F\|_{\HH_{1-\beta,6}}^2.
\]
The constant $C_{M,\beta}$ is independent of $F$ and $h$.
\end{lem}
\begin{proof}
Fix the set $K_0=\{u\in\mathbb C^5:|u|\le1/4\}\times\{w\in\mathbb C:|w-1|\le1/4\}$, the product of the closed ball of radius $1/4$ centered at the origin in $\mathbb C^5$ and of the closed disk of radius $1/4$ centered at $1$. On $K_0$ we have $2\operatorname{Re}w-|u|^2-h|w|^2\ge1$ for sufficiently small $h$. If $(u',w')=S_{pq}(u,w)$, both representations give the same interior point of the ball,
\[
 2\operatorname{Re}w'-|u'|^2-h|w'|^2
 =2\operatorname{Re}w-|u|^2-h|w|^2.
\]
Also, $|u'|,|w'|\le C_M$. Therefore $K_0$ and all $S_{pq}(K_0)$ fall into the same compact set $K=\{|u|,|w|\le C_M,\ 2\operatorname{Re}w-|u|^2\ge1\}\Subset\mathcal D$. Reduce $h_M$ so that the remainder estimate of Lemma~\ref{blow32} applies to $K$. To clarify the meaning of the two remainders, for any center $x\in S^{11}$ on the sphere, let
\[
 B_{h,K}(x):=\sup_{(u,w)\in K}
 \bigl|F(Z_{x,h}(u,w))-P_{x,h}(u,w)\bigr|.
\]
Therefore, $B_{h,K}(p)$ is the maximum error between the fifth-order truncated polynomial $P_{p,h}$ centered on $p$ and the original function $F\circ Z_{p,h}$ on $K$, and $B_{h,K}(q)$ is the corresponding error centered on $q$. Both measure the fifth-order expansion remainder of the same function in two sets of local coordinates.

Inserting the same function value $F(Z_{q,h})=F(Z_{p,h}(S_{pq}(u,w)))$ on $K_0$, the remainder estimates on the two sides show that the modulus of the difference polynomial $P_{q,h}(u,w)-P_{p,h}(S_{pq}(u,w))$ on $K_0$ is at most $B_{h,K}(q)+B_{h,K}(p)$. Each component of $S_{pq}$ is affine linear in $(u,w)$; substituting it into $P_{p,h}$, whose total degree is at most five, again gives a polynomial of total degree at most five. The degree may drop, or terms of equal degree may combine, but it cannot increase. Hence the difference still belongs to the fixed finite-dimensional polynomial space. Centered at $(0,1)$, take a polydisk of fixed radius inside $K_0$; for instance, we may choose a fixed $r>0$ such that
\[
 \mathcal P_r:=\{ |u_1|,\ldots,|u_5|\le r,
 |w-1|\le r\}\subset K_0.
\]
Write this polynomial as
\[
 H(u,w)=P_{q,h}(u,w)-P_{p,h}(S_{pq}(u,w))
 =\sum_{\nu,j}a_{\nu,j}u^\nu(w-1)^j.
\]
The multivariable Cauchy formula gives
\[
 |a_{\nu,j}|\le C_{\nu,j}
 \bigl(B_{h,K}(p)+B_{h,K}(q)\bigr),
 \qquad u^\nu=u_1^{\nu_1}\cdots u_5^{\nu_5},
\]
where $C_{\nu,j}$ depends only on the fixed polydisc radius and the indices $(\nu,j)$, not on $p,q,$ or $h$. Since the total degree is at most five, only finitely many coefficients occur. Applying the binomial formula
\[
 (w-1)^j=\sum_{\ell=0}^j\binom{j}{\ell}(-1)^{j-\ell}w^\ell
\]
and rewriting each $(w-1)^j$ in powers of $w$ gives the coefficient estimate in the standard monomial basis:
\[
 e_h(p,q)\le C(B_{h,K}(p)+B_{h,K}(q)).
\]
By unitary invariance, $\sigma(Q_h(p))$ is independent of $p$. Moreover, $q\in Q_h(p)$ if and only if $p\in Q_h(q)$. After interchanging the order of integration, the two squared-average terms are therefore equal. The claimed estimate now follows from Lemma~\ref{blow32}.
\end{proof}
\begin{cor}\label{centers}
Let $F_i$ be the sequence from the preceding fifth-order expansion argument, and define $d\mu_i=E_i\,d\sigma/A_i$. For each center $p$, let $l$ be the unique integer such that $2^l\le\rho_i(p)<2^{l+1}$, and set $h_i(p)=4^{-l}$. For each fixed $M\ge1$, choose the scale threshold $h_M>0$ supplied by Lemma~\ref{bridge33}. Given $\epsilon,\delta>0$, there are measurable exceptional sets $N_i\subset S^{11}$ with $\mu_i(N_i)\to0$ such that every $p\notin N_i$ with $h_i(p)\le h_M$ satisfies
\[
 \sigma\{q\in Q_h(p): e_h(p,q)>\epsilon s(p)\}
 \le\delta\sigma(Q_h(p)).
\]
\end{cor}
\begin{proof}
Following the notation of the preceding expansion argument, $s_i(p)=|F_i(p)|$, $E_i(p)=s_i(p)^2\rho_i(p)^{10+2\beta}$, $d\mu_i=E_i\,d\sigma/A_i$. Two different kinds of proportion appear here. For a fixed center $p$, surface measure controls the proportion of neighboring points $q$ in $Q_h(p)$, whereas the measure $\mu_i$ controls the proportion of energy carried by the centers that fail the requirement. Let $e_{i,h}$ denote the error corresponding to $F_i$ in Lemma~\ref{bridge33}.

Following the rules above for selecting the depth from the local horizontal inverse scale, choose $h_i(p)=4^{-l}$ for $2^l\le\rho_i(p)<2^{l+1}$. From $1\le\sqrt{h_i(p)}\rho_i(p)<2$ it follows that $h_i(p)>h_M$ implies $\rho_i(p)<2/\sqrt{h_M}$. After fixing $M$, the right-hand side is a constant that is independent of $i$, so
\[
 \mu_i\{h_i>h_M\}\le (2/\sqrt{h_M})^{10+2\beta}
 \frac{\|F_i\|_{\HH_{1-\beta,6}}^2}{A_i}\longrightarrow0.
\]
Only centers whose selected depth does not exceed $h_M$ are considered below.

Fix $p$ and write $h=h_i(p)$.
\[
 \begin{aligned}
 D_{i,h}(p)&=\{q\in Q_h(p):e_{i,h}(p,q)>\epsilon s_i(p)\},\\
 R_{i,h}(p)&=\frac{\sigma(D_{i,h}(p))}{\sigma(Q_h(p))},\qquad
 J_{i,h}(p)=\frac{1}{\sigma(Q_h(p))}\int_{Q_h(p)}e_{i,h}(p,q)^2\,d\sigma(q).
 \end{aligned}
\]
Here $R_{i,h}(p)$ is the proportion of neighboring points, and $J_{i,h}(p)$ is the inner square mean in Lemma~\ref{bridge33}. Restricting the integral to $D_{i,h}(p)$ gives
\[
 J_{i,h}(p)\ge\frac{1}{\sigma(Q_h(p))}\int_{D_{i,h}(p)}e_{i,h}(p,q)^2\,d\sigma(q)
 \ge\epsilon^2s_i(p)^2 R_{i,h}(p).
\]
Therefore, if the required proportional upper bound $R_{i,h}(p)\le\delta$ does not hold, there must be $J_{i,h}(p)>\delta\epsilon^2s_i(p)^2$. Here $\delta$ is the relative-measure threshold and $\epsilon^2$ comes from squaring the error threshold.

For each fixed $h\le h_M$, let
\[
 B_{i,h}=\{p:h_i(p)=h,\ R_{i,h}(p)>\delta\}.
\]
On $B_{i,h}$, scale grouping gives $\rho_i(p)<2/\sqrt h$. On the other hand, the local square mean satisfies the lower bound $J_{i,h}(p)>\delta\epsilon^2s_i(p)^2$ obtained above. Substituting these two estimates into the auxiliary energy $E_i(p)=s_i(p)^2\rho_i(p)^{10+2\beta}$, we obtain
\[
 \begin{aligned}
 E_i(p)&\le 2^{10+2\beta}h^{-5-\beta}s_i(p)^2\\
 &\le\frac{2^{10+2\beta}}{\delta\epsilon^2}h^{-5-\beta}J_{i,h}(p).
 \end{aligned}
\]

Since only one depth is selected for each center, the sets $B_{i,h}$ are pairwise disjoint. Integrating over the respective sets, extending the non-negative integrals to the whole sphere and applying Lemma~\ref{bridge33} gives
\[
 \begin{aligned}
 \mu_i\Bigl(\bigcup_{h\le h_M}B_{i,h}\Bigr)
 &=\frac1{A_i}\sum_{h\le h_M}\int_{B_{i,h}} E_i(p)\,d\sigma(p)\\
 &\le\frac{2^{10+2\beta}}{\delta\epsilon^2 A_i}
 \sum_{h\le h_M}h^{-5-\beta}\int_{S^{11}}J_{i,h}(p)\,d\sigma(p)\\
 &\le\frac{C_{M,\beta}}{\delta\epsilon^2}
 \frac{\|F_i\|_{\HH_{1-\beta,6}}^2}{A_i}\longrightarrow0.
 \end{aligned}
\]
Set $N_i:=\{p:h_i(p)>h_M\}\cup\bigcup_{h\le h_M}B_{i,h}$. The $\mu_i$-measure of the first set tends to zero by the preceding depth estimate, and the summation estimate shows that the measure of the second set also tends to zero. Hence $\mu_i(N_i)\to0$. For any $p\notin N_i$, by definition we have $h_i(p)\le h_M$ and $R_{i,h_i(p)}(p)\le\delta$. Since $R_{i,h}(p)=\sigma\{q\in Q_h(p):e_{i,h}(p,q)>\epsilon s_i(p)\}/\sigma(Q_h(p))$, it follows that
\[
\sigma\{q\in Q_{h_i(p)}(p):e_{i,h_i(p)}(p,q)>\epsilon s_i(p)\}\le\delta\,\sigma(Q_{h_i(p)}(p)).
\]
This is the required local proportion estimate, and the proof is complete.
\end{proof}

After $p$ is fixed, the frame at $q$ can be chosen as the orthonormalization of the orthogonal projection of the frame at $p$ onto $q^\perp$. Let $B=(I-qq^*)A_p$; here $qq^*$ is the orthogonal projection to the line $\mathbb Cq$, so the column vectors of $B$ all belong to $q^\perp$. When $hM^2$ is sufficiently small, $B^*B$ is positive definite, so $A_q=B(B^*B)^{-1/2}$ and $A_q^*A_q=I$ can be defined, so the column vectors of $A_q$ form an orthonormal basis of $q^\perp$.

The relative matrix $D=A_p^*A_q$ between it and the original frame $A_p$ is calculated below. From $q=(1-ha)p+\sqrt h A_pv$ and $A_p^*p=0$, we have $A_p^*q=\sqrt h v$. Then
\[
 B^*B=A_p^*(I-qq^*)A_p=I-(A_p^*q)(A_p^*q)^*=I-hvv^*.
\]
Because $B^*B$ commutes with its square root and inverse square root,
\[
 D=A_p^*B(B^*B)^{-1/2}=B^*B(B^*B)^{-1/2}=(B^*B)^{1/2}=(I-hvv^*)^{1/2}.
\]
The matrix $vv^*$ vanishes on $v^\perp$ and has eigenvalue $|v|^2$ in the direction of $v$. Thus $(I-hvv^*)^{1/2}$ acts as the identity on $v^\perp$ and as multiplication by $\sqrt{1-h|v|^2}$ in the direction of $v$. Since $|v|\le\sqrt2M$, when $hM^2$ is small enough we have $h|v|^2\le1/2$, and
\[
 0\le 1-\sqrt{1-h|v|^2}=\frac{h|v|^2}{1+\sqrt{1-h|v|^2}}\le h|v|^2\le 2M^2h.
\]
Therefore, the operator norm satisfies $\|D-I\|\le2M^2h$, that is, $D=I+O_M(h)$. Here the subscript $M$ indicates that the implicit constant can depend on a fixed magnification factor $M$. Changing the frame amounts to making unitary substitutions in the variables of $q$, which changes the coefficient norms by at most a fixed factor. Since the range of $A_q$ is $q^\perp$, we have $\langle A_qu,q\rangle=0$ for every $u\in\mathbb C^5$. Substitute $q=(1-ha)p+\sqrt h A_pv$. From $D=A_p^*A_q$, we have $\langle A_qu,A_pv\rangle=\langle Du,v\rangle$. Then
\[
 0=\langle A_qu,q\rangle=(1-h\bar a)\langle A_qu,p\rangle+\sqrt h\,\langle Du,v\rangle.
\]
For sufficiently small $h$, we have $1-h\bar a\ne0$. Dividing the preceding identity by $\sqrt h$ and using $\ell(u)=\langle A_qu,p\rangle/\sqrt h$ gives
\[
 -\ell(u)=\frac{\langle Du,v\rangle}{1-h\bar a}.
\]
In addition, from $|q|=1$ and the orthogonal decomposition above,
\[
 1=|1-ha|^2+h|v|^2=1-2h\operatorname{Re}a+h^2|a|^2+h|v|^2.
\]
Eliminate $1$ on both sides and divide by $h>0$ to get
\[
 2\operatorname{Re}a=|v|^2+h|a|^2.
\]
We now compare the coordinate change $S_{pq}$ with the flat model translation
\[
T_{(v,t)}(u,w)=\left(u+v,\ w+\langle u,v\rangle+\frac{|v|^2}{2}+it\right).
\]
Let $t=\operatorname{Im}a$. The sphere equations give
\[
1=|1-ha|^2+h|v|^2,\qquad 2\operatorname{Re}a=|v|^2+h|a|^2,
\]
and consequently
\[
a-\left(\frac{|v|^2}{2}+it\right)=\frac h2|a|^2=O_M(h).
\]
Thus the constant term of the second component of $S_{pq}$ differs from the translation constant $|v|^2/2+it$ by $O_M(h)$, and its $w$-coefficient is $1-ha=1+O_M(h)$. The first components satisfy
\[
v+Du-hwv=(u+v)+(D-I)u-hwv.
\]
Since $D-I=O_M(h)$ and $|v|\le\sqrt2M$, every coefficient of the first $d$ components of $S_{pq}$ differs from that of $T_{(v,t)}$ by $O_M(h)$. Moreover,
\[
-\ell(u)=\frac{\langle Du,v\rangle}{1-h\bar a},
\]
so, using $D-I=O_M(h)$ and $|a|\le M^2$,
\[
\left\|\frac{\langle D(\cdot),v\rangle}{1-h\bar a}-\langle\cdot,v\rangle\right\|_{\rm coef}=O_M(h).
\]
For $h$ small enough that $|ha|\le1/2$, we have $|1-h\bar a|^{-1}\le2$ and $|(1-h\bar a)^{-1}-1|\le2h|a|$. This shows that the constant terms, the linear coefficients in $u$, and the remaining coefficients of $S_{pq}$ and $T_{(v,t)}$ differ by $O_M(h)$ term by term; that is,
\[
S_{pq}=T_{(v,t)}+O_M(h)\qquad\text{(coefficientwise)}.
\]
Here $O_M(h)$ denotes a coefficientwise estimate after fixing $M$, with an implicit constant depending on $M$. Since $|a|\le M^2$, the curvature correction in this normal constant term is at most $hM^4/2$; thus the bound depends on $M$ and is not uniform in $M$ from this condition alone.

Assume that $Q_p=P_{p,h}/F(p)$ has total degree at most five and uniformly bounded coefficients. For fixed $M$, the parameters $v,t$ are bounded and $S_{pq}$ differs from $T_{(v,t)}$ in every coefficient by $O_M(h)$. Substituting these maps into $Q_p$ and expanding, each monomial has at most five factors, so the finite-dimensional Lipschitz estimate on a bounded set gives
\[
\bigl\|Q_p\circ S_{pq}-Q_p\circ T_{(v,t)}\bigr\|_{\rm coef}\le C_M h.
\]
Here $C_M$ depends on the uniform coefficient bounds and the degree bound for $Q_p$, but not on the particular centers $p,q$. Therefore, when replacing the true coordinate transformation with a flat translation, the normalized error is still $O_M(h)$.

Continue with the sequence used in the preceding fifth-order expansion argument, and equip the sphere with the probability measures $d\mu_i=E_i\,d\sigma/A_i$. For each center $p$, choose the dyadic scale $L=2^l$ so that $L\le\rho_5(F_i;p)<2L$, set $h=L^{-2}$, and write $P=P_{p,h}/F_i(p)$. All limits below are taken along the same subsequence.
\begin{lem}\label{select34}
After passing to a subsequence, there exist a fixed $k\in\{2,4\}$, constants $\eta,\delta>0$, and measurable center sets $D_i$ with $\mu_i(D_i)\ge2\delta$ such that, for the normalized polynomial $P=P_{p,h}/F_i(p)$ at each $p\in D_i$,
\begin{enumerate}
\item the dyadic scale satisfies $\inf_{p\in D_i}L_i(p)\to\infty$ as $i\to\infty$;
\item the coefficient block of the pure normal term $w^{k/2}$ has norm at least $\eta$;
\item the coefficient norms of all blocks of weighted degree greater than $k$ tend to zero uniformly in $p\in D_i$.
\end{enumerate}
These choices are made before the magnification factor $\kappa$ is fixed.
\end{lem}
\begin{proof}
Recall that $d\mu_i=E_i\,d\sigma/A_i$. Let $G_i$ be the good set obtained by the diagonal selection in the preceding fifth-order expansion argument. Then $\mu_i(G_i)\to1$. Denote the normalized polynomial at a center $p\in G_i$ by $P_{i,p}$ and write
\[
 P_{i,p}(u,w)=\sum_{a+2b\le5}H_{a,b}^{(i,p)}(u)w^b.
\]
Write $c_i(p)=H_{0,2}^{(i,p)}$ and $b_i(p)=H_{0,1}^{(i,p)}$ for the coefficients of $w^2$ and $w$, respectively. Also set
\[
 R_{i,j}(p)=\max_{a+2b=j}|H_{a,b}^{(i,p)}|_*,\qquad
 R_{i,\ge3}(p)=\max_{3\le j\le5}R_{i,j}(p).
\]

Suppose first that there is a fixed $\eta>0$ such that
\[
 \alpha_0:=\limsup_{i\to\infty}\mu_i\{p\in G_i:|c_i(p)|\ge\eta\}>0.
\]
By the definition of the limit superior, we can choose a subsequence $i_r$ such that each set $\{p\in G_{i_r}:|c_{i_r}(p)|\ge\eta\}$ has $\mu_{i_r}$-measure at least $\alpha_0/2$. Take these sets as the selected center sets. They have uniformly positive measure, and $|c_{i_r}(p)|\ge\eta$ throughout. The preceding fifth-order expansion shows that every coefficient block of weight greater than four tends uniformly to zero on these sets. Thus we may take $k=4$.

In the remaining case, for every fixed $t>0$,
\[
\mu_i\{p\in G_i:|c_i(p)|\ge t\}\longrightarrow0.
\]
For each positive integer $r$, take the threshold $1/r$ and choose an index $i_r$ larger than the previous one so that
\[
 \mu_{i_r}(G_{i_r}^c)<1/r,\qquad
 \mu_{i_r}\{p\in G_{i_r}:|c_{i_r}(p)|>1/r\}<1/r.
\]
Set $D_r=\{p\in G_{i_r}:|c_{i_r}(p)|\le1/r\}$. Then $\mu_{i_r}(D_r)\ge1-2/r$, and $|c_{i_r}(p)|\le1/r$ holds uniformly on $D_r$. Thus convergence in measure has been converted into a uniform estimate after passing to a subsequence and removing sets of vanishing measure.

Take any sequence $r_j\to\infty$ and centers $p_j\in D_{r_j}$. By the compactness conclusion of the preceding fifth-order expansion, the corresponding polynomials have a coefficientwise convergent subsequence. Since $|c_{i_{r_j}}(p_j)|\le1/r_j$, the coefficient of $w^2$ vanishes in every such limit. The limiting polynomial therefore has highest weighted degree two, and its coefficient of $w$ is nonzero. We now prove the two resulting uniform estimates.

\smallskip \noindent (1) Suppose that $\sup_{p\in D_r}R_{i_r,\ge3}(p)$ does not tend to zero. Then there are $\epsilon_0>0$, a subsequence $r_j\to\infty$, and centers $p_j\in D_{r_j}$ such that
\[
 R_{i_{r_j},\ge3}(p_j)\ge\epsilon_0.
\]
Here $p_j$ is a center at which the required smallness estimate fails. The center may depend on $j$; the supremum need not be attained, since the threshold can be decreased slightly when choosing $p_j$. Apply the preceding compactness argument to this sequence and pass to a coefficientwise convergent subsequence of the corresponding polynomials. Because their degrees are uniformly bounded, coefficientwise convergence implies uniform convergence of each transverse homogeneous block on the closed unit ball. The norm of each block, and hence the maximum of the finitely many block norms, therefore converges. The limit still has a block of weighted degree at least three with norm at least $\epsilon_0$, contradicting the fact that its highest weighted degree is two.

\smallskip \noindent (2) We claim that there are $\eta_2>0$ and $r_0$ such that $|b_{i_r}(p)|\ge\eta_2$ for every $r\ge r_0$ and every $p\in D_r$. Otherwise, we could choose a subsequence $r_j\to\infty$ and points $p_j\in D_{r_j}$ such that
\[
 |b_{i_{r_j}}(p_j)|<1/j.
\]
Passing once more to a coefficientwise convergent subsequence gives a limit in which the coefficient of $w$ is zero, contradicting the fact that a limit whose highest weighted degree is two has nonzero pure normal coefficient. The claimed uniform lower bound follows. Pointwise nonvanishing alone would not suffice, since the coefficients could tend to zero along a sequence of centers; what rules this out is the compactness conclusion of the preceding fifth-order expansion.

In the present case, after discarding finitely many indices, $\mu_{i_r}(D_r)\ge1/2$. The coefficient blocks of weights three through five tend uniformly to zero on $D_r$, while the coefficient of $w$ has a uniform positive lower bound. Hence we may take $k=2$. In the first case, we obtained $k=4$ on sets of uniformly positive measure. In either case, these choices precede the choice of the magnification parameter. The coefficient functions are measurable in the center, and the norm of each transverse homogeneous block on the closed unit ball is a continuous function of its finitely many coefficients. Thus the center sets used above are measurable.

Thus, after passing to a subsequence, there are a fixed $k\in\{2,4\}$, constants $\eta,\delta>0$, and measurable center sets $D_i$ with $\mu_i(D_i)\ge2\delta$. On these sets the inverse scales tend uniformly to infinity, the coefficient of the pure normal term $w^{k/2}$ has modulus at least $\eta$, and every block of weighted degree greater than $k$ tends uniformly to zero. These are precisely the conclusions required in the lemma.
\end{proof}

We now group the centers by scale, choose pairwise disjoint balls in each group, and cover each group by their fourfold dilates, as in the standard covering argument of real-variable analysis; see~\cite{SteinHA93}. The scale and amplitude comparisons proved here control the overlap of the target sets coming from different groups.

To keep track of the scales, we temporarily restore the center and sequence indices. Recall that $\rho_5(F_i;p)$ is the local horizontal inverse scale defined above. The subscript $5$ indicates that it is determined by the nonconstant coefficient blocks of weighted degree at most $5$. For each center $p$, choose the unique integer $l=l_i(p)$ such that
\[
 2^l\le\rho_5(F_i;p)<2^{l+1}.
\]
Set $L_i(p)=2^l$ and define the corresponding depth by
\[
 h_i(p)=4^{-l}=L_i(p)^{-2}
\]
Lemma~\ref{select34} first selects $k,\eta,\delta$ and the center sets $D_i$, with $\inf_{p\in D_i}L_i(p)\to\infty$. We then fix the magnification factor $\kappa$ and let $i$ increase. It follows that
\[
 \sup_{p\in D_i}h_i(p)\kappa^2
 =\frac{\kappa^2}{(\inf_{p\in D_i}L_i(p))^2}\longrightarrow0.
\]
We suppress the sequence index below and write $L=L_i(p)$ for the dyadic inverse-scale parameter. To distinguish this parameter from the radius of a model box, we denote the latter by $b$ (for example, $8\kappa$ or $\kappa/4$). The horizontal radius is $r=\kappa/L=\kappa\sqrt h$, so $h\kappa^2=r^2$ is the corresponding normal depth after dilation. For the geometric estimates below, take $i\ge i_0(\kappa)$ so that every selected center satisfies $h\kappa^2\le1/32$. The threshold index $i_0$ may depend on $\kappa$, whereas the volume-comparison constants do not.

Fix $\kappa$ sufficiently large, and then take $i$ sufficiently large. Group the centers by $L$ and by $S\le s<2S$, where $S$ ranges over dyadic values, and set $r=\kappa/L$. Here $B(p,r)=\{q\in S^{11}:|1-\langle q,p\rangle|^{1/2}<r\}$ is a nonisotropic ball on the sphere. For each selected center $p$ and each $q\in B(p,4r)$, let $\omega_{p,h}(q)=(v,t)$ be the boundary parameter from the preceding adjacent-center comparison. Set $x=\sqrt{1-h|v|^2-h^2t^2}$. Then
\[
 q=(x-iht)p+\sqrt h A_pv,\qquad d\sigma(q)=c_6 h^6 x^{-1}\,dv\,dt.
\]
Indeed, $q\in B(p,4r)$ implies $1-x\le |1-\langle q,p\rangle|\le16h\kappa^2$, hence $x\ge1/2$. In this hemisphere, write the other eleven real coordinates as $Y$, so that the sphere is given by $x=\sqrt{1-|Y|^2}$. The surface-area factor is $\sqrt{1+|\nabla_Yx|^2}=1/x$. Ten coordinates are scaled by $\sqrt h$ and the remaining coordinate by $h$, so the Jacobian is $h^6/x$, up to the fixed normalization of surface measure. In particular, $1\le x^{-1}\le2$.

We check the parameter-domain inclusions in both directions. If $q\in B(p,4r)$, then $h|t|\le16h\kappa^2$ and $h|v|^2=1-|\langle q,p\rangle|^2\le2(1-x)\le32h\kappa^2$, so the parameter lies in the model box $B_{8\kappa}$. Conversely, if $(v,t)\in B_{\kappa/4}$, then $|v|<\kappa/4$ and $|t|<\kappa^2/16$. The bound $h\kappa^2\le1/32$ implies $h|v|^2+h^2t^2<1$, so the positive root $x=\sqrt{1-h|v|^2-h^2t^2}$ is well defined. Rationalizing gives
\[
 \frac{1-x}{h}=\frac{|v|^2+ht^2}{1+x}\le\kappa^2\left(\frac1{16}+\frac{h\kappa^2}{256}\right)
\]
and hence
\[
 |1-\langle q,p\rangle|\le1-x+h|t|
 \le h\kappa^2\left(\frac18+\frac{h\kappa^2}{256}\right)<r^2.
\]
Consequently, $B_{\kappa/4}$ is mapped into $B(p,r)$. Combining the upper and lower bounds for $|B_b|=b^{12}|B_1|$ and the surface-area factors, we obtain
\[
 h^6\kappa^{12}\lesssim\sigma(B(p,r))\le\sigma(B(p,4r))\lesssim h^6\kappa^{12}.
\]
Here $h^6\kappa^{12}=r^{12}$ and the comparison constants are independent of $i,p,\kappa$.

Take $M=4\kappa$. We first work on the center set $D_i$ selected in Lemma~\ref{select34}, and write $h_i(p)$ for the depth at $p$. By the diagonal selection in Lemma~\ref{select34} and the inequality $1\le\sqrt{h_i(p)}\rho_i(p)<2$, we have
\[
 \sup_{p\in D_i} h_i(p)\le \frac{4}{(\inf_{p\in D_i}\rho_i(p))^2}\longrightarrow0.
\]
First fix $\kappa$ sufficiently large. The term-by-term error resulting from the translation substitution and its combination with the normalized polynomial is $C(\kappa)h_i(p)$. Hence we may require $i\ge i_1(\kappa)$ so that all these errors satisfy
\[
 C(\kappa)\sup_{p\in D_i} h_i(p)\le\kappa^{-6}/3.
\]

Let $P^\flat$ be the truncation of $P$ to weighted degree at most $k$, and take $M=4\kappa$. The neighboring-center comparison excludes a set of relative measure at most $\kappa^{-9}$. Choose its error threshold, as well as the errors from replacing the coordinate map by the flat translation and discarding the higher-weight blocks, so that each of the three errors is at most $\kappa^{-6}/3$. First fix $\kappa$; then take $i$ sufficiently large so that the coordinate and truncation errors meet their bounds. The frame-comparison error is absorbed by taking the threshold smaller, if necessary, by the fixed frame-change constant. Let $D_i^*$ be the set remaining after these exclusions. Since $\mu_i(D_i)\ge2\delta$ and $\mu_i(D_i\setminus D_i^*)=o(1)$, for all sufficiently large $i$ we have $\mu_i(D_i^*)\ge\delta$. Fix $p\in D_i^*$ and put $h=h_i(p)$. Define the exceptional neighboring set inside $B(p,4r)$ by
\[
 N_p:=\left\{q\in B(p,4r):
 \left\|\frac{P_{q,h}}{F_i(p)}-P^\flat\circ T_{(v,t)}\right\|_{\rm coef}>\kappa^{-6}
 \right\},
\]
where $(v,t)$ is the local boundary parameter of $q$ relative to $p$, $P_{q,h}$ is the local expansion polynomial centered at $q$ at scale $h$, and $P^\flat$ is the truncation of $P=P_{p,h}/F_i(p)$, the normalized polynomial at the center $p$, to weighted degree at most $k$. Here $\sigma(N_p)\le\kappa^{-9}\sigma(B(p,4r))$. The set $N_p$ is defined on the whole ball $B(p,4r)$ and does not require the target point $q$ to belong to the candidate center set. For any
\[
 q\in B(p,4r)\setminus N_p,
\]
according to the definition of $N_p$, we have
\[
 \left\|\frac{P_{q,h}}{F_i(p)}-P^\flat\circ T_{(v,t)}\right\|_{\rm coef}
 \le \kappa^{-6}.
\]

Let $C_{\rm vol}$ denote the constant in the preceding volume comparison. Then
\[
 \frac{\sigma(N_p\cap B(p,r))}{\sigma(B(p,r))}
 \le \kappa^{-9}\frac{\sigma(B(p,4r))}{\sigma(B(p,r))}
 \le C_{\rm vol}4^{12}\kappa^{-9}.
\]
If the candidate set occupies a proportion at least $c_*>0$ of the ball before the exceptional points are deleted (with $c_*=1$ for the whole ball), then it suffices to choose $\kappa$ so that
\[
 C_{\rm vol}4^{12}\kappa^{-9}<c_*/2,\qquad \kappa^{-6}<\eta/2.
\]
Consequently, even if all exceptional points lie in the candidate set, the remaining proportion is at least $c_*/2$. Moreover, the highest normal coefficient, whose modulus is at least $\eta$, still has modulus at least $\eta/2$ after this perturbation. Here $c_*$ depends on the fixed model parameter, but is independent of $i,\kappa$.

Set $D_i(L,S)=\{p\in D_i^*: L\le\rho_i(p)<2L,\ S\le s_i(p)<2S\}$, where $L,S$ are integer powers of two. If $p,q\in D_i(L,S)$ and $q\in B(p,4r)\setminus N_p$, then $s(q)/s(p)<2$, and since $h=L^{-2}$ and $\rho_5(q)<2L$, we have $\sqrt h\,\rho_5(q)<2$. Hence the coefficient blocks of $P_{q,h}/F_i(p)$ of weighted degree at most $5$ are uniformly bounded. Therefore, the constant term of $P^\flat$ and its weighted-degree-$(k-1)$ part after translation satisfy the hypotheses of Lemma~\ref{thin28}. The corresponding model polynomial can be written in the form of that lemma, with lower-order terms included in the coefficient polynomials. Applying Lemma~\ref{thin28} and the substitutions above, and then adding back the exceptional points, we obtain
\[
 \sigma(D_i(L,S)\cap B(p,4r))\le C_\eta\kappa^{-\gamma_k}\sigma(B(p,r)),
 \qquad (\gamma_2,\gamma_4)=(7,5).
\]

Take $v=\kappa y$, $t=\kappa^2\tau$ within $B_{\kappa/4}$, and consider
\[
 G(y,\tau)=\kappa^{-k}P^\flat(\kappa y,\kappa^2(|y|^2/2+i\tau)).
\]
Since $P=P_{p,h}/F_i(p)$, the constant term of $P$ is $1$. If the coefficient block with weight $j=a+2b$ is denoted by $C^{(i)}_{a,b}(p;u)$, then the definitions of $h=L^{-2}$, $L\le\rho_i(p)<2L$ and the local horizontal inverse scale $\rho_i(p)$ give the bound
\[
 h^{j/2}\frac{|C^{(i)}_{a,b}(p)|_*}{s_i(p)}
 \le h^{j/2}\rho_i(p)^j
 =\left(\frac{\rho_i(p)}{L}\right)^j<2^j.
\]
For each $j\le k$, the corresponding coefficient block is uniformly bounded. Since $P^\flat$ contains only blocks of weight at most $k$, all its coefficients are bounded independently of $i$ and $\kappa$. After the dilation and normalization, its weight-$j$ part carries the factor $\kappa^{j-k}\le1$. Hence $|G|\le M_0$ on the fixed box $B_{1/4}$, with $M_0$ independent of $i,\kappa$. The coefficient of the pure term $\tau^{k/2}$ has modulus at least $\eta$. On this fixed finite-dimensional polynomial space, the $L^2$ norm on an open box is equivalent to the coefficient norm. By compactness of the set of polynomials whose coefficient of $\tau^{k/2}$ has modulus at least $\eta$ and whose remaining coefficients are uniformly bounded, the infimum of this $L^2$ norm is positive. Therefore the normalized box average of $|G|^2$ has a positive lower bound $c_\eta$ independent of $i,\kappa$.
\[
 A=\{(y,\tau)\in B_{1/4}:|G(y,\tau)|^2\ge c_\eta/2\}
\]
then there is
\[
 c_\eta\le \frac{1}{|B_{1/4}|}\int_{B_{1/4}}|G|^2\,dy\,d\tau
 \le \frac{c_\eta}{2}+M_0^2\frac{|A|}{|B_{1/4}|}.
\]

The first term on the right is the contribution of the complement of $A$, where $|G|^2<c_\eta/2$, and the second term uses the uniform upper bound $|G|\le M_0$. Therefore $|A|/|B_{1/4}|\ge c_\eta/(2M_0^2)$. The dilation here is the parameter transformation $(y,\tau)\mapsto(v,t)=(\kappa y,\kappa^2\tau)$. The variable $y\in\mathbb C^5$ has ten real coordinates, and each coordinate is amplified by $\kappa$, so the volume factor in these ten directions is $\kappa^{10}$; the real variable $\tau$ is amplified by $\kappa^2$ and contributes the factor $\kappa^2$. Thus, relative to the model parameter measures $dy\,d\tau$ and $dv\,dt$, the real Jacobian of the transformation is
\[
 \left|\det\frac{\partial(v,t)}{\partial(y,\tau)}\right|=\kappa^{10}\kappa^2=\kappa^{12}.
\]
On the other hand, the area element in spherical coordinates is $d\sigma=c_6h^6x^{-1}dv\,dt$, and in the present region $1\le x^{-1}\le2$, the corresponding spherical area after parameter dilation is comparable to $h^6\kappa^{12} dy\,d\tau$. Also $r=\kappa\sqrt h$, and $\sigma(B(p,r))\asymp r^{12}=h^6\kappa^{12}$, where the comparison constant is independent of $i,\kappa$. Since $A$ occupies a fixed proportion of the fixed box $B_{1/4}$, its image also occupies a fixed proportion of $B(p,r)$. By the exception ratio estimate above, if $\kappa$ is sufficiently large, deleting the exceptional neighbors leaves a set $T_p\subset B(p,r)$ with $\sigma(T_p)\ge c'_\eta\sigma(B(p,r))$.

For $q\in T_p$, take the constant term in the adjacent-point expansion and apply the reverse triangle inequality to obtain
\[
 \left|\frac{s(q)}{s(p)\kappa^k}-|G(y,\tau)|\right|\le\kappa^{-6-k}.
\]
Recall $m_\eta=\sqrt{c_\eta/2}$. Choose $\kappa_0(\eta)$ so large that $\kappa^{-6-k}\le m_\eta/2$ whenever $\kappa\ge\kappa_0(\eta)$; then
\[
 \frac{m_\eta}{2}\,s(p)\kappa^k\le s(q)\le (M_0+1)s(p)\kappa^k.
\]
From the grouping condition $s(p)\asymp S$, we obtain $s(q)\asymp_\eta S\kappa^k$. The comparison constants here only depend on the fixed coefficient bounds, grouping constants, $k$ and $\eta$ (via target height $m_\eta$ ), and are independent of $i,\kappa$. The required threshold $i_0(\kappa)$ may depend on $\kappa$.

We now explain how these coefficient estimates yield $\rho_5(q)\asymp_\eta L/\kappa$. For $1\le j\le5$, let $A_j(q)$ be the norm of the weighted-degree-$j$ coefficient block of $P_{q,h}/F_i(p)$; here $P_{q,h}$ is the expansion centered at $q$ but still using the scale $h=L^{-2}$ of the center $p$. The parameter of the translation map $T_{(v,t)}$ satisfies $|v|\lesssim\kappa$ and $|t|\lesssim\kappa^2$. In the translation formula, $u,v$ have weight $1$ and $w,t$ have weight $2$. Hence a monomial of weight $m$ produces only terms of weight at most $m$ under translation, and the coefficient of weight $j$ involves at most $m-j$ powers of the parameter, so it is bounded by $O(\kappa^{m-j})$. Since $P^\flat$ contains only terms with $m\le k$, for $j\le k$ the total translation contribution is at most $C\kappa^{k-j}$. Combining this with the coefficient comparison error $\kappa^{-6}$ gives
\[
 A_j(q)\le C\kappa^{k-j},\qquad 1\le j\le k.
\]
When $j>k$, $P^\flat\circ T_{(v,t)}$ cannot produce a term of weight $j$, since translation never increases weighted degree; therefore the weight-$j$ term comes entirely from the error. Since $j\le5$, $k\in\{2,4\}$, and hence $k-j\ge-3$, we have $\kappa^{-6}\le\kappa^{k-j}$ for $\kappa\ge1$. Thus the same upper bound also holds for $k<j\le5$.

The weight of a pure $w^{k/2}$ term is exactly $k$. The only way to obtain a pure $w^{k/2}$ term after translation is to start with the pure $w^{k/2}$ term of the original polynomial: if a weighted-$k$ term containing $u$ is to lose all powers of $u$ under translation, its $w$-degree becomes less than $k/2$, so it cannot contribute to $w^{k/2}$. Hence the pure normal coefficient is unchanged in the main translation term. Taking the coefficient error of at most $\kappa^{-6}$ into account and choosing $\kappa$ as above so that $\kappa^{-6}\le\eta/2$, we obtain
\[
 A_k(q)\ge\eta/2.
\]

To convert the bounds on $A_j(q)$ into bounds on $\rho_5(q)$, let $R_j(q)$ be the norm of the weight-$j$ coefficient block in the Taylor expansion at $q$. By definition,
\[
 A_j(q)=h^{j/2}\frac{R_j(q)}{s(p)},
 \qquad
 \rho_5(q)=\max\left\{1,\max_{1\le j\le5}\left(\frac{R_j(q)}{s(q)}\right)^{1/j}\right\}.
\]
Since $h=L^{-2}$, this can also be written as
\[
 \rho_5(q)=\max\left\{1,
 L\max_{1\le j\le5}\left(\frac{s(p)}{s(q)}A_j(q)\right)^{1/j}\right\}.
\]
As noted above, there are constants $0<c_\eta\le C_\eta$ such that $c_\eta\kappa^k\le s(q)/s(p)\le C_\eta\kappa^k$, and these constants are independent of $i,\kappa$. Combining $A_j(q)\le C\kappa^{k-j}$, for each $j$ we have
\[
 L\left(\frac{s(p)}{s(q)}A_j(q)\right)^{1/j}
 \le C_\eta L\left(\frac{\kappa^{k-j}}{\kappa^k}\right)^{1/j}
 =C_\eta\frac{L}{\kappa}.
\]
Taking $j=k$ and using $A_k(q)\ge\eta/2$ and $s(q)/s(p)\le C_\eta\kappa^k$ gives the reverse lower bound
\[
 L\left(\frac{s(p)}{s(q)}A_k(q)\right)^{1/k}
 \ge c_\eta\frac{L}{\kappa}.
\]
Finally, by $L\ge\kappa$, the additional constant term $1$ in the definition can also be controlled by $L/\kappa$. Then
\[
 \rho_5(q)\asymp_\eta L/\kappa,\qquad q\in T_p.
\]
The comparison constant depends only on the fixed $k,\eta$ and the previously established uniform coefficient bound, and not on $i,\kappa$.

For each nonempty $D_i(L,S)$, select a maximal pairwise disjoint family of balls $B_p=B(p,r)$ with $r=\kappa/L$. All balls in the same group have the same radius. By maximality and the triangle inequality, their fourfold dilates cover the group. The measure estimate for $D_i(L,S)\cap B(p,4r)$ and the measure, amplitude, and inverse-scale estimates for $T_p\subset B_p$ are exactly the hypotheses of the spherical energy-transfer lemma~\ref{transferSphereN}. Apply that lemma with
\[
 n=6,\quad d=5,\quad a=5+\beta,\quad C=D_i^*,\quad s=s_i,\quad \rho=\rho_i.
\]
In this case $2a=10+2\beta$, so $E=s_i^2\rho_i^{10+2\beta}=E_i$. Since $0<A_i<\infty$, and $\int_{D_i^*} E_i\,d\sigma=\mu_i(D_i^*)A_i\ge\delta A_i$, for every sufficiently large fixed $\kappa$ and all $i\ge i_0(\kappa)$, we obtain with a constant independent of $i,\kappa$
\[
 \delta A_i\le C_\eta\kappa^{10+2\beta-2k-\gamma_k} A_i.
\]
Since $0<\beta<1/2$, when $k=2$, $\gamma_2=7$, so the total exponent of $\kappa$ is $10+2\beta-2k-\gamma_k=10+2\beta-4-7=-1+2\beta<0$. When $k=4$, $\gamma_4=5$, the total exponent is $10+2\beta-8-5=-3+2\beta<0$. Therefore, take $\kappa$ sufficiently large so that the coefficient $C_\eta\kappa^{10+2\beta-2k-\gamma_k}$ on the right-hand side is smaller than the fixed positive number $\delta$, and then take $i$ sufficiently large in the order described above; this contradicts the lower bound $\delta A_i$ on the left-hand side. Hence we obtain the estimate
\[
 \int s^2\rho_5^{10+2\beta}d\sigma\lesssim_\beta\|F\|_{\HH_{1-\beta,6}}^2.
\]
Combining Lemmas~\ref{radial30} and~\ref{chart31}, we apply this estimate to $F(z)=f(rz)/c$. Since $1/F(z)=c/f(rz)$, letting $r\uparrow1$ and applying the monotone convergence theorem to the coefficient series gives
\begin{equation}\label{eq:six-open-reciprocal}
 \|1/f\|_{\HH_{1-\beta,6}}\lesssim_\beta c^{-2}\|f\|_{\HH_{1-\beta,6}},\qquad 0<\beta<1/2.
\end{equation}
\begin{proof}[Proof of Theorem~\ref{mainSix}]
Let $\lambda=7+\alpha$. For $\alpha\le-7$, reciprocal closure follows from \cite[Theorems~3.5 and 3.9]{chz} with $p=2$ and $n=6$, corresponding to the cases $\alpha<-7$ and $\alpha=-7$, respectively.

For $-7<\alpha<-13/2$ we have $0<\lambda<1/2$, so $6>\max\{5+2\lambda,1+4\lambda\}$, and Theorem~\ref{neg} shows that reciprocal closure fails. For $\alpha=-13/2$ we have $\lambda=1/2$, and the counterexample is given by Theorem~\ref{endpoint}.

For $-13/2<\alpha<-6$, we have $0<\beta=-6-\alpha<1/2$, and reciprocal closure follows from estimate~\eqref{eq:six-open-reciprocal}. Finally, for $\alpha\ge-6$, take $n=6$ in Theorem~\ref{pos}. Here $\alpha=-6$ corresponds to the six-dimensional Drury--Arveson estimate, Lemma~\ref{lem}, quoted from~\cite{chz1}, while the case $\alpha>-6$ follows by radial integration.
\end{proof}
\section{\texorpdfstring{Proof of Theorem~\ref{mainLow} and its corollary}{Proof of the lower-dimensional theorem and its corollary}}\label{sec:low}
\begin{proof}[Proof of Theorem~\ref{mainLow}]
For $\alpha\le-n-1$, apply \cite[Theorems~3.5 and 3.9]{chz} with $p=2$. For $\alpha\ge-n$, the conclusion follows from Theorem~\ref{pos}. In dimensions one and two, the remaining interval lies in $\alpha>-3$, where the first-order estimate in Section~\ref{sec:positive} applies.

It remains to consider $n\in\{3,4,5\}$ and $-n-1<\alpha<-n$, or equivalently $0<\lambda=n+1+\alpha<1$. Set
\[
 d=n-1,\qquad \beta=1-\lambda,\qquad a=n-\lambda=d+\beta=-1-\alpha.
\]
Here $d$ is the complex dimension of the tangential space, and $a$ is the weighted exponent of the squared homogeneous sphere norm, since $(n)_j/(\lambda)_j\asymp_{n,\lambda}j^a$ for $j\ge1$. Thus $0<\beta<1$ and $d<a<d+1$. Put ${m_{\rm rad}}=\lfloor d/2\rfloor$; the relevant quantities are as follows:
\[
\begin{array}{c|c|c|c|c|c}
 n&\alpha&\lambda&a&d&{m_{\rm rad}}\\ \hline
 3&(-4,-3)&4+\alpha&2<a<3&2&1\\
 4&(-5,-4)&5+\alpha&3<a<4&3&1\\
 5&(-6,-5)&6+\alpha&4<a<5&4&2
\end{array}
\]

Since $w$ has weight two, the largest pure normal power retained at weight $d$ is $w^{m_{\rm rad}}$. For the homogeneous component of degree $j$, the squared radial Taylor remainder is bounded by a constant times $(jt)^{2m_{\rm rad}+2}$ for $jt\le1$ and $(jt)^{2m_{\rm rad}}$ for $jt>1$. Substituting $x=jt$ gives
\[
\begin{aligned}
 \int_0^1\min\{(jt)^{2{m_{\rm rad}}+2},(jt)^{2{m_{\rm rad}}}\}\frac{dt}{t^{1+a}}
 &\le j^a\left(\int_0^1x^{2{m_{\rm rad}}+1-a}\,dx+\int_1^\infty x^{2{m_{\rm rad}}-1-a}\,dx\right)\\
 &=j^a\left(\frac1{2{m_{\rm rad}}+2-a}+\frac1{a-2{m_{\rm rad}}}\right).
\end{aligned}
\]

The two integrals on the right converge precisely when
\[
 2m_{\rm rad}<a<2m_{\rm rad}+2.
\]
Since $d<a<d+1$, the only possible integer is $m_{\rm rad}=\lfloor a/2\rfloor=\lfloor d/2\rfloor$. Increasing this integer makes the integral at infinity diverge; decreasing it makes the integral at zero diverge. Equality at either endpoint gives logarithmic divergence. Thus $m_{\rm rad}=1$ in dimensions three and four, where $2<a<4$, and $m_{\rm rad}=2$ in dimension five, where $4<a<5$.

The radial Taylor order differs from the weighted degree of the full local expansion. In dimension four the latter is $d=3$: we retain $w$ and the mixed terms $u_jw$, but not $w^2$, which has weight four.

In the full expansion, the last retained weight is $d$ and the first omitted weight is $d+1$. As in the proof of Lemma~\ref{blow32}, multiplying the squared remainder bound by $h^{-a}$ and summing over $h=4^{-l}$ gives the two sums
\[
 j^{d+1}\sum_{h\le1/j}h^{d+1-a},\qquad
 j^d\sum_{1/j<h\le1}h^{d-a}.
\]
Because $d+1-a=\lambda$ and $d-a=-(1-\lambda)$, the first sum ranges over the depths below $1/j$ and the second over the depths above $1/j$, so they do not exceed
\[
 \frac{j^{d+1}j^{-\lambda}}{1-4^{-\lambda}},\qquad
 \frac{j^d j^{1-\lambda}}{1-4^{-(1-\lambda)}}.
\]
Both numerators equal $j^a$. The denominators depend on $\lambda$: using $1-e^{-x}\sim x$ as $x\downarrow0$, we obtain
\[
 1-4^{-\lambda}\sim\lambda\log4\quad(\lambda\downarrow0),\qquad
 1-4^{-\beta}\sim(1-\lambda)\log4\quad(\lambda\uparrow1).
\]
When $\lambda=0$, the first sum no longer decays from layer to layer. When $\lambda=1$, the second sum has $\lceil\log_4 j\rceil$ terms for each fixed $j$, each equal to $j^d$.

The zero-free argument for the highest weighted homogeneous term shows that the highest weight $k$ of a nonconstant limit is a positive even integer with $k\le d$. Thus $k=2$ in dimensions three and four, while dimension five requires consideration of both $k=2$ and $k=4$. In the proof of Lemma~\ref{thin28}, the relevant real-linear map acts on the $2d$-dimensional horizontal space and is bounded below in at least $d$ real directions, giving a relative-volume factor $\kappa^{-d}$. For the quadratic model, the constant-term condition also restricts the weight-two variable $t$ to an interval of bounded length, contributing a further factor $\kappa^{-2}$. Hence $\gamma_2=d+2=n+1$ and $\gamma_4=d=n-1$. Enlarging the depth from $h$ to $\kappa^2h$ multiplies the squared energy weight by $\kappa^{2a}$, while the amplitude contributes $\kappa^{-2k}$. The thin-set estimate contributes the remaining factor $\kappa^{-\gamma_k}$. Therefore the exponent governing the energy comparison is
\[
 \tau_k=2a-2k-\gamma_k,\quad
 \tau_2=n-5-2\lambda,\qquad \tau_4=n-7-2\lambda.
\]
Substituting $a,k,\gamma_k$ for each dimension, one checks each term directly:
\[
\begin{array}{c|c|c|c}
 n&k&2a-2k-\gamma_k&\tau_k\\ \hline
 3&2&2(3-\lambda)-4-4&-2-2\lambda\\
 4&2&2(4-\lambda)-4-5&-1-2\lambda\\
 5&2&2(5-\lambda)-4-6&-2\lambda\\
 5&4&2(5-\lambda)-8-4&-2-2\lambda
\end{array}
\]
Among the models in dimensions three to five, the five-dimensional quadratic model is closest to the critical case. In fact, in this case $\tau_2=-2\lambda$. Although the exponent tends to zero as $\lambda\to0$, for each fixed $0<\lambda<1$ the decay is still strict:
\[
 \lim_{\kappa\to\infty}\kappa^{-2\lambda}=0.
\]
Thus, for each fixed $0<\lambda<1$, we may choose $\kappa$ sufficiently large that the cross-scale factor is smaller than the prescribed positive threshold. This choice may depend on $\lambda$; no estimate uniform as $\lambda\downarrow0$ is asserted.

By contrast, in dimension six the quadratic exponent is $\tau_2=1-2\lambda$, which vanishes at the interior parameter value $\lambda=1/2$. The cross-scale factor decays strictly when $\lambda>1/2$, is scale-neutral at $\lambda=1/2$, and grows with $\kappa$ when $\lambda<1/2$.

The loss of strict decay means that the preceding energy-absorption argument no longer applies. In dimension six, failure for $0<\lambda\le1/2$ was established earlier by explicit counterexamples. The critical value $\lambda=1/2$ (equivalently, $\alpha=-13/2$) predicted by the local boundary-energy comparison agrees with the endpoint of that counterexample range.

Fix $n$ and $\lambda$. The required amplification for absorption may depend on both parameters. Suppose that $F$ is holomorphic in a neighborhood of the closed unit ball and $|F|\ge1$. At a boundary point $p$, choose a complex linear isometric map $A_p:\mathbb C^d\to p^\perp$, and write
\[
 F(A_pu+(1-w)p)=\sum_{r,l\ge0} C_{r,l}(p;u)w^l,\quad s(p)=|F(p)|.
\]
Here $C_{r,l}$ is homogeneous of degree $r$ in $u$. By homogeneity, the supremum of its modulus over the unit sphere equals that over the closed unit ball. Set
\[
 \rho(p)=\max\left(1,\max_{1\le r+2l\le d}
 (|C_{r,l}(p)|_*/s(p))^{1/(r+2l)}\right),\qquad E=s^2\rho^{2a}.
\]
The norm of each homogeneous block and hence $\rho(p)$ and $E(p)$ are independent of the choice of the horizontal frame. In fact, fixing $p$, any other set of horizontal frames can be written as $\widetilde A_p=A_pV$, where $V\in U(d)$. The corresponding coefficient polynomial is $\widetilde C_{r,l}(p;u)=C_{r,l}(p;Vu)$. Since $V$ maps the closed unit ball onto itself,
\[
 |\widetilde C_{r,l}(p)|_*
 =\sup_{|u|\le1}|C_{r,l}(p;Vu)|
 =\sup_{|v|\le1}|C_{r,l}(p;v)|=|C_{r,l}(p)|_*.
\]
Choose a continuous horizontal frame on each member of a finite open cover. In each such neighborhood, the coefficients of $C_{r,l}(p;u)$ depend continuously on $p$. Hence, as $p$ varies, these polynomials vary uniformly on $|u|\le1$, and their block norms are continuous. The block norms are invariant under a change of horizontal frame, so the local definitions agree on overlaps. Since $s(p)\ge1$, the finite maximum defining $\rho$ is continuous on each chart and therefore globally continuous; consequently, $E$ is Borel measurable.

By compactness of the sphere, finitely many open sets $U_1,\ldots,U_J$ cover the sphere, and we choose a continuous horizontal frame $A_p^{(j)}$ on each $U_j$. For each $p$, select the frame corresponding to the smallest number in the neighborhood containing it, that is, let
\[
 A_p=A_p^{(j)}\quad\text{when }p\in U_j\setminus\bigcup_{l<j}U_l.
\]
The above sets are disjoint Borel sets whose union is the entire sphere. Therefore, each entry of the resulting matrix $A_p$ is a Borel measurable function of $p$.

Recall $N={m_{\rm rad}}+1$. For a holomorphic function $H$, homogeneity on the sphere and orthogonality give
\[
 \|H\|_{\HH_{\lambda,n}}^2\asymp |H(0)|^2+
 \int_0^1\!\int_{\partial\B_n}|\partial_t^N H(e^{-t}p)|^2\,d\sigma(p)\,t^{2N-a-1}dt.
\]
Indeed, the weight of the degree-$j$ layer, $j\ge1$, is $j^a\int_0^j e^{-2x}x^{2N-a-1}dx\asymp j^a$.

Let $g(z)=F(e^{-z}p)$, and note
\[
 P(z)=\sum_{l=0}^{m_{\rm rad}}\frac{(-z)^l}{l!}R^lF(p),\qquad
 b=\max\left\{1,\max_{1\le l\le m_{\rm rad}}\left(\frac{|R^lF(p)|}{s}\right)^{1/l}\right\}.
\]

When $n=3,4$, we have $m_{\rm rad}=1$, $P(z)=F(p)-zRF(p)$, and $N=2$. Since $RF=-C_{0,1}$ and $|C_{0,1}|\le s\rho^2$, it follows that $b\le\rho^2\le C\rho^2$. In the case $n=5$, we have $m_{\rm rad}=2$ and $N=3$; the identity $R^2F=2C_{0,2}-C_{0,1}$, together with $|C_{0,2}|\le s\rho^4$ and $|C_{0,1}|\le s\rho^2$, gives $(|R^2F|/s)^{1/2}\le C\rho^2$, hence $b\le C\rho^2$ in this case as well. On $|z|\le1/(4b)$, $|P-F(p)|\le s(1/4+1/32)<s/2$. If $tb\le1/16$, set $B_t=\sup_{|z-t|\le t/4}|g(z)-P(z)|$. The disk lies in the right half-plane and $|z|<1/(4b)$, so $|g|\ge1$ and $|1/g-1/P|\le2B_t/s$. Using the Cauchy estimate on the circles centered at $t$ with radii $t/4$ and $1/(8b)$, respectively, we obtain
\[
 |(1/g)^{(N)}(t)|\le C_Ns^{-1}(t^{-N}B_t+b^N).
\]
When $tb>1/16$, applying the Cauchy estimate on the circle of radius $t/4$ centered at $t$ to $1/g$ gives $C_Nt^{-N}$. Thus the sum of the two contributions is at most
\[
 C_a\left(s^{-2}\int_0^1 B_t^2t^{-a-1}dt+s^{-2}b^a+b^a\right).
\]
Here $B_t$ is extended to all $0<t\le1$. By the submean inequality, $B_t^2$ is bounded by a constant times the average of the squared remainder over $|z-t|<t/2$. After integrating in $p$, homogeneous orthogonality shows that the integrated squared remainder of the degree-$j$ layer is at most $C_{m_{\rm rad}}\min\{(jt)^{2m_{\rm rad}+2},(jt)^{2m_{\rm rad}}\}$, the two bounds following from the exponential series and from $|e^{-jz}|\le1$, respectively. Since $a>0$, by $s\ge1$ and $b\le C\rho^2$ we have
\[
 (s^{-2}+1)b^a\le 2b^a\le 2C^a\rho^{2a}\le 2C^a s^2\rho^{2a}=2C^a E.
\]
The factor $s^{-2}$ in the remainder can be bounded by $1$. Combining the two integral estimates above, we obtain
\[
 \|1/F\|_{\HH_{\lambda,n}}^2\lesssim_{n,\lambda}
 \|F\|_{\HH_{\lambda,n}}^2+\int E\,d\sigma.
\]

Let $D=\{2\operatorname{Re}w>|u|^2\}$, $Z_{p,h}=\sqrt h A_pu+(1-hw)p$, $P_{p,h}=\sum_{r+2l\le d}h^{(r+2l)/2} C_{r,l}(p;u)w^l$. For $K\Subset D$ write $B_{h,K}(p)=\sup_K|F\circ Z_{p,h}-P_{p,h}|$. We have
\[
 \sum_{h=4^{-l}\le h_K} h^{-a}\int B_{h,K}^2d\sigma\le C_{K,n,\lambda}\|F\|_{\HH_{\lambda,n}}^2.
\]
In fact, we first enlarge $K$ to its union under horizontal unitary rotations, and then take a slightly larger rotation-invariant neighborhood. By $1-|Z_{p,h}|^2=h(2\operatorname{Re}w-|u|^2-h|w|^2)$, the neighborhood is mapped into the unit ball for small $h$. The sub-mean inequality converts the squared supremum into a volume integral over the neighborhood. More specifically, if $G$ is holomorphic in a fixed neighborhood and $K$ is a compact set in this neighborhood, take $0<r<\operatorname{dist}(K,\partial V)$. From the subharmonicity of $|G|^2$, for each $z\in K$, we have
\[
 |G(z)|^2\le \frac{1}{|B(0,r)|}\int_{B(z,r)}|G(\xi)|^2\,dV(\xi)
 \le \frac{1}{|B(0,r)|}\int_{K_r}|G(\xi)|^2\,dV(\xi),
\]
where $K_r=\{\xi:\operatorname{dist}(\xi,K)<r\}$. Therefore
\[
 \sup_{z\in K}|G(z)|^2\le C_{K,r}\int_{K_r}|G(\xi)|^2\,dV(\xi).
\]

Write a unitary matrix with $p$ as the last column
\[
 [A_p,p]=
 \begin{pmatrix}
 |& &|&|\\
 A_pe_1&\cdots&A_pe_{n-1}&p\\
 |& &|&|
 \end{pmatrix}\in U(n).
\]
After fixing $p$, all unitary matrices with $p$ as the last column can be written as
\[
 [A_pV,p],\qquad V\in U(n-1).
\]
Therefore, decomposing the Haar measure of $U(n)$ according to the last column, we have
\[
 \int_{U(n)}\Psi(U)\,dm_{U(n)}(U)
 =\int_{S^{2n-1}}\int_{U(n-1)}
 \Psi([A_pV,p])\,dm_{U(n-1)}(V)\,d\sigma(p).
\]
Here $d\sigma$ is the normalized surface measure and $dm_{U(n-1)}$ is the normalized Haar measure. Therefore, averaging over the whole unitary frame amounts to first fixing the center $p$ and averaging the horizontal frame, and then averaging over $p$ with respect to surface measure.

If $H_j$ and $H_k$ are homogeneous components of degrees $j$ and $k$, respectively, then under the common phase rotation
\[
 H_j(e^{i\theta}p)=e^{ij\theta}H_j(p),\qquad
 H_k(e^{i\theta}p)=e^{ik\theta}H_k(p).
\]
Since surface measure is unchanged under $p\mapsto e^{i\theta}p$,
\[
 \int_{S^{2n-1}}H_j(p)\overline{H_k(p)}\,d\sigma(p)
 =e^{i(j-k)\theta}
 \int_{S^{2n-1}}H_j(p)\overline{H_k(p)}\,d\sigma(p).
\]
If $j\ne k$, then $e^{i(j-k)\theta}\ne1$ for almost every $\theta$, so the corresponding terms are orthogonal after averaging over the common phase.
\[
 \int_{S^{2n-1}}H_j(p)\overline{H_k(p)}\,d\sigma(p)=0.
\]
Therefore, components of different homogeneous degrees are orthogonal after the group average. Note that $a_j=\|F^{[j]}\|_{L^2(d\sigma)}^2$. The mean square of $F^{[j]}(U(u,\zeta))$ over $U\in U(n)$ equals $a_j(|u|^2+|\zeta|^2)^j$, and comparing coefficients shows that the mean square of the coefficient of $u^\nu\zeta^{j-|\nu|}$ is $a_j j!/(\nu!(j-|\nu|)!)$. After the substitution $\zeta=1-hw$ and the horizontal dilation, the root mean square of a single term is at most
\[
 \sqrt{a_j}\,(jh)^{(|\nu|+2l)/2} C_K^{|\nu|+l}/(\sqrt{\nu!}\,l!).
\]
When $jh\le1$, summing the truncated terms is justified by convergence of the relevant factorial series. When $jh>1$, we sum only the retained terms; the mean square of the complete homogeneous layer is at most $a_j$. Thus the two ranges contribute at most $C_Ka_j(jh)^{d+1}$ and $C_Ka_j(jh)^d$, respectively. The conclusion follows by summing the resulting geometric series.

Recall that $B(p,r)=\{q:|1-\langle q,p\rangle|<r^2\}$, with the inner product linear in the first variable. Fix $M\ge1$ and set $Q_h(p)=B(p,M\sqrt h)$. Then
\[
 q=\sqrt h A_pv+(x-iht)p,\qquad x=\sqrt{1-h|v|^2-h^2t^2}.
\]
In this case $|v|\le\sqrt2 M, |t|\le M^2$, where $v\in\mathbb C^d$, $t\in\mathbb R$. At $hM^2\le1/2$, $x=\operatorname{Re}\langle q,p\rangle\ge1-hM^2\ge1/2$. Write the real sphere as $x=\sqrt{1-|Y|^2}$, where $Y=(\sqrt h\,v,-ht)\in\mathbb R^{2d+1}$. Its area factor is $\sqrt{1+|\nabla_Y x|^2}=x^{-1}$, each of the $2d$ real horizontal coordinates contributes $\sqrt h$, and the last real coordinate contributes $h$. Since $d+1=n$, the normalized surface measure is
\[
 d\sigma(q)=c_n x^{-1}(\sqrt h)^{2d}h\,dv\,dt
 =c_n h^n x^{-1}\,dv\,dt,\qquad 1\le x^{-1}\le2.
\]
Here $c_n$ depends only on the dimension, and $dv$ is real Lebesgue measure on $\mathbb C^d$. By $(1-x)/h=(|v|^2+ht^2)/(1+x)$, when $hM^2$ is small enough the parameter domain contains the box $|v|<M/4,|t|<(M/4)^2$, so $\sigma(Q_h(p))\asymp (M\sqrt h)^{2n}$, with a constant depending only on the dimension.

Define $A_q$ as the isometric factor in the polar decomposition of the projection of $A_p$ onto $q^\perp$: set $V=(I-qq^*)A_p$ and $A_q=V(V^*V)^{-1/2}$. From $V^*V=I-hvv^*$ we obtain $A_p^*A_q=I+O_M(h)$, $p^*A_q=-\sqrt h\,v^*+O_M(h^{3/2})$. Therefore
\[
 S=Z_{p,h}^{-1}Z_{q,h}=T_{v,t}+O_M(h),\quad
 T_{v,t}(u,w)=(u+v,w+\langle u,v\rangle+|v|^2/2+it).
\]
Write each component of $S$ and $T_{v,t}$ as an affine function of $u_1,\ldots,u_d,w$, and compare the constant term and the coefficient of each variable term by term. More specifically, if
\[
 S(u,w)=(S_1(u,w),\ldots,S_d(u,w),S_{d+1}(u,w)).
\]
Then $S_j$ can be written as
\[
 S_j(u,w)=c_j+\sum_{r=1}^d a_{jr}u_r+b_jw,
 \qquad 1\le j\le d+1.
\]
The map $T_{v,t}$ has the same form. Let $\operatorname{Coeff}(S)$ and $\operatorname{Coeff}(T_{v,t})$ be the finite-dimensional vectors formed by all coefficients of these two affine transformations. Then the estimate follows term by term from the coordinate expressions obtained above. Specifically,
\[
 S(u,w)=\bigl(v+Du-hwv,\ a+(1-ha)w-\ell(u)\bigr),
 \qquad
 T_{v,t}(u,w)=\bigl(v+u,\ |v|^2/2+it+w+\langle u,v\rangle\bigr).
\]
For the first $d$ components, the difference between the two is
\[
 (D-I)u-hwv.
\]
The constant term difference is zero, each coefficient of $u_r$ is given by the elements of the matrix $D-I$, and the coefficient of $w$ is $-hv$. From $D-I=O_M(h)$ and $|v|\le C M$, these coefficient differences are $O_M(h)$.

Using the identities $t=\operatorname{Im}a$ and $2\operatorname{Re}a=|v|^2+h|a|^2$ for the last component, we see that the difference of the constant terms and the difference of the $w$-coefficients are respectively
\[
 a-\left(\frac{|v|^2}{2}+it\right)=\frac h2|a|^2,
 \qquad -ha.
\]
Since $|a|\le M^2$, the moduli of the two terms above are at most $hM^4/2$ and $hM^2$ respectively. Finally, the difference between the linear parts of $u$ is $-\ell(u)-\langle u,v\rangle$. Using the identity derived previously
\[
 -\ell(u)=\frac{\langle Du,v\rangle}{1-h\overline a}.
\]
This can be rewritten as
\[
 -\ell(u)-\langle u,v\rangle
 =\frac{\langle(D-I)u,v\rangle}{1-h\overline a}
 +\left(\frac{1}{1-h\overline a}-1\right)\langle u,v\rangle.
\]
When $h|a|\le1/2$, $|1-h\overline a|^{-1}\le2$ and $|(1-h\overline a)^{-1}-1|\le2h|a|$. Therefore, the Euclidean norm of the coefficient vector of this linear form does not exceed
\[
 2\|D-I\|\,|v|+2h|a|\,|v|\le C_Mh.
\]
Thus, in every component of $S$ and $T_{v,t}$, the constant terms and the coefficients of each variable differ by at most $C_Mh$. There are only finitely many such coefficients. Once assembled into coefficient vectors, their Euclidean difference is bounded by a dimension-dependent constant times the largest coefficient difference; hence
\[
 \bigl|\operatorname{Coeff}(S)-\operatorname{Coeff}(T_{v,t})\bigr|
 \le C_Mh.
\]
That is, the error $O_M(h)$ simultaneously controls the constant term, the linear coefficient of $u$, and the linear coefficient of $w$. Since $|v|$ and $|t|$ are bounded by $M$ in the present neighborhood and the coefficient vector has fixed dimension, the same error also controls the affine map on bounded $(u,w)$ sets:
\[
 |S(u,w)-T_{v,t}(u,w)|\le C_{M,K}h,
 \qquad (u,w)\in K.
\]
$T_{v,t}$ preserves $2\operatorname{Re}w-|u|^2$, so the fixed inner compact set and all the images above lie in some $K_M\Subset D$, and the same holds for $S$ provided $h$ is small enough. The upper bound on the inner compact set is equivalent to a bound on the polynomial coefficient norm of ordinary degree at most $d$,
\[
 e_h(p,q):=\|P_{q,h}-P_{p,h}\circ S\|_{\rm coef}
 \le C_{M,n}(B_{h,K_M}(p)+B_{h,K_M}(q)).
\]
Here we take the rotationally saturated $K_M$ and allow the frame at $q$ to depend on $p$. Averaging the square over $q\in Q_h(p)$, then integrating in $p$ and summing over $h$ with weight $h^{-a}$, gives the upper bound $C_{M,n,\lambda}\|F\|^2_{\HH_{\lambda,n}}$.

If the auxiliary energy bound fails, one can choose a sequence of functions $F_i$ with
\[
 I_i:=\int_{S^{2n-1}}E_i(p)\,d\sigma(p)>0,
 \qquad \frac{\|F_i\|_{\mathcal H_{\lambda,n}}^2}{I_i}\longrightarrow0.
\]
Define the probability measure
\[
 d\mu_i(p):=\frac{E_i(p)}{I_i}\,d\sigma(p),
 \qquad E_i(p)=s_i(p)^2\rho_i(p)^{2a}.
\]
For fixed $H\ge1$, we use $\rho_i^{2a}\le H^{2a}$ on $\{\rho_i\le H\}$ together with the homogeneous norm formula to estimate the spherical square integral, and obtain
\begin{align*}
 \mu_i\{p:\rho_i(p)\le H\}
 &=\frac1{I_i}\int_{\{\rho_i\le H\}}s_i(p)^2\rho_i(p)^{2a}\,d\sigma(p)\\
 &\le \frac{H^{2a}}{I_i}\int s_i(p)^2\,d\sigma(p)
 \le C\,H^{2a}\frac{\|F_i\|_{\mathcal H_{\lambda,n}}^2}{I_i}\longrightarrow0.
\end{align*}
Therefore, for each fixed $H$, $\mu_i\{\rho_i>H\}\to1$, equivalently, $\rho_i\to\infty$ in probability with respect to $\mu_i$.

Next, decompose the centers into dyadic scale layers. For $L=2^j$, set
\[
 D_{i,L}:=\{p:L\le\rho_i(p)<2L\},\qquad h_L:=L^{-2}.
\]
On $D_{i,L}$ there is $h_L^{-1/2}\le\rho_i<2h_L^{-1/2}$ so that
\[
 E_i(p)=s_i(p)^2\rho_i(p)^{2a}\le 2^{2a}h_L^{-a}s_i(p)^2.
\]
Fix a compact set $K\Subset D$ and $\epsilon>0$. Discard first the centers whose associated depth exceeds the admissible threshold, equivalently, retain only layers with $h_L\le h_K$. For the remaining layers, note
\[
 \mathcal B^{K,\epsilon}_{i,L}
=\{p\in D_{i,L}:B_{h_L,K}(p)>\epsilon s_i(p)\}.
\]
On this bad set $s_i(p)^2<\epsilon^{-2}B_{h_L,K}(p)^2$, so
\[
\begin{aligned}
 \mu_i(\mathcal B^{K,\epsilon}_{i,L})
 &\le \frac{2^{2a}}{I_i\epsilon^2}
 h_L^{-a}\int_{D_{i,L}}B_{h_L,K}(p)^2\,d\sigma(p).
\end{aligned}
\]
Summing over all dyadic levels satisfying $h_L\le h_K$ and using the radial remainder estimate above gives
\[
 \mu_i\left(\bigcup_{L:h_L\le h_K}\mathcal B^{K,\epsilon}_{i,L}\right)
 \le C_{K,n,\lambda}\epsilon^{-2}
 \frac{\|F_i\|_{\mathcal H_{\lambda,n}}^2}{I_i}\longrightarrow0.
\]
Therefore, after excluding sets whose probability approaches zero, $B_{h_L,K}(p)\le\epsilon s_i(p)$ holds on every applicable scale.

For $p\in D_{i,L}$, let
\[
 b_{i,L}^{\epsilon}(p):=
 \frac{\sigma\{q\in Q_{h_L}(p):e_{h_L}(p,q)>\epsilon s_i(p)\}}
      {\sigma(Q_{h_L}(p))}.
\]
For fixed $p$, on the set being counted $1\le e_{h_L}(p,q)^2/(\epsilon^2s_i(p)^2)$, so
\[
 b_{i,L}^{\epsilon}(p)
 \le \frac1{\epsilon^2s_i(p)^2\sigma(Q_{h_L}(p))}
 \int_{Q_{h_L}(p)}e_{h_L}(p,q)^2\,d\sigma(q).
\]
If $b_{i,L}^{\epsilon}(p)>\delta$, then
\[
\begin{aligned}
 \mu_i\{p\in D_{i,L}:b_{i,L}^{\epsilon}(p)>\delta\}
 &\le \frac1{\delta I_i}\int_{D_{i,L}}E_i(p)b_{i,L}^{\epsilon}(p)\,d\sigma(p)\\
 &\le \frac{C}{\delta\epsilon^2I_i}h_L^{-a}
 \int_{D_{i,L}}\frac1{\sigma(Q_{h_L}(p))}
 \int_{Q_{h_L}(p)}e_{h_L}(p,q)^2\,d\sigma(q)\,d\sigma(p).
\end{aligned}
\]
$E_i(p)/s_i(p)^2=\rho_i(p)^{2a}\le2^{2a}h_L^{-a}$ on this layer. Summing over the dyadic layers and applying the adjacent-center square-mean estimate gives
\[
 \begin{aligned}
 &\mu_i\{p:b_{i,L(p)}^{\epsilon}(p)>\delta\text{ or the depth at this level is not applicable}\}\\
 &\qquad\le C_{M,n,\lambda}\frac{\|F_i\|_{\mathcal H_{\lambda,n}}^2}
 {\delta\epsilon^2 I_i}+o_i(1)\longrightarrow0.
 \end{aligned}
\]
Here $L(p)$ is the unique dyadic number with $L(p)\le\rho_i(p)<2L(p)$. The term $o_i(1)$ accounts for the discarded scales above the fixed depth threshold; its contribution tends to zero because $\rho_i\to\infty$ in $\mu_i$-probability. Thus, outside a set of $\mu_i$-measure tending to zero, the proportion of bad neighbors in $Q_{h_{L(p)}}(p)$ is at most $\delta$.

Finally, make a diagonal selection of these conclusions. Take increasing compact exhaustion $K_1\Subset K_2\Subset\cdots\Subset D$, and simultaneously require for the level $l$:
\[
 \rho_i(p)>l,\qquad h_{L(p)}\le \min_{1\le j\le l}h_{K_j},
\]
and for each $1\le j\le l$,
\[
 B_{h_{L(p)},K_j}(p)\le l^{-1}s_i(p),
 \qquad b_{i,L(p)}^{1/l}(p)\le l^{-1}.
\]
Note that the center set that satisfies these conditions is $G_{i,l}$. When $l$ is fixed, the probability estimates above and the finite union bound give $\mu_i(G_{i,l}^{\,c})\to0$. Thus the indices $i_l$ can be chosen recursively and strictly increasingly, so that for $i\ge i_l$
\[
 \mu_i(G_{i,l}^{\,c})<\frac1l.
\]
For $i_l\le i<i_{l+1}$, let $l(i)=l$ and take $G_i:=G_{i,l(i)}$. Then $l(i)\to\infty$, and
\[
 \mu_i(G_i)\ge1-\frac1{l(i)}\longrightarrow1.
\]
This is the desired good set: the scale refines, the expansion error tends to zero, and the proportion of bad neighbors relative to adjacent centers tends to zero as well.

On the good set, the polynomial $P_{p,h}/F_i(p)$ has constant term $1$, the block norm at every weight $j$ is uniformly bounded, and the maximum norm among nonconstant blocks is at least $1$. Since there are only finitely many blocks and norms on a finite-dimensional space are continuous, along any subsequence converging coefficientwise the limit polynomial $P$ still has some nonconstant block of norm at least $1$. Hence $P$ is nonconstant.

Since the internal expansion error tends to zero on the selected good sets, the normalized functions converge locally uniformly to $P$ on the model domain
\[
 D=\{(u,w):2\operatorname{Re}w>|u|^2\}.
\]
Each normalized function is zero-free on $D$: its values come from a rescaled function $F_i$ with $|F_i|\ge1$, evaluated at points that lie in the unit ball for all sufficiently large $i$. We claim that $P$ is also zero-free on $D$. Suppose, to the contrary, that $P(z_0)=0$ at some $z_0\in D$. Since $P$ is not identically zero, its Taylor expansion at $z_0$ has a first nonzero homogeneous term. Choose a direction $\xi$ on which this term does not vanish identically. Because $D$ is open, there is an $r>0$ such that $z_0+\zeta\xi\in D$ for $|\zeta|<r$. Restrict the normalized functions and their limit to this disk. The restrictions of the approximating functions are zero-free and converge locally uniformly to the nonzero one-variable function $\zeta\mapsto P(z_0+\zeta\xi)$, which vanishes at $\zeta=0$. This contradicts the one-variable Hurwitz theorem. Hence $P$ has no zeros in $D$.

Let $k$ be the highest weighted degree of $P$, with weights $1$ for $u$ and $2$ for $w$. Decompose
\[
 P=P_0+P_1+\cdots+P_k,
 \qquad P_j(bu,b^2w)=b^jP_j(u,w),
\]
where $P_k\not\equiv0$. For $b>0$, define
\[
 Q_b(u,w):=b^{-k}P(bu,b^2w)
 =P_k(u,w)+\sum_{j<k}b^{j-k}P_j(u,w).
\]
The dilation $(u,w)\mapsto(bu,b^2w)$ preserves $D$, so each $Q_b$ is zero-free there. Since the sum is finite, $Q_b\to P_k$ locally uniformly on $D$ as $b\to\infty$. The same one-variable Hurwitz argument shows that $P_k$ is zero-free on $D$.

In particular, $(0,1)\in D$, so $P_k(0,1)\ne0$. Since $P_k$ is weighted-homogeneous of degree exactly $k$, setting $u=0$ leaves only the pure normal monomials $w^l$, whose weighted degree is $2l$. Hence $P_k(0,1)\ne0$ forces $k=2l$ to be even, and the coefficient of $w^{k/2}$ in $P_k$ is nonzero. Since $P$ is nonconstant, $k\ge1$, therefore $k$ is a positive even integer, and its highest-weight pure normal coefficient is nonzero.

We now convert the conclusion for a single limit polynomial into uniform coefficient estimates on a family of centers. Note that $G_i$ is the good center set obtained by the previous diagonal selection, so $\mu_i(G_i)\to1$. On $G_i$, the coefficients of the normalized expansion polynomial are uniformly bounded, the constant term is $1$, and the maximum norm over nonconstant blocks is at least $1$. Therefore, for any sequence of centers chosen from these good sets, the corresponding polynomials admit a coefficientwise convergent subsequence, and every limit is nonconstant and zero-free. Its highest weighted degree $k$ is a positive even number, and the coefficient of the highest weighted pure normal term $w^{k/2}$ is non-zero.

We first consider dimensions three and four. Here $d=n-1$ is $2$ or $3$. The highest weighted degree $k$ is a positive even integer with $k\le d$, so necessarily $k=2$. In dimension three there are no blocks of weight greater than two among the retained terms. In dimension four, the weight-three blocks are $C_{3,0}(u)$ and $C_{1,1}(u)w$. Their norms must tend uniformly to zero on the good centers. Otherwise, one could choose centers along a subsequence for which one of these norms stays above some $\varepsilon_0>0$. Finite-dimensional compactness would then give a limit polynomial with a nonzero weight-three block, contrary to the fact that its highest weight is two. The pure $w$ coefficient is also uniformly bounded away from zero: if not, a sequence of centers with this coefficient tending to zero would yield a limit whose highest weight is two but whose pure normal coefficient vanishes, again contradicting the limit-polynomial classification. Thus in dimensions three and four we may use the quadratic model uniformly, with a fixed lower bound $\eta>0$ for the modulus of the pure $w$ coefficient.

We now turn to the fifth dimension. Here $d=4$, and the highest allowed weight is $2$ or $4$. Let $c_i(p)$ be the coefficient of the pure normal term $w^2$ in the normalized expansion, and we still use $\mu_i$ to denote the energy probability measure on the entire sphere (without renormalization on the good set). For the distribution function
\[
 \Phi_i(t):=\mu_i\{p\in G_i:|c_i(p)|\ge t\},\qquad t>0.
\]
We distinguish two cases.

If there is $\eta_0>0$ such that $\limsup_{i\to\infty}\Phi_i(\eta_0)>0$, then take the subsequence and the constant $\delta_0>0$ so that along the subsequence
\[
 \mu_i\{p\in G_i:|c_i(p)|\ge\eta_0\}\ge 2\delta_0.
\]
We take these centers as the new candidate sets and extract a coefficientwise convergent subsequence from any sequence of centers. The limiting $w^2$-coefficient has modulus at least $\eta_0$, so the highest weight must be $4$. Thus $k=4$ throughout this candidate set, and we may take $\eta=\eta_0$ as the lower bound for the highest pure normal coefficient.

If this situation does not occur, then there is $\Phi_i(t)\to0$ for every fixed $t>0$, that is to say, $|c_i|\to0$ holds on $G_i$ with probability. Take a subsequence $i_j$ such that
\[
 \mu_{i_j}\{p\in G_{i_j}:|c_{i_j}(p)|>1/j\}<1/j
\]
This is chosen recursively after applying the convergence above for each fixed threshold $1/j$. After deleting these exception centers, the resulting candidate set $G'_{i_j}$ satisfies
\[
 \mu_{i_j}(G'_{i_j})\ge 1-1/j-o(1),
 \qquad \sup_{p\in G'_{i_j}}|c_{i_j}(p)|\le1/j\longrightarrow0.
\]
Take any sequence of centers $p_j\in G'_{i_j}$ and pass to a subsequence along which their normalized polynomials converge coefficientwise. The limiting coefficient of $w^2$ is zero. By the zero-free limit classification, a nonconstant limit of highest weighted degree four must have a nonzero pure $w^2$ coefficient. Hence every such limit has highest weighted degree two. It follows that the blocks of weights three and four tend uniformly to zero on $G'_{i_j}$. Indeed, otherwise there would be an $\varepsilon_0>0$, a subsequence of indices, and centers $p_j\in G'_{i_j}$ for which a block of weight three or four has norm at least $\varepsilon_0$. Coefficientwise compactness would give a limit with a nonzero block of weight at least three, contradicting the conclusion that its highest weight is two. The coefficient of $w$ is also uniformly bounded away from zero on these sets. If not, we could choose centers along which it tends to zero and pass to a coefficientwise convergent subsequence. The limit would then have neither highest weight two (its pure $w$ coefficient would vanish) nor highest weight four (its pure $w^2$ coefficient already vanishes), contrary to the classification. Thus, in this case, we may take $k=2$ with a uniform lower bound $\eta>0$ for the modulus of the pure $w$ coefficient.

In either case, after passing to the selected subsequence and discarding finitely many indices, we obtain a fixed $k\in\{2,4\}$, constants $\eta,\delta_0>0$, and measurable candidate sets of centers of $\mu_i$-measure at least $2\delta_0$. On these sets, the pure normal coefficient of weight $k$ has modulus at least $\eta$, and all blocks of weight greater than $k$ tend uniformly to zero. These choices are made before the amplification factor $\kappa$ is fixed. We then fix $\kappa$ and take the sequence index sufficiently large depending on $\kappa$.

Fix a sufficiently large $\kappa$ and set $M=4\kappa$ and $r=\kappa/L$. Let $P^\flat$ denote the part of the normalized expansion of weighted degree at most $k$. For this fixed $\kappa$, take $i$ sufficiently large, and denote the candidate center set by $C_i$. After removing centers that fail the neighboring-center comparison, call the remaining set $C_i^*$. Then $\mu_i(C_i^*)\ge2\delta_0-o(1)\ge\delta_0$. For each $p\in C_i^*$, all but a proportion at most $\kappa^{-9}$ of the neighboring points in $B(p,4r)$ satisfy
\[
 \|P_{q,h}/F_i(p)-P^\flat\circ T_{v,t}\|_{\rm coef}\le\kappa^{-6}.
\]
Choose the neighboring-center threshold so that the error after changing frames is at most $\kappa^{-6}/3$. The coordinate-change error is $O_\kappa(h)$, and the truncation error is bounded by $C_\kappa$ times the largest norm of a discarded block. Once $\kappa$ is fixed, take $i$ large enough that each of these latter two errors is at most $\kappa^{-6}/3$. The corresponding cutoff indices may depend on $\kappa$.

Group the centers by the dyadic scales $L$ and $S\le s(p)<2S$. The coefficients of the normalized expansions in each group are uniformly bounded. Write the quadratic model as $cw+C(u)$ and the quartic model as $cw^2+wB(u)+D(u)$. In the quadratic case, compare the coefficients linear in $u$ after translation; in the quartic case, compare the coefficients of the terms $wu_j$. In either case, these coefficients have the vector form
\[
\mathbf b+Av+\mu\overline v,
\]
where $\mathbf b$ is the constant vector determined by the polynomial coefficients, $A$ is complex-linear, and $\mu=c$ or $2c$, so $|\mu|\ge\eta$. For $Tv=Av+\mu\overline v$, the parallelogram identity gives
\[
 |Tv|^2+|T(iv)|^2=2|Av|^2+2|\mu|^2|v|^2.
\]
If a real subspace of dimension greater than $d$ lay in the span of singular directions with singular values below $\eta$, it would intersect its image under multiplication by $i$ nontrivially, contradicting the identity above. Thus at least $d$ singular values of the real-linear map $T$ are at least $\eta$. This gives no lower bound in all $2d$ real directions. After an orthogonal change of real coordinates, Fubini's theorem bounds the admissible set by length $O_\eta(1)$ in each of these $d$ directions and by $O(\kappa)$ in the remaining directions. In the quadratic case, the constant-term bound involving $c(|v|^2/2+it)+C(v)$ further restricts $t$ to an interval of length $O_\eta(1)$. In the quartic case, we use only $|t|\lesssim\kappa^2$. Let $\Omega$ denote the parameter set of nonexceptional neighboring points in the same group and fourfold dilate. Then
\[
 |\Omega|\le C_{n,\eta}
 \begin{cases}
 \kappa^d,&k=2,\\
 \kappa^{d+2},&k=4,
 \end{cases}
 \qquad |\Omega|\le C_{n,\eta}\kappa^{2n-\gamma_k},\quad
 \gamma_2=d+2,\quad\gamma_4=d.
\]
The quartic case $k=4$ occurs only when $n=5$. After fixing $\kappa$, take $i$ sufficiently large that $h(4\kappa)^2\le1/2$. Let $\Phi_{p,h}$ denote the parameter map from $(v,t)$ to $q$ defined above. The area-element formula and $r=\sqrt h\,\kappa$ give
\[
 \sigma(B(p,r))\asymp_n h^n\kappa^{2n}=r^{2n},\qquad
 \frac{\sigma(\Phi_{p,h}(\Omega))}{\sigma(B(p,r))}
 \le C_{n,\eta}\frac{h^n\kappa^{2n-\gamma_k}}{h^n\kappa^{2n}}
 =C_{n,\eta}\kappa^{-\gamma_k}.
\]
The exceptional points occupy at most $C_n4^{2n}\kappa^{-9}$ of $B(p,r)$. Since $\gamma_k<9$, this contribution is bounded by the same $C\kappa^{-\gamma_k}$ estimate after increasing the constant. The resulting comparison constant is independent of $i$ and $\kappa$.

We begin by constructing, in the flat boundary model, a target set of positive relative measure. Fix a candidate center $p$ and group the centers dyadically according to their local inverse scale and boundary amplitude:
\[
 L\le \rho(p)<2L,\qquad S\le s(p)<2S,
 \qquad h=L^{-2},\quad r=\kappa L^{-1}.
\]
The candidate set already has the highest weighted degree in the normalized expansion $k\in\{2,4\}$, and the pure normal coefficient norm is at least $\eta>0$. Anisotropic dilation for flat translation parameter
\[
 v=\kappa y,\qquad t=\kappa^2\tau,
 \qquad |y|<\frac14,\quad |\tau|<\frac1{16},
\]
and define
\[
 G(y,\tau):=\kappa^{-k}P^\flat\!\left(\kappa y,
 \frac{|\kappa y|^2}{2}+i\kappa^2\tau\right).
\]
If $P^\flat=\sum_{j\le k}P_j$ is a polynomial decomposed by weight, then each $P_j$ satisfies $P_j(\kappa y,\kappa^2w)=\kappa^jP_j(y,w)$, so
\[
 G(y,\tau)=\sum_{j\le k}\kappa^{j-k}
 P_j\!\left(y,\frac{|y|^2}{2}+i\tau\right).
\]
Since $j\le k$ and $\kappa\ge1$, each factor $\kappa^{j-k}$ is at most one. The coefficients of $P^\flat$ are uniformly bounded, so $\|G\|_\infty\le C$ on the fixed parameter box, with $C$ independent of $i,\kappa,p$. The coefficient of $w^{k/2}$ in $P^\flat$ has modulus at least $\eta$. Under the substitution $w=\kappa^2(|y|^2/2+i\tau)$ and the prefactor $\kappa^{-k}$, the coefficient of $\tau^{k/2}$ is multiplied by $\kappa^{-k}(i\kappa^2)^{k/2}=i^{k/2}$, hence its modulus remains at least $\eta$. On this fixed finite-dimensional polynomial space, the coefficient norm is equivalent to the $L^2$ norm. By compactness of the set of polynomials whose coefficient of $\tau^{k/2}$ has modulus at least $\eta$ and whose remaining coefficients are uniformly bounded, the infimum of this $L^2$ norm is positive. Hence the normalized box average satisfies
\[
 \frac{1}{|Q|}\int_Q|G(y,\tau)|^2\,dy\,d\tau
 \ge c_\eta>0.
\]
Here $Q=\{(y,\tau):|y|<1/4,\ |\tau|<1/16\}$, and $c_\eta$ depends only on the fixed dimension, degree, and $\eta$.
\[
 \mathcal A:=\{(y,\tau):|y|<1/4,\ |\tau|<1/16,
 |G(y,\tau)|^2\ge c_\eta/2\}.
\]
If $\vartheta$ is the relative measure of $\mathcal A$ in the parameter box, then $|G|\le C$ is
\[
 c_\eta\le \frac{1}{|Q|}\int_Q|G|^2
 \le \frac{c_\eta}{2}+C^2\vartheta,
 \qquad\text{hence}\qquad
 \vartheta\ge\frac{c_\eta}{2C^2}>0.
\]
Therefore, the high-value parameter set accounts for a fixed proportion, i.e. this proportion does not change with the sequence index $i$ or the amplification factor $\kappa$.

When mapping parameters back to the sphere, with $v=\kappa y$ and $t=\kappa^2\tau$, the density of spherical coordinates is $c_nh^n x^{-1}\,dv\,dt$. After fixing $\kappa$ and taking $h\kappa^2$ sufficiently small, we have $1/2\le x\le1$ for all $(y,\tau)$ in the parameter box above, and hence $1\le x^{-1}\le2$. Thus the factor $x^{-1}$ in the density is bounded above and below by absolute positive constants. The Jacobian of parameter dilation is
\[
 dv\,dt=\kappa^{2d}\kappa^2\,dy\,d\tau
 =\kappa^{2n}\,dy\,d\tau,
 \qquad d=n-1.
\]
Thus the parameter box maps into a subset of $B(p,r)$ whose surface measure is comparable to that of the ball, in particular, $\sigma(B(p,r))\asymp r^{2n}$. The exception points excluded by the previous neighbor point comparison account for at most $\kappa^{-9}$ in $B(p,4r)$. Since $\sigma(B(p,4r))/\sigma(B(p,r))\le C_n4^{2n}$, their proportion relative to $B(p,r)$ is at most $C_n4^{2n}\kappa^{-9}$. First fix the positive lower bound for the target proportion, and then choose $\kappa$ large enough that the exceptional proportion is less than half of this lower bound. After deleting the exceptional points, we are left with a target set $T_p\subset B(p,r)$ satisfying
\[
 \sigma(T_p)\ge c_\eta\,\sigma(B(p,r)).
\]

We next compare the function value and the local inverse scale at each target point $q\in T_p$. The constant term of the flat model gives
\[
 \left|\frac{P^\flat(v,|v|^2/2+it)}{1}\right|
 =\kappa^k|G(y,\tau)|.
\]
On the selected subset, $|G|\ge(c_\eta/2)^{1/2}$, while $G$ is uniformly bounded above. The adjacent-center polynomial comparison error is smaller than this fixed lower bound by the choice of good neighboring points. Since $S\le s(p)<2S$, it follows that
\[
 c_\eta S\kappa^k\le s(q)\le C_\eta S\kappa^k,
 \qquad\text{i.e.}\qquad s(q)\asymp_\eta S\kappa^k.
\]

We now compare the weighted coefficients. In $T_{v,t}$, the translation parameters $v,t$ have weights $1,2$, matching the weights of the variables $u,w$. Thus the translation formula preserves total weighted degree. A term of weight $k$ can therefore contribute to a coefficient of weight $j\le k$ with size at most $O(\kappa^{k-j})$: the original term scales like $\kappa^k$, while extracting a coefficient of weight $j$ leaves the factor $\kappa^{k-j}$. Dividing by $s(q)\asymp S\kappa^k$ gives the normalized coefficient bound. For $k<j\le d$, the comparison error is at most $\kappa^{-6}$, which is no larger than $\kappa^{k-j}$ because $j\le d\le4$ and $\kappa\ge1$. Finally, translation leaves the pure normal top coefficient of $w^{k/2}$ unchanged; after allowing for the comparison error, its modulus remains at least $\eta/2$.

By the definition of the local inverse scale, the coefficient block $C_{r,l}(q)$ of weighted degree $j$ gives a lower bound for $s(q)\rho(q)^j$. The preceding coefficient estimate gives the corresponding upper bound. Dividing by $s(q)$ and taking the $j$th root yields
\[
 c_\eta\frac{L}{\kappa}\le \rho(q)\le C_\eta\frac{L}{\kappa},
 \qquad q\in T_p.
\]
Since $h^{-1/2}=L$, the lower bound also follows directly from the coefficient of the pure term $w^{k/2}$: this term has weighted degree $k$ and coefficient modulus at least $\eta/2$. We assume $L\ge\kappa$, so the resulting inverse scale lies in the range where the local estimate applies. Consequently, the auxiliary energy at each target point satisfies
\[
 E_i(q)=s(q)^2\rho(q)^{2a}
 \asymp_\eta S^2\kappa^{2k}\left(\frac L\kappa\right)^{2a}
 =S^2L^{2a}\kappa^{2k-2a}.
\]
Combining this pointwise estimate with the measure lower bound for $T_p$ gives the following lower bound for the energy of a single target set:
\[
 \int_{T_p}E_i(q)\,d\sigma(q)
 \ge c_\eta S^2L^{2a}\kappa^{2k-2a}\sigma(B(p,r)).
 \tag{*}
\]

We now aggregate the comparisons made at single centers to the whole sphere. Fix a group of dyadic parameters $(L,S)$, and write the candidate center set of this group as
\[
 \mathcal C_{i,L,S}:=
 \{p\in C_i^*:L\le\rho_i(p)<2L,\ S\le s_i(p)<2S\}.
\]
Choose a maximal pairwise disjoint subfamily of the balls $B(p,r)$ with centers in this group. Their fourfold dilates cover all candidate centers in $\mathcal C_{i,L,S}$. Indeed, if a candidate center lay outside every selected fourfold dilate, its radius-$r$ ball could be added while remaining disjoint from the selected balls, contradicting maximality.

For each selected ball $B(p,r)$, the thin-set estimate in Lemma~\ref{thin28} shows that the points in the fourfold dilate $B(p,4r)$ satisfying the low-value conditions occupy at most a relative proportion $C\kappa^{-\gamma_k}$. Using $s\asymp S$ and $\rho\asymp L$ on this group, the energy carried by the candidate centers in the fourfold dilate belonging to the same scale group satisfies
\[
 \int_{\mathcal C_{i,L,S}\cap B(p,4r)}E_i(q)\,d\sigma(q)
 \le C_\eta S^2L^{2a}\kappa^{-\gamma_k}\sigma(B(p,r)).
 \tag{**}
\]
The integral in $(**)$ is over candidate centers from the same scale group as the center $p$ used to construct $T_p$. We refer to these points as source centers, to distinguish them from the points in the target set $T_p$.

By contrast, $(*)$ gives a lower bound for the energy of the target set $T_p$. Comparing $(**)$ with $(*)$ shows that the source energy in the fourfold dilate is at most $C_{n,\lambda,\eta}\kappa^{2a-2k-\gamma_k}$ times the energy of the corresponding target set. The selected balls in each group are pairwise disjoint, and each $T_p$ lies in its corresponding ball. Hence the target sets within a group are pairwise disjoint.

We must also control the multiplicity across different dyadic groups. If a fixed target point $q$ belongs to a target set generated by a source group $(L,S)$, the scale relations above imply
\[
 L\asymp_\eta\kappa\rho_i(q),
 \qquad S\asymp_\eta\frac{s_i(q)}{\kappa^k}.
\]
Thus $L$ and $S$ lie in fixed-multiple intervals determined by the scales at $q$, with endpoint ratios depending only on $\eta$. Each such interval contains a uniformly bounded number of dyadic values, independent of $i$ and $\kappa$. Since there are only finitely many model types $k$, the total multiplicity of target sets at any point is bounded independently of $i$ and $\kappa$. Summing over all groups therefore costs only this fixed multiplicity factor.

We can now apply the spherical energy-transfer lemma~\ref{transferSphereN} with $C=C_i^*$, $E=E_i$, and $a=n-\lambda$. Let $M_0$ be the uniform upper bound for the multiplicity of the target sets. Then
\[
\sum_p\int_{T_p}E_i\,d\sigma\le M_0 I_i,
\]
where the sum runs over the selected balls in all dyadic groups. Since deleting the bad centers leaves $\mu_i(C_i^*)\ge\delta_0$ (the original candidate sets had measure at least $2\delta_0$), the energy-transfer estimate gives
\[
\delta_0\le\frac{1}{I_i}\int_{C_i^*}E_i\,d\sigma
 \le C_{n,\lambda,\eta}\kappa^{\tau_k},\qquad \tau_k=2a-2k-\gamma_k.
\]

First fix $n,\lambda,k,\eta$, and $\delta_0$. The constant $C_{n,\lambda,\eta}$ may depend on these parameters, but is independent of both the sequence index $i$ and the amplification factor $\kappa$. The candidate sets and the positive lower bound $\delta_0$ were chosen before $\kappa$. Since the dimension-by-dimension calculation gives $\tau_k<0$ in every case, we may first choose $\kappa$ sufficiently large that
\[
 C_{n,\lambda,\eta}\kappa^{\tau_k}<\delta_0.
\]
With this $\kappa$ fixed, choose $i$ sufficiently large to meet the error bounds in the neighboring-center comparison and the exceptional-set estimate. This contradicts the preceding energy inequality.

In particular, the exponent of the five-dimensional quadratic model is $\tau_2=-2\lambda$, so the attenuation factor is $\kappa^{-2\lambda}$. For each fixed $\lambda\in(0,1)$ this tends to zero as $\kappa\to\infty$. As $\lambda\to0$, however, the negative exponent tends to zero, and the $\kappa$ required for the absorption may become very large. On the other hand, the two geometric series factors in the inner sum of the remainder estimate each contain
\[
 (1-4^{-\lambda})^{-1},\qquad (1-4^{-(1-\lambda)})^{-1}.
\]
These factors diverge as $\lambda\downarrow0$ and $\lambda\uparrow1$, respectively.

The contradiction argument therefore establishes the auxiliary energy bound
\[
 \int_{S^{2n-1}}E(p)\,d\sigma(p)
 \le C_{n,\lambda}\|F\|_{\mathcal H_{\lambda,n}}^2.
\]
Substituting this estimate into the radial reciprocal bound obtained previously yields the required reciprocal norm bound.

Finally, for $0<r<1$ set $F(z)=f(rz)/c$. Then $F$ is holomorphic on a neighborhood of the closed ball and satisfies $|F|\ge1$. Restoring the scaling constants gives $\|1/f(r\,\cdot)\|_{\HH_{\lambda,n}}\lesssim_{n,\lambda}c^{-2}\|f\|_{\HH_{\lambda,n}}$. Letting $r\uparrow1$ and applying monotone convergence to the nonnegative coefficient series for the reciprocal norm yields $1/f\in A_\alpha^2(\mathbb B_n)$.
\end{proof}

\begin{proof}[Proof of Corollary~\ref{cor:critical-dimension}]
Theorem~\ref{mainLow} shows that reciprocal closure holds for every $\alpha\in\mathbb R$ when $1\le n\le5$. By Theorem~\ref{mainSix}, in dimension six it fails exactly for $-7<\alpha\le-13/2$. Hence six is the smallest complex dimension in which reciprocal closure depends on $\alpha$.
\end{proof}

\section{\texorpdfstring{Counterexamples for a general integrability exponent $p$}{Counterexamples for a general integrability exponent p}}\label{orig6}
We prove the general-$p$ counterexamples directly from radial integrals, without using orthogonal decompositions or~\eqref{DA}. Retain the notation $\lambda=n+1+\alpha>0$ and set $D=(n-1)/2-\lambda$. Choose an integer $m\ge2$ so large that $B=mp+\alpha>0$. Then $f\in A_\alpha^p(\B_n)$ if and only if
\[\int_{\B_n}|R^m f|^p(1-|z|^2)^B\,dV_n<\infty.\]
\begin{thm}\label{generalp}
If $0<p<\infty$ and
\[
D>p,\qquad D\ge\lambda,
\]
then $A_\alpha^p(\B_n)$ does not have reciprocal closure. Since $D=(n-1)/2-\lambda$, this is equivalent to
\[
n>1+2\lambda+2p,\qquad n\ge 1+4\lambda.
\]
For $p>1$, reciprocal closure also fails at $D=p\ge\lambda$. Thus a sufficient condition for failure when $p>1$ is
\[
D\ge\max\{p,\lambda\},
\qquad\text{i.e.}\qquad
n\ge 1+2\lambda+2\max\{p,\lambda\}.
\]
\end{thm}
\begin{proof}
Write $w=1-x=r e^{i\theta}$, $s=\cos\theta-r/2$, and $\zeta=Q(y)/(2w)$ as in Section~3, and set $T=1-\zeta$ and $\delta=1-|z|^2$. All implicit constants below may depend on the fixed parameters $n,p,\alpha$.

Fix $r$ and write $y=\sqrt{2w}\,(U+iV)$, where $U,V\in\mathbb R^{n-1}$. Then
\[
 \delta=2r(s-|U|^2-|V|^2),\quad
 \operatorname{Re}T=1-s+\delta/(2r)+2|V|^2,\quad
 \operatorname{Im}T=-2U\cdot V.
\]
The volume element is a constant multiple of $r^n dr\,d\theta\,dU\,dV$. Fix $r$ and estimate the cross-section defined by $|T|\le t$. If this section is nonempty, the inequality $|T|\le t$ implies $r\le2t$. For sufficiently small $t$, the formula for $\operatorname{Re}T$ then yields
\[
1-s=O(t),\qquad \frac{\delta}{r}=O(t),\qquad |V|^2=O(t).
\]
Since $s=\cos\theta-r/2$ and $r\le2t$, we also have $|\theta|=O(t^{1/2})$. The identity $\operatorname{Im}T=-2U\cdot V$ gives $|U\cdot V|=O(t)$. Moreover,
\[
1-|U|^2=(1-s)+|V|^2+\frac{\delta}{2r}=O(t).
\]
Therefore, $U$ lies in a shell of radial thickness $O(t)$ near the unit sphere, and in particular $|U|\asymp1$. The component of $V$ parallel to $U$ has norm
\[
\left|\frac{U\cdot V}{|U|^2}U\right|=\frac{|U\cdot V|}{|U|}=O(t).
\]
The component of $V$ orthogonal to $U$ has norm at most $|V|=O(t^{1/2})$. Also, since $B>0$, the bound $\delta/(2r)=O(t)$ gives $\delta^B\lesssim r^B t^B$. The angular variable contributes a factor $t^{1/2}$. The radial shell for $U$ contributes $t$, the component of $V$ parallel to $U$ contributes another factor $t$, and the remaining $n-2$ real components of $V$ contribute $t^{(n-2)/2}$. Thus, for fixed $r$, the parameter cross-section has measure at most
\[
C_n t^{1/2}\,t\,t\,t^{(n-2)/2}=C_n t^{(n+3)/2}.
\]
Multiplying by the weight bound $\delta^B\lesssim r^B t^B$ gives
\begin{equation}\label{tube}
 \int_{\{|T|\le t\}}\delta^B\,d\theta\,dU\,dV
 \lesssim r^B t^{B+(n+3)/2}=r^B t^{mp-D}.
\end{equation}
The final exponent identities follow from $B=mp+\alpha$, $D=(n-1)/2-\lambda$, and $\lambda=n+1+\alpha$. The derivation above is first carried out for sufficiently small $t$. When $t$ is greater than a fixed small constant and $t\le4$, the parameter region is bounded by $\delta\lesssim r$, while $t^{mp-D}$ has a fixed positive lower bound. After enlarging the implicit constants if necessary, we obtain the estimate in \eqref{tube} for all $0<t\le4$.

For the lower bound, fix $0<r\le h$ with $h$ sufficiently small. Let $E_{r,h}$ be the cross-section defined by
\[
 |\theta|\le\sqrt h/4,\quad 3h\le1-|U|^2\le4h,\quad |V|\le\sqrt h/4,\quad |U\cdot V|\le h/4.
\]
Since $1-s\le h/32+h/2$, we have $4r h\le\delta\le8r h$. Moreover, $\operatorname{Re}T=1-|U|^2+|V|^2$, so
\[
 Z=T/h\in K=\{\xi\in\mathbb C:3\le\operatorname{Re}\xi\le5,\ |\operatorname{Im}\xi|\le1/2\}.
\]
Restrict the components of $V$ parallel and perpendicular to $U$ to lengths at most $h/8$ and $\sqrt h/8$, respectively. This gives a subset of $E_{r,h}$ and hence
\begin{equation}\label{tubeLower}
 \int_{E_{r,h}}\delta^B\,d\theta\,dU\,dV
 \gtrsim (r h)^B h^{1/2}h\,h\,h^{(n-2)/2}=r^B h^{mp-D}.
\end{equation}

Define $f=1+P(T)/u(w)$. If $D>p$ and $D\ge\lambda$, take
\[a=\lambda/D\le1,\quad u=w^a,\quad P(T)=T,\quad h=r^a.\]
If $D=p\ge\lambda$ and $p>1$, take
\[
 a=\lambda/p,\quad b=(1+1/p)/2,\quad d=1-b,\quad
 L(v)=\log(C/v),\quad \ell=\log(C/r),
\]
\[ u=w^a L(w)^b,\qquad P(T)=T L(T)^d,\qquad h=r^a\ell^{1/p}. \]
Use principal branches throughout. In the logarithmic case choose $C$ so that $\log(C/2)>\max\{2,2b/a,2d\}$. In both cases $h\to0$ and $r\le h$ for all sufficiently small $r$.

Since $|1-T|=|\zeta|<s<\cos\theta$, we have $|\arg T|<\pi/2-|\theta|$. For $v=w,T$, the identity $L(v)=\log(C/|v|)-i\arg v$ shows that $\arg L(v)$ has sign opposite to $\arg v$ when the latter is nonzero, and $|\arg L(v)|\le |\arg v|/\log(C/2)$ because $|v|\le2$. Thus the logarithmic factors can only decrease the absolute arguments. In either construction,
\[
 |\arg P(T)-\arg u(w)|\le |\arg T|+a|\theta|<\pi/2.
\]
It follows that $\operatorname{Re}(P(T)/u(w))>0$ and $|f|\ge1$ throughout $\B_n$.

For $j\ge1$, the identities $|Q|\le2r$ and $RQ=2Q$ give $|R^jT|\lesssim r^{-j}$. Direct differentiation of the power and logarithm gives $|R^j(1/u)|\lesssim r^{-j}/|u|$ for $0\le j\le m$. In the pure-power case, $|R^mf|\lesssim r^{-m-a}$, so the relevant integral is bounded by a constant multiple of $\int_0^2r^{\lambda-1-ap}\,dr$, which is finite because $ap=\lambda p/D<\lambda$.

In the logarithmic case, write $l_t=\log(C/t)$. On $t/2<|T|\le t$, $P$ is bounded, $|P'|\lesssim l_t^d$, and
\[ |P^{(j)}|\lesssim t^{1-j}l_t^{-b}\quad(2\le j\le m). \]
This is because, from the second derivative onward, at least one derivative falls on the logarithm. Since $m\ge2$, $1+l_t^d\lesssim t^{1-m}l_t^{-b}$. By the chain rule,
\[ |R^mf|\lesssim r^{-m-a}\ell^{-b}t^{1-m}l_t^{-b}.\]
Apply~\eqref{tube} on each shell $t_j/2<|T|\le t_j$, where $t_j=2^{1-j}$ for $j\ge0$. We obtain
\[
 \int_{\B_n}|R^mf|^p\delta^B\,dV_n\lesssim
 \left(\int_0^2r^{\lambda-1-ap}\ell^{-bp}\,dr\right)
 \sum_{j\ge0}t_j^{p-D}l_{t_j}^{-bp}<\infty,
\]
since $ap=\lambda$, $D=p$, $l_{t_j}\asymp1+j$, and $bp=(p+1)/2>1$. Hence $f\in A_\alpha^p(\B_n)$ in both cases.

We now estimate the reciprocal on $E_{r,h}$, with $h=h(r)$ as above. For $|\tau|\le1$, put $z_\tau=e^{r h\tau}z$. Since
\[
 |z_\tau|^2\le e^{2r h}(1-\delta)\le e^{-2r h}<1,
\]
the function $\tau\mapsto 1/f(z_\tau)$ is holomorphic on a neighborhood of the closed unit disk. All error estimates below are uniform over this disk and the entire cross-section as $r\downarrow0$.

Writing $w_\tau=1-e^{r h\tau}x$ and using $xe^{-i\theta}=1+O(\sqrt h)$, we obtain
\[
 \frac{w_\tau}{w}=1-h\tau xe^{-i\theta}+O(r h^2)=1-h\tau+O(h^{3/2}).
\]
Since $Q$ is quadratic and $T=hZ$, it follows that
\[
 \frac{T(z_\tau)}h=\frac{1-(1-hZ)e^{2r h\tau}w/w_\tau}{h}
 =Z-\tau+O(\sqrt h).
\]
Here $Z\in K$, so $\operatorname{Re}(Z-\tau)\ge2$ and $|Z-\tau|\le7$. In particular, $T(z_\tau)/h$ stays in a fixed compact subset of the right half-plane.

In the pure-power case $u(w_\tau)/h\to1$, since $w_\tau/r\to1$. In the logarithmic case $L(w_\tau)=\ell+o(1)$ and
\[
 L(T(z_\tau))=\log(C/h)-\log(T(z_\tau)/h)
 =a\ell-\tfrac1p\log\ell+O(1).
\]
Thus $u(w_\tau)/(r^a\ell^b)\to1$ and $L(T(z_\tau))/\ell\to a$. Using $1/p+d=b$, we conclude in both cases that
\[
 \frac{P(T(z_\tau))}{u(w_\tau)}=A(Z-\tau)+o(1),\qquad
 A=\begin{cases}1&\text{in the pure-power case},\\ a^d&\text{in the logarithmic case}.\end{cases}
\]
Since $\operatorname{Re}(1+A(Z-\tau))\ge1+2A$, taking reciprocals preserves the uniform error bound. Cauchy's formula on $|\tau|=1$ bounds the error in the $m$th derivative at zero by $m!$ times the supremum of the error on the circle. Consequently,
\[
 (r h)^m R^m(1/f)(z)
 =\left.\frac{d^m}{d\tau^m}\frac1{f(z_\tau)}\right|_{\tau=0}
 =\frac{m!A^m}{(1+AZ)^{m+1}}+o(1).
\]
As $|Z|\le6$, the leading term has modulus at least $c_*=m!A^m/(1+6A)^{m+1}>0$. For all sufficiently small $r$, we therefore have $|R^m(1/f)(z)|\ge(c_*/2)(r h)^{-m}$ throughout $E_{r,h}$. Combining this with~\eqref{tubeLower} gives
\[
\begin{aligned}
 \int_{\B_n}|R^m(1/f)|^p\delta^B\,dV_n
 &\gtrsim\int_0^{r_0}r^n(r h)^{-mp}r^B h^{mp-D}\,dr\\
 &=\int_0^{r_0}r^{\lambda-1}h^{-D}\,dr.
\end{aligned}
\]
Since $aD=\lambda$, the integrand is $1/r$ in the pure-power case and $1/(r\ell)$ in the logarithmic case, where $D=p$. Both integrals diverge, proving that $1/f\notin A_\alpha^p(\B_n)$.
\end{proof}
\begin{remark}
For $p=2$, the boundary case $n=1+4\lambda$ is covered by Theorem~\ref{generalp} whenever $\lambda>2$ (then $D=\lambda>p$), although the construction in Theorem~\ref{neg} requires the strict inequality $n>1+4\lambda$.
\end{remark}

\section*{Data availability statement}
No datasets were generated or analyzed during the current study.

\section*{Conflicts of interest}
The authors declare that they have no conflicts of interest.

\section*{AI declaration}
During the preparation of this work, the authors used AI-assisted tools  to discuss mathematical arguments and to improve the language and readability of the manuscript. All research content, data analysis, and final edits were verified and approved by the authors, who take full responsibility for the integrity of this work.
\medskip
~\\
\textbf{Acknowledgments.}
G.~F. Cao was supported by the National Natural Science Foundation of China (Grant No.~12071155). L. He was supported by the National Natural Science Foundation of China (Grant No.~12371127). S.~Q. Zhang was supported by the National Talent Program of China.

Cao: \texttt{guangfucao@163.com} ORCID iD: https://orcid.org/0000-0003-0605-9524.

He: \texttt{helichangsha1986@163.com} ORCID iD: https://orcid.org/0000-0002-2920-9823.

Zhang: \texttt{zsq0225@163.com}
\end{document}